\documentclass[11pt,a4paper]{article}
\usepackage[margin=27mm]{geometry}
\usepackage[T1]{fontenc}
\usepackage{lmodern,microtype,amsmath,amssymb,amsthm,mathtools}
\DeclareSymbolFont{EulerGreek}{U}{eur}{m}{n}
\DeclareMathSymbol{\responsePsi}{\mathord}{EulerGreek}{"09}
\usepackage[colorlinks=true,linkcolor=black,citecolor=black,urlcolor=black]{hyperref}
\usepackage{enumitem}
\usepackage{needspace}
\setlist{nosep}
\hypersetup{pdftitle={Kernel mean embeddings: universal Fourier families with sharp inverse bounds},pdfauthor={Matteo Pegoraro}}
\newtheorem{theorem}{Theorem}[section]
\newtheorem{proposition}[theorem]{Proposition}
\newtheorem{corollary}[theorem]{Corollary}
\newtheorem{lemma}[theorem]{Lemma}
\newtheorem*{corollary*}{Corollary}
\theoremstyle{remark}
\newtheorem{remark}[theorem]{Remark}
\newtheorem*{remark*}{Remark}
\newcommand{\R}{\mathbb R}
\newcommand{\B}{\mathbb B}
\newcommand{\Sph}{\mathbb S}
\newcommand{\TV}{\mathrm{TV}}
\newcommand{\BL}{\mathrm{BL}^*}
\newcommand{\Lip}{\operatorname{Lip}}

\newcommand{\dd}{\,\mathrm d}
\DeclareMathOperator{\supp}{supp}

\newcommand{\E}{\mathbb E}
\newcommand{\proofstep}[1]{\par\smallskip\noindent\textbf{#1}\space\ignorespaces}
\usepackage{booktabs,array,tabularx,placeins}
\newtheorem{definition}[theorem]{Definition}

\title{Kernel mean embeddings:\\
universal Fourier families with sharp inverse bounds}
\author{Matteo Pegoraro\\[2pt]
\small Institute of Computing, Universit\`a della Svizzera italiana, Lugano, Switzerland\\
\small \texttt{pegorm@usi.ch}}
\date{}
\begin{document}
\maketitle
\begin{abstract}
We study how the distance between the kernel mean embeddings of two measures
supported on a fixed Euclidean ball controls the difference between their
integrals against test functions of a given smoothness. For a family of
Fourier kernels and for embeddings assembled from dilated copies of their
feature maps, we derive inverse bounds that hold uniformly over pairs of
signed measures whose difference has total variation at most a fixed constant.
For each degree of test smoothness, we prove sharpness by perturbing a fixed
density to construct pairs of smooth probability densities whose integration
errors match these bounds.

We then use these families to give necessary and sufficient conditions for an
inverse modulus to be attainable by a Lipschitz feature map into a Hilbert
space. Whenever these conditions hold, we construct an embedding that realizes
the modulus by assembling dilated copies of a fixed Fourier feature map. This
gives a universal family of Fourier embeddings: for every Lipschitz feature
map into a Hilbert space, we construct a single assembly that inherits all its
inverse bounds, whatever the smoothness of the test functions.
\end{abstract}

\medskip
\noindent\textbf{Keywords and phrases.}
Kernel discrepancies; inverse estimates;
reproducing kernel Hilbert spaces; spectral profiles; Lipschitz feature maps.

\smallskip
\noindent\textbf{Mathematics Subject Classification (2020).}
Primary 46E22; Secondary 41A25, 42B35, 60B10.

\section{Introduction}\label{sec:introduction}
By averaging a Hilbert-valued feature map against a finite measure, one
obtains its kernel mean embedding, a vector in the feature space, and the
distance between two such embeddings, called the kernel discrepancy,
can be used to compare the original measures. Although this representation
is injective for many kernels, injectivity alone does not quantify how a small
discrepancy controls differences between the original measures. We therefore
investigate this inverse problem first (a) with the kernel held fixed, obtaining
sharp inverse bounds for the Fourier families we construct, and then (b) with the
kernel free to vary over all Lipschitz Hilbert feature maps, asking which inverse
bounds can be attained by choosing the map.

To quantify differences between the original measures, we use the distance $D_\beta(\mu-\nu)$
for finite measures $\mu,\nu$ supported on the unit ball in $\R^d$.
For a finite signed measure $\lambda$ supported on the same ball, we define
$D_\beta(\lambda)$ as the supremum of $\left|\int f\dd\lambda\right|$
over the unit ball of the H\"older--Lipschitz class of smoothness $\beta>0$,
with the norm specified in Section~\ref{sec:measures-tests}. For differences
of probability measures, we thus obtain an integral probability metric,
coinciding at $\beta=1$ with the Wasserstein distance of order one. For a fixed
kernel, we can therefore formulate (a) as the search for inverse bounds on
$D_\beta$ in terms of the kernel discrepancy $\varepsilon_k$, with orders
that cannot be improved uniformly over the measures considered.
Given any bound of this form, we can in turn formulate (b) as the search for
a Lipschitz map, from the same ball into a real Hilbert space, whose
discrepancy satisfies it.

\paragraph{Fourier kernels, profiles and assemblies.}
For the fixed-kernel problem in (a), we start from real sine and cosine
features~\cite{rahimirecht}, varying the measure on frequencies that defines
their $L^2$ norm: by Bochner's theorem~\cite[Theorem~4.1]{rasmussenwilliams},
we can represent every continuous real positive-definite
translation-invariant kernel on $\R^d$ in this way.

Within this class, we derive inverse bounds in terms of spectral weights
and obtain explicit inverse orders for a subfamily whose frequency densities
are defined by normalizing the modified Sobolev weights
\[
 w_{s,A}(\omega)
 =\frac{(1+|\omega|^2)^{-s}}
        {A(\ell(|\omega|^2))},\qquad s\ge d/2.
\]
We call $A$ a spectral profile and assume that it is positive, continuous
and nondecreasing, with a doubling bound $A(2u)\le D_AA(u)$ for a fixed
constant $D_A$ and all $u\ge1$. At the endpoint $s=d/2$ we require in addition the admissibility
condition of Definition~\ref{def:profile:admissible}, without which
$w_{s,A}$ is not integrable.
We evaluate this profile at the logarithmic
scale $\ell(r)=\log(e+r)$, and in Section~\ref{sec:family-weights} we also
show that other continuous positive logarithmic scales with the same order
give comparable kernels. With $A\equiv1$ we recover the Bessel--Mat\'ern
family, with Mat\'ern smoothness parameter $\nu=s-d/2$~\cite[Section~4.2]{rasmussenwilliams},
while $A(u)=u^\gamma$, $\gamma\ge0$, gives a logarithmic refinement, and
by allowing more general profiles we also cover products of iterated logarithms.
In Section~\ref{sec:family-weights} we relate these logarithmic refinements
to the refined Sobolev scale~\cite{mikhailetsmurach} and explain how each
profile $A$ gives a function parameter in the sense of Caetano and
Moura~\cite{caetanomoura}.

By varying $A$ at a fixed value of $s$, we
can distinguish sharp inverse orders beyond their common power exponent,
while at the critical value $s=1+d/2$ the features are Lipschitz exactly
when $A$ satisfies the admissibility condition in
Definition~\ref{def:profile:admissible}. In particular, without an
admissible profile we could not reach this exponent at all, as $A\equiv1$
is not admissible.
Related kernel refinements were
introduced by Dick, Kritzer, Leobacher and Pillichshammer to study numerical
integration in periodic log-Korobov spaces~\cite[Sections~2 and~6]{dicklog}.

We can also keep $s$ and $A$ fixed and construct a family of kernels by
combining copies of the same Lipschitz profile feature map at different
scales and varying the weight assigned to each scale. We rescale the values
of each dilated copy so that all copies have a common Lipschitz bound, and
combine them in a Hilbert direct sum with nonnegative summable weights.
We call the resulting kernels assembled kernels and use their feature maps to address question~(b).

\paragraph{Main results.}
For a fixed test smoothness $\beta>0$ and a continuous feature
map $\Phi:\B^d\to H$ into a real Hilbert space, we write
\[
 \varepsilon_\Phi(\lambda)
 =\left\|\int_{\B^d}\Phi(x)\dd\lambda(x)\right\|_H
\]
for the discrepancy of a finite signed measure $\lambda$ supported in
$\B^d$. We seek a nondecreasing function $\psi$, with
$\psi(0)=\lim_{t\downarrow0}\psi(t)=0$, such that
\begin{equation}\label{eq:inverse-problem}
 D_\beta(\lambda)\le C\psi\bigl(\varepsilon_\Phi(\lambda)\bigr)
\end{equation}
holds uniformly when $\|\lambda\|_{\TV}\le M_0$ and $\varepsilon_\Phi(\lambda)\le t_0$,
where $M_0>0$ is any fixed bound and the constants $C,t_0>0$ may depend
on $M_0$ but are independent of $\lambda$.
We call any nondecreasing $\psi$ with $\psi(0)=\lim_{t\downarrow0}\psi(t)=0$
an inverse modulus, and we call \eqref{eq:inverse-problem} an inverse bound.
When it holds for a given $\Phi$, we say that $\Phi$ realizes $\psi$, or that
$\psi$ is an inverse modulus for $\Phi$. Similarly, we call $\psi$ attainable,
at the given $\beta$, if some Lipschitz Hilbert feature map realizes it.
We write
\begin{equation}\label{eq:universal:worst-case-modulus}
 R_{\Phi,\beta}(t)=
 \sup_{\substack{\mathsf P,\mathsf Q\in\mathcal P(\B^d)\\
                  \varepsilon_\Phi(\mathsf P-\mathsf Q)\le t}}
 D_\beta(\mathsf P-\mathsf Q),\qquad t\ge0,
\end{equation}
for the worst-case test error among probability pairs with discrepancy at most $t$.
Since $\|\mathsf P-\mathsf Q\|_{\TV}\le2$, \eqref{eq:inverse-problem} gives
$R_{\Phi,\beta}(t)\le C\psi(t)$ near zero.

To obtain lower bounds on such moduli, we construct pairs of smooth probability densities
by adding oscillatory perturbations to a fixed density, controlling
their discrepancy while bounding $D_\beta$ from below. For the
profile and assembled kernels, we can also match these witness bounds with
the upper bounds in \eqref{eq:inverse-problem} obtained from the spectral weight of the same kernel
(Theorems~\ref{thm:general-spectral-inverse} and~\ref{thm:spectral-inverse}),
proving sharpness at every $\beta>0$, even among smooth probability densities
(Theorem~\ref{thm:spectral-sharpness}).

We extend these sharp inverse bounds to several classical kernels by comparing
their discrepancies with those of profile kernels. The case $A\equiv1$ gives
the bounds for Mat\'ern kernels, including the exponential kernel, at any
fixed kernel scale. In Appendix~\ref{app:profile-comparisons} we also show
that, on a fixed ball, the discrepancies of the Wendland kernels and of the
affine ReLU kernel are each comparable to that of a Mat\'ern kernel. For
the Gaussian kernel, on the other hand, we use the oscillatory witnesses
directly to show that no inverse bound of the form
\eqref{eq:inverse-problem} with $\psi(t)=t^a$, $a>0$, can hold
(Appendix~\ref{app:gaussian-kernels}).

Next, we fix any Lipschitz profile feature map $\Phi_\ast$ as the base. Given an arbitrary
Lipschitz Hilbert feature map $\Phi$, we seek an assembly whose worst-case
test error is controlled by $R_{\Phi,\beta}$ for every test smoothness
$\beta>0$. To this end, we tailor the witnesses to $\Phi$ by selecting
oscillations that produce small changes in its mean embedding, and use the
resulting discrepancy estimates to choose the coefficients $\mathbf a$ of
the dilated copies of the base. This choice is independent of $\beta$.
In other words, we can find a single sequence $\mathbf a$, defining the
assembly $\Phi_\ast[\mathbf a]$, such that for every $\beta>0$ and every
sufficiently small $t>0$ there is a witness pair whose difference
$\lambda_t$ satisfies $\varepsilon_\Phi(\lambda_t)\le t$ and
\[
 R_{\Phi_\ast[\mathbf a],\beta}(t)
 \le C_\beta\,D_\beta(\lambda_t)
 \le C_\beta\,R_{\Phi,\beta}(t),
\]
with constants allowed to depend on $\beta$. Thus the family of assemblies on
the fixed base is universal for inverse bounds: every inverse bound satisfied
by a given Lipschitz Hilbert feature map $\Phi$ on probability pairs also
holds for the assembly $\Phi_\ast[\mathbf a]$ whose coefficients are chosen
from $\Phi$. Moreover,
for $0<\beta\le s_{\mathrm F}=1+d/2$, the worst-case test error of this
assembly is of smaller order than that of $\Phi$ as $t\downarrow0$
(Theorem~\ref{thm:universal:integral-obstruction}(i)). For each fixed
$\beta>s_{\mathrm F}$, we can choose the coefficients for that smoothness
to attain the optimal linear order on the same base
(Appendix~\ref{app:universal-realization-proof}).

We can also start from a proposed inverse bound $\psi$ and ask whether, at a
fixed test smoothness $\beta>0$, a Lipschitz Hilbert feature map can attain
the bound throughout some interval $[0,t_0]$ with $t_0>0$. In
Theorem~\ref{thm:universal:integral-obstruction}(ii) we give an integral
criterion for this to be possible. Whenever the criterion holds on $[0,t_0]$,
we can choose an assembly on the same base that realizes the bound throughout
that interval and, for $0<\beta\le s_{\mathrm F}$, has worst-case test error
of smaller order than $\psi(t)$ near zero. In Corollary~\ref{cor:universal:signed} we extend
both the comparison and the integral criterion from probability pairs to
signed measures of uniformly bounded total variation.

Applying the integral criterion to the power moduli $\psi(t)=t^a$ in
\eqref{eq:inverse-problem}, we obtain the exact attainable range
$0<a<\beta/s_{\mathrm F}$, $a\le1$. For $0<\beta\le s_{\mathrm F}$, we
further derive restrictions on upper bounds with logarithmic corrections
to the excluded power $t^{\beta/s_{\mathrm F}}$ (Corollary~\ref{cor:universal:power-log-rates}).

In particular, the profile family gives a simple, explicit construction of
kernels realizing every attainable power modulus through the choice of $s$,
with the logarithmic refinements obtained by varying $A$ at fixed $s$.

\paragraph{Related results.}
For a translation-invariant kernel $k(x,y)=k_0(x-y)$ whose defining
function $k_0$ is $m$ times differentiable at the origin, Vayer and
Gribonval~\cite[Theorem~11]{vayer} show that bounding
the Wasserstein distance uniformly by a constant times the $a$th power
of the maximum mean discrepancy (MMD) on sufficiently rich classes
of atomic probability measures requires $a\le2/m$.
From the embedding viewpoint, Sch\"olpple and
Steinwart~\cite[Theorem~12]{schoelpple} obtain an obstruction which,
by duality in the reproducing kernel Hilbert space (RKHS) on probability differences, excludes a uniform linear
inverse bound for $W_1$ from any Lipschitz Hilbert feature map on
Euclidean balls.
Bi-Lipschitz embeddings into finite-dimensional Euclidean spaces are
also ruled out for persistence diagrams under partial transport by
Carri\`ere and Bauer~\cite[Theorem~4.4]{carrierebauer} and for
probability measures with arbitrary weights under Wasserstein distances
by Amir and Dym~\cite[Theorem~4.4]{amirdym}, even when the number of
points is uniformly bounded. The criterion in
Theorem~\ref{thm:universal:integral-obstruction}(ii) is of the same negative
kind, but it determines exactly which inverse bounds are attainable: at
$\beta=1$ it excludes every power $t^a$ with $a\ge2/(d+2)$, among them the
linear bound $a=1$ (Corollary~\ref{cor:universal:power-log-rates}).

As discussed above, we seek to control both the kernel discrepancy and the
test error, and there are precedents in the literature for each kind of
estimate taken separately. For example, Sriperumbudur et al.~\cite[proof of
Theorem~19]{sriperumbudur2010} construct pairs of probability measures whose
kernel discrepancy is small relative to their difference in expectations of
a test function chosen for each pair. To obtain an inverse bound of the form
\eqref{eq:inverse-problem}, however, we also need to control the test error
uniformly in terms of the discrepancy. Related upper bounds appear in the work
of Kanagawa, Sriperumbudur and Fukumizu~\cite{kanagawasriperumbudurfukumizu},
Borda~\cite{borda}, Modeste and Dombry~\cite{modeste} and
Mohammadi~\cite{mohammadi}. In deriving our uniform upper bounds in
Section~\ref{sec:general-inverse}, we follow some of these authors in
approximating the test function. We take these techniques further, however, by comparing
our upper bounds with the test errors attained on witness pairs whose
discrepancy we control, bringing
the two arguments together to prove sharpness for the profile and assembled
kernels and to establish universal realization by assemblies.

\paragraph{Applications in statistics and data analysis.}
Inverse bounds are relevant whenever one uses kernel methods to compare
and combine observations through their feature representations. For example,
in kernel clustering, one seeks structure in feature space and can use inverse
bounds to relate the resulting clusters to the original data, quantifying
the correspondence between feature representations and the underlying
empirical distributions. The same applies to other unsupervised
techniques, such as kernel principal component analysis for distributional
data~\cite{baillosanchez2026}. In kernel ridge regression and covariate
balancing, one can also use such bounds to control the bias component of
the error under suitable smoothness assumptions on the regression
function~\cite{kallus}.
In compressive learning, a model is usually fitted from a finite vector
of feature averages, called a sketch, that summarizes the dataset. To obtain
statistical guarantees from this compressed representation, one can use
inverse bounds on the chosen model class to control differences in
expected losses between distributions with similar
sketches~\cite[Section~4]{vayer}.
Similarly, Grobler et al.~\cite{grobler2026} use kernel embeddings with Fourier
feature maps for specification testing, comparing empirical and model marginal
characteristic functions in a weighted $L^2$ norm for jump-diffusion
models.

In topological data analysis, a related issue arises when the statistical
units under consideration are persistence diagrams, viewed as counting measures
equipped with partial transport distances~\cite{divol}. In this setting,
one maps each observation separately into a feature space, for instance
through persistence images~\cite{adamsimages}, scale-space
features~\cite{reininghaus}, persistence-weighted embeddings~\cite{kusano}
or persistence spheres~\cite{spheresiclr,spheres}, so statistical
comparisons are performed on representations of measures.
Many such representations, however, lack inverse guarantees, so one
cannot infer from nearby features alone that the underlying diagrams
are close~\cite{spheres}. For persistence spheres, such a guarantee holds locally in both the
uniform and $L^2$ norms~\cite[Theorem~3 and Proposition~9]{spheres}. Using the
diagonal augmentation introduced for persistence spheres~\cite[Proposition~3]{spheres},
one can apply all the kernels considered here to finite diagrams. For diagrams
of uniformly bounded cardinality in a fixed ball, our inverse estimates at
$\beta=1$ then control the partial transport distance of order one between the
original diagrams in terms of the kernel discrepancy between their augmented
measures. In particular, for the affine ReLU kernel this gives an exponent of
$2/5$ for the $L^2$ distance between persistence spheres, improving on the
exponent of $1/5$ obtained by combining the earlier estimates.

\paragraph{Outline.}
In Section~\ref{sec:notation}, we fix the measure and test-function
conventions, explain discrepancy comparison, and introduce the general
Fourier construction together with its profile and assembled families.
After constructing the oscillatory witnesses in
Section~\ref{sec:general-witnesses}, we devote
Section~\ref{sec:cutoff-witnesses} to the technical framework for
discretizing the inverse moduli of our kernels. This discretization
allows us to translate the control of test errors, inverse continuity
estimates and integral conditions on the moduli into discrete problems
that can be treated through sequences of coefficients.
We then explain the ideas behind sharpness and
universality in Section~\ref{sec:inverse-strategy}, before deriving
the general Fourier upper bound, evaluating it for the two families
and proving sharpness in Section~\ref{sec:inverse-results}. We then
compare arbitrary Lipschitz maps with assemblies and characterize
the attainable inverse bounds through integral conditions in
Section~\ref{sec:universal}. We conclude in Section~\ref{sec:discussion} with two directions for further research.
The appendices collect the analytic
conventions and proofs, and conclude with the classical kernel examples
in Appendix~\ref{app:classical-comparison}.

\section{Measures, kernel discrepancies and Fourier constructions}\label{sec:notation}
We first specify the measures, smooth tests and Hilbert discrepancies
used throughout the paper, including the comparison that transfers
results between kernels. With these conventions in place, we introduce
the Fourier representations, spectral profiles and assembled feature
maps used in the inverse bounds and the universal comparison.
\subsection{Measures and test functions}\label{sec:measures-tests}
We work in a fixed dimension $d\geq1$, writing $x\cdot y$ for the Euclidean
scalar product and $|x|=(x\cdot x)^{1/2}$ for its norm. With
$\B_R^d=\{x\in\R^d:|x|\leq R\}$ and $\B^d=\B_1^d$, the measures compared are
supported in $\B^d$ unless another domain is stated, and the test-function
norms below are taken on the same ball. When a result is extended to another
fixed ball, its dependence on the radius is specified there.

Throughout, test functions are real-valued, and feature Hilbert spaces
and their subspace dimensions are understood over $\R$.

Let $\lambda$ be a finite signed Borel measure on $\R^d$, supported in $\B^d$. Writing its Jordan decomposition as $\lambda=\lambda^+-\lambda^-$, we denote its total variation measure and norm by
\[
 |\lambda|=\lambda^++\lambda^-,\qquad
 M=\|\lambda\|_{\TV}=|\lambda|(\R^d)=|\lambda|(\B^d).
\]
Since $\lambda$ is supported in the ball, integration requires only the values of the test function there. For every bounded Borel function $f:\B^d\to\R$, we therefore have
\begin{equation}\label{eq:tv}
 \left|\int_{\B^d}f\dd\lambda\right|
 \leq\int_{\B^d}|f|\dd|\lambda|
 \leq M\|f\|_{\infty,\B^d},
\end{equation}
where $\|f\|_{\infty,\B^d}=\sup_{x\in\B^d}|f(x)|$. We omit the integration domain when it is clear from the support of the measure.

More generally, for a compact set $K\subset\R^d$, we use
$\|\cdot\|_{\infty,K}$ for the corresponding supremum norm and write $\mathcal P(K)$
for the Borel probability measures on $\R^d$ supported in $K$. In particular,
if $\mathsf{P},\mathsf{Q}\in\mathcal P(\B^d)$, their difference
$\lambda=\mathsf{P}-\mathsf{Q}$ satisfies the preceding conventions and
$\|\lambda\|_{\TV}\leq2$.

To make precise the smooth integration errors considered in the introduction,
we now specify the H\"older--Lipschitz classes used to test the measures.
These are classical function spaces, whose definition we recall to fix the
norm and our convention at integer smoothness. We begin with the increment
seminorm for $0<\alpha\leq1$:
\[
 [g]_{\alpha,K}=\sup_{\substack{x,y\in K\\x\ne y}}
                 \frac{|g(x)-g(y)|}{|x-y|^\alpha}.
\]
At $\alpha=1$ this becomes the Lipschitz constant $\Lip(g)$, whereas
finiteness of $[g]_{\alpha,K}$ with $\alpha>1$ on a convex set such as the
ball would force $g$ to be constant. Indeed, dividing the segment from $x$ to
$y$ into $N$ equal pieces and summing the increment bounds gives
$|g(x)-g(y)|\leq[g]_{\alpha,K}|x-y|^\alpha N^{1-\alpha}$, which tends to zero.
Higher smoothness must therefore be measured through derivatives, keeping
$0<\alpha\leq1$ for their increments.

For those derivatives, a multi-index is a vector $\eta=(\eta_1,\ldots,\eta_d)$
of nonnegative integers, with $|\eta|=\sum_i\eta_i$,
$\partial^\eta=\partial_{x_1}^{\eta_1}\cdots\partial_{x_d}^{\eta_d}$ and
$\partial^0f=f$. Given $\beta>0$, we write $\beta=r+\alpha$, choosing the
unique integer $r\geq0$ for which $r<\beta\leq r+1$ and $0<\alpha\leq1$.
The space $\mathcal C^\beta(\B^d)=C^{r,\alpha}(\B^d)$ consists of functions
whose derivatives through order $r$ exist in the open ball and extend
continuously to the closed ball, with finite $\alpha$-H\"older seminorms at
order $r$. Its full norm is
\begin{equation}\label{eq:holder-norm}
 \|f\|_{\mathcal C^\beta(\B^d)}=\max\left\{
   \max_{|\eta|\leq r}\|\partial^\eta f\|_\infty,
   \max_{|\eta|=r}[\partial^\eta f]_{\alpha,\B^d}\right\}.
\end{equation}
On other balls and on $\R^d$, we use the same definition and norm,
replacing the domain in \eqref{eq:holder-norm} accordingly.
We use $\mathcal C^\beta$ to distinguish this H\"older--Lipschitz scale from
the classical space $C^k$ of functions with continuous derivatives through
order $k$ on the closed ball. Thus $\mathcal C^{3/2}=C^{1,1/2}$, while at
every integer $k\geq1$ our convention gives
\[
 \mathcal C^k(\B^d):=C^{k-1,1}(\B^d),
 \qquad C^k(\B^d)\subsetneq\mathcal C^k(\B^d).
\]
For example, $\mathcal C^1$ consists of bounded Lipschitz functions and
contains $x\mapsto |x_1|$, which does not belong to $C^1$. Although continuity
of the highest derivative is not required, one full weak derivative is still
gained at an integer index: if $f\in\mathcal C^k(\B^d)$, each derivative of
order $k-1$ is Lipschitz and hence differentiable almost everywhere with
bounded weak gradient. It follows that $f$ has bounded weak derivatives
through order $k$, giving $\mathcal C^k(\B^d)\subset W^{k,\infty}(\B^d)$.
In proving the integer-index bound of Theorem~\ref{thm:general-spectral-inverse},
we use these weak derivatives to control all frequency bands in a single
Sobolev estimate.

With the test class now fixed, we define the smooth integration error to be controlled by the inverse bounds as
\begin{equation}\label{eq:holder-error}
 D_\beta(\lambda)=\sup_{\|f\|_{\mathcal C^\beta(\B^d)}\leq1}
                         \left|\int f\dd\lambda\right|.
\end{equation}
By allowing signed measures in this definition, we can treat a weighted sample
$\sum_iw_i\delta_{x_i}$ with arbitrary real weights, a difference of two
probability measures, or a difference of two finite positive measures with
different total masses in the same way. For a probability difference,
$D_\beta$ is precisely the integral probability metric of the $\mathcal C^\beta$
unit ball described in the introduction.

When comparing these errors, we write $X\lesssim Y$ to mean $X\leq CY$, with a
constant independent of the measure, frequency, scale or truncation parameter
being estimated, and we state any dependence on other parameters locally.
Comparisons in both directions are denoted by $X\asymp Y$, meaning that
$X\lesssim Y$ and $Y\lesssim X$ both hold. The positive constants
$C,\underline C,\overline C$ may change from one occurrence to the next.

\begin{remark}[The Lipschitz case and transport]
At $\beta=1$, the smooth integration error is the bounded-Lipschitz norm
\begin{equation}\label{eq:bl}
 D_1(\lambda)=\|\lambda\|_{\BL}
 =\sup_{\|f\|_\infty\leq1,\ \Lip(f)\leq1}\left|\int f\dd\lambda\right|,
\end{equation}
with tests defined on $\B^d$. For finite positive measures $\mu,\nu$ supported in this ball and having equal mass, define
\[
 W_1(\mu,\nu)=\inf_{\pi\in\Pi(\mu,\nu)}
 \int_{\B^d\times\B^d}|x-y|\dd\pi(x,y),
\]
where $\Pi(\mu,\nu)$ consists of positive measures with marginals $\mu,\nu$. Kantorovich--Rubinstein duality then gives
\begin{equation}\label{eq:transport-dual}
 W_1(\mu,\nu)=D_1(\mu-\nu).
\end{equation}
Indeed, subtracting $f(0)$ from any $1$-Lipschitz dual test preserves its integral against $\mu-\nu$, while $|f(x)-f(0)|\leq|x|\leq1$ makes it admissible in \eqref{eq:bl}.
\end{remark}

\subsection{Feature maps and kernel discrepancies}\label{sec:mmd}
Let $H_k$ be a real Hilbert space, with scalar product $\langle\cdot,\cdot\rangle_{H_k}$ and norm $\|h\|_{H_k}=\langle h,h\rangle_{H_k}^{1/2}$. A continuous feature map $\Phi_k:\B^d\to H_k$ defines
\begin{equation}\label{eq:general-kernel-discrepancy}
 \begin{split}
 k(x,y)&=\langle\Phi_k(x),\Phi_k(y)\rangle_{H_k},\qquad
 T_k\lambda=\int\Phi_k(x)\dd\lambda(x),\\
 \varepsilon_k(\lambda)&=\|T_k\lambda\|_{H_k},\qquad
 \varepsilon_k(\lambda)^2=\iint k(x,y)\dd\lambda(x)\dd\lambda(y).
 \end{split}
\end{equation}
Since $\Phi_k$ is continuous on the compact ball, its values are bounded,
so we can integrate these feature vectors against any finite signed
measure $\lambda$ to obtain $T_k\lambda$. We call
$\varepsilon_k(\lambda)$ the kernel discrepancy, which, for $\lambda=\mu-\nu$,
is the distance between $T_k\mu$ and $T_k\nu$.
For $\mathsf{P},\mathsf{Q}\in\mathcal P(\B^d)$,
the quantity $\varepsilon_k(\mathsf{P}-\mathsf{Q})$ is the MMD
associated with $k$. Because the double integral in the second line
depends only on $k$, any two realizations of $k$, that is, feature maps
producing it through the first line, give the same discrepancy. In
particular, composing $\Phi_k$ with a linear isometry preserves $k$, and
when $\lambda$ has total mass zero, any isometry preserves the discrepancy
because its translation term integrates to zero.
As in the introduction, we write
$\varepsilon_\Phi(\lambda)=\|\int\Phi\,\dd\lambda\|_H$ for a
continuous map $\Phi:\B^d\to H$, using the same definition without
assigning a separate name to its kernel.
In Appendix~\ref{app:rkhs-duality}, we also express this discrepancy as
the largest integration error over the unit ball of the associated
reproducing kernel Hilbert space, providing the dual description used
for the discrepancy comparisons in Appendix~\ref{app:profile-comparisons}.

In our universal comparison, we consider mean embeddings of the form
\eqref{eq:general-kernel-discrepancy} whose feature maps are Lipschitz,
in the sense that
\begin{equation}\label{eq:universal-lipschitz}
 \|\Phi_k(x)-\Phi_k(y)\|_{H_k}\leq L_k|x-y|.
\end{equation}
Although written for the Hilbert-valued representation of a point, this
condition has two of the equivalent forms recorded by Vayer and
Gribonval~\cite[Proposition~2]{vayer}. In kernel terms, it says that the
squared distance $k(x,x)+k(y,y)-2k(x,y)$ is at most $L_k^2|x-y|^2$, and hence
depends only on $k$, independently of its realization. We will therefore call
$k$ a Lipschitz kernel when \eqref{eq:universal-lipschitz} holds. In transport
terms, the Lipschitz condition on $\Phi_k$ is equivalent to the forward
comparison $\varepsilon_k(\mu-\nu)\leq L_kW_1(\mu,\nu)$ for equal-mass
positive measures. The latter follows by integrating
\eqref{eq:universal-lipschitz} against a transport plan, while the converse
follows by taking $\mu=\delta_x$ and $\nu=\delta_y$.

Choosing a Lipschitz feature map therefore gives an immediate continuity
statement: $\mathsf{P}\mapsto T_k\mathsf{P}$ is Lipschitz from $(\mathcal P(\B^d),W_1)$
into $H_k$. When the mean embedding is injective, question (a) then asks us to
quantify the continuity of its inverse on its image through an estimate of the
form \eqref{eq:inverse-problem}, using $D_\beta$ as the distance between
measures. The Lipschitz assumption does, however, exclude the power kernels of
order $0<\alpha<2$ studied by Colasanto et al.~\cite[Theorem~2.10]{colasanto},
since the discrepancy between $\delta_x$ and $\delta_y$ is proportional to
$|x-y|^{\alpha/2}$.

\subsection{Kernels with comparable discrepancies}\label{sec:comparable}
To transfer rates between different kernels, we can weaken the exact
equality shared by the realizations in Section~\ref{sec:mmd} to bounds
in both directions. Fixed multiplicative constants do not change a rate,
so the following relation is sufficient for the later comparisons.

\begin{definition}[Comparable kernels]\label{def:comparable}
Continuous kernels $k_0,k_1$ are comparable on a compact set $K$ when
there are constants $0<\underline C\leq\overline C<\infty$ with
\begin{equation}\label{eq:kernel-comparability}
 \underline C\,\varepsilon_{k_0}(\lambda)\leq\varepsilon_{k_1}(\lambda)
 \leq\overline C\,\varepsilon_{k_0}(\lambda)
 \qquad\text{for every finite signed $\lambda$ supported in $K$.}
\end{equation}
\end{definition}

Under this comparison, an inverse inequality transfers by rescaling the measure
and using the monotonicity of $\psi$ to substitute one discrepancy for the other,
with constants depending on $\underline C$ and $\overline C$.
Sharpness transfers as well: if $\lambda$ is supported in $K$ with
$\varepsilon_{k_0}(\lambda)\le t$, then \eqref{eq:kernel-comparability} gives
$\varepsilon_{k_1}(\lambda)\le\overline Ct$, so every lower bound on $D_\beta$
attained for $k_0$ at level $t$ is attained for $k_1$ at the level $\overline Ct$,
which differs only by a fixed factor and leaves the order unchanged.

\subsection{Fourier features and spectral energies}\label{sec:fourier-kernel}
\paragraph{A general frequency density.}
We consider a broad family of kernels constructed from real Fourier
features, in which points $x\in\R^d$ are paired with frequency vectors
$\omega\in\R^d$ through $\omega\cdot x$. By Bochner's
theorem~\cite[Theorem~4.1]{rasmussenwilliams}, varying the
finite nonnegative even measure defining the $L^2$ norm of these features
represents every continuous real positive-definite translation-invariant
kernel on $\R^d$, which motivates our choice of this family as a starting
point. We then restrict to spectral measures with a density, taking an even
nonnegative probability density $q$ on the frequency space, before selecting the specific profile
densities in Section~\ref{sec:family-weights}.

We therefore take $H_q=L^2(q;\R^2)$ to be the space of functions
$g:\R^d\to\R^2$ with finite norm
\[
 \|g\|_{H_q}
 =\left(\int_{\R^d}|g(\omega)|^2q(\omega)\dd\omega\right)^{1/2},
\]
and define the feature map $\Phi_q:\R^d\to H_q$ by
\begin{equation}\label{eq:fourier-feature-map}
 \Phi_q(x)(\omega)
 =\bigl(\cos(\omega\cdot x),\sin(\omega\cdot x)\bigr).
\end{equation}
Since the scalar product in $H_q$ is obtained by integrating the Euclidean
scalar product of the two components against $q(\omega)\dd\omega$, the
identity $\cos a\cos b+\sin a\sin b=\cos(a-b)$ gives the kernel
\begin{equation}\label{eq:fourier-kernel}
 k_q(x,y)=\langle\Phi_q(x),\Phi_q(y)\rangle_{H_q}
 =\int_{\R^d}\cos(\omega\cdot(x-y))q(\omega)\dd\omega.
\end{equation}
For this realization, the generic notation of Section~\ref{sec:mmd}
is $H_{k_q}=H_q$ and $\Phi_{k_q}=\Phi_q$.
In particular, for every $x\in\R^d$,
\[
 k_q(x,x)=\|\Phi_q(x)\|_{H_q}^2
 =\int_{\R^d}q(\omega)\dd\omega=1.
\]
To verify that $\Phi_q$ is continuous in the Hilbert norm, we use
\eqref{eq:fourier-kernel} to write
\[
 \|\Phi_q(x)-\Phi_q(y)\|_{H_q}^2
 =\int_{\R^d}2\bigl[1-\cos(\omega\cdot(x-y))\bigr]q(\omega)\dd\omega.
\]
For each fixed $\omega$, the integrand tends to zero as $y\to x$
and is bounded by $4q(\omega)$, and since $q$ is a probability density,
dominated convergence therefore gives
$\|\Phi_q(x)-\Phi_q(y)\|_{H_q}\to0$.
Hence, for every finite signed measure $\lambda$ on $\R^d$, the triangle
inequality for the vector integral gives
\[
 \varepsilon_{k_q}(\lambda)
 =\Big\|\int_{\R^d}\Phi_q(x)\dd\lambda(x)\Big\|_{H_q}
 \leq\int_{\R^d}\|\Phi_q(x)\|_{H_q}\dd|\lambda|(x)
 =\|\lambda\|_{\TV}.
\]
Although the trigonometric functions in
\eqref{eq:fourier-feature-map} are the same for every $q$, the choice of
$q$ changes the measure defining the Hilbert norm and hence the weight
assigned to each frequency.

For a finite signed measure $\lambda$ on $\R^d$, we use the unitary
Fourier convention
\[
 \widehat\lambda(\omega)=(2\pi)^{-d/2}
       \int_{\R^d}e^{-i\omega\cdot x}\dd\lambda(x).
\]
For $f\in L^1(\R^d;\mathbb C)$, replacing $\dd\lambda(x)$ with
$f(x)\dd x$ in this integral defines $\mathcal Ff=\widehat f$.
By Plancherel's theorem, the restriction of $\mathcal F$ to $L^1\cap L^2$
extends to a unitary operator on $L^2(\R^d;\mathbb C)$
(see also Appendix~\ref{app:fourier-basics}).

The Fourier transform of $\lambda$ can be used to simplify the expression
of the kernel discrepancy. Write
\[
 C_\lambda(\omega)=\int\cos(\omega\cdot x)\dd\lambda(x),
 \qquad
 S_\lambda(\omega)=\int\sin(\omega\cdot x)\dd\lambda(x).
\]
Because both functions are bounded by $\|\lambda\|_{\TV}$, they belong to
$L^2(q)$. As in Appendix~\ref{app:fourier-spectrum}, by Fubini,
integrating the two feature components
and using $e^{-it}=\cos t-i\sin t$ gives
\begin{equation}\label{eq:fourier-mean-coordinates}
 T_{k_q}\lambda=\int\Phi_q(x)\dd\lambda(x)=(C_\lambda,S_\lambda),
 \qquad
 \widehat\lambda=(2\pi)^{-d/2}(C_\lambda-iS_\lambda).
\end{equation}
Thus $\widehat\lambda$ combines the cosine and sine integrals
$C_\lambda$ and $S_\lambda$ into a single complex-valued function. Since $C_\lambda$ and $S_\lambda$ are real,
$|\widehat\lambda|^2=(2\pi)^{-d}(C_\lambda^2+S_\lambda^2)$, so
\begin{equation}\label{eq:fourier-mean-norm}
 \varepsilon_{k_q}(\lambda)^2
 =\int(C_\lambda^2+S_\lambda^2)q
 =(2\pi)^d\int|\widehat\lambda(\omega)|^2q(\omega)\dd\omega.
\end{equation}
\begin{proposition}[Injectivity and Lipschitz stability]
\label{prop:general-spectral-kernel}
Let $q$ be an even probability density. If $q>0$ almost everywhere,
the kernel $k_q$ distinguishes finite signed measures.
The feature map $\Phi_q$ is Lipschitz on a ball of
positive radius if and only if $\int|\omega|^2q(\omega)\dd\omega<\infty$,
and when this moment is finite, the global bound is
\begin{equation}\label{eq:fourier-general-lipschitz}
 \|\Phi_q(x)-\Phi_q(y)\|_{H_q}
 \leq |x-y|\left(\int|\omega|^2q(\omega)\dd\omega\right)^{1/2}.
\end{equation}
\end{proposition}
We give a proof of
Proposition~\ref{prop:general-spectral-kernel} in
Appendix~\ref{app:fourier-spectrum}.

Thus, for these features, the forward stability condition
\eqref{eq:universal-lipschitz} holds precisely when the second moment
of $q$, namely $\int_{\R^d}|\omega|^2q(\omega)\dd\omega$, is finite, and
\eqref{eq:fourier-general-lipschitz} bounds the Lipschitz constant.
For translation-invariant kernels, this equivalence, together with the
exact Lipschitz constant, was established by
Reverdi et al.~\cite[Theorem~4.1]{reverdi}.

\paragraph{Weights and energy.}
Since normalization constants can be cumbersome to compute or write
explicitly, we allow spectral weights that need not be normalized to
probability densities and absorb the normalization factor into comparison
constants when the weight is fixed. For an even nonnegative integrable
function $w$ with $0<\int w<\infty$, we define the normalization constant
$Z_w$, the probability density $q_w$, and the nonnegative spectral energy
$E_w(\lambda)$ by
\begin{equation}\label{eq:general-spectral-energy}
 Z_w=\int_{\R^d}w(\omega)\dd\omega,\qquad
 q_w=Z_w^{-1}w,\qquad
 E_w(\lambda)^2=\int_{\R^d}w(\omega)|\widehat\lambda(\omega)|^2\dd\omega.
\end{equation}
For every finite signed measure this energy is finite, since
$|\widehat\lambda|\leq(2\pi)^{-d/2}\|\lambda\|_{\TV}$ and $w$ is
integrable, and by \eqref{eq:fourier-mean-norm}, it is related to the
discrepancy by
\begin{equation}\label{eq:general-energy-discrepancy}
 \varepsilon_{k_{q_w}}(\lambda)
 =(2\pi)^{d/2}Z_w^{-1/2}E_w(\lambda).
\end{equation}
Since the factor $(2\pi)^{d/2}Z_w^{-1/2}$ is fixed, a bound stated for one
of these two quantities transfers to the other after rescaling the
discrepancy level by that factor, and we state the results below in terms
of whichever is more convenient.

\subsection{Spectral profiles and their kernels}\label{sec:family-weights}
To obtain Lipschitz feature maps at the critical exponent $s=1+d/2$,
we need to make the Sobolev spectral weight decay faster without changing
its polynomial exponent, and we do so through a profile evaluated on a
logarithmic scale. Since we can include these corrections in the inverse
bounds of Theorem~\ref{thm:spectral-inverse} for every $s\ge d/2$, we retain
profiles also away from the critical value and thus cover a broader family
of kernels.

\begin{definition}[Spectral profile and admissibility]\label{def:profile:admissible}
As in the introduction, a spectral profile is a continuous, nondecreasing function
$A:[1,\infty)\to(0,\infty)$ for which a constant $D_A\geq1$ satisfies
\begin{equation}\label{eq:profile:doubling}
 A(2u)\leq D_A A(u),\qquad u\geq1.
\end{equation}
For $t\geq1$, define its reciprocal tail by
\begin{equation}\label{eq:profile:tail}
 F_A(t)=\int_t^\infty\frac{du}{A(u)}\in(0,\infty].
\end{equation}
We call $A$ admissible if $F_A(1)<\infty$, equivalently if
$F_A(t)<\infty$ for any (and hence every) $t\ge1$.
\end{definition}
In particular, the definition includes every positive, continuous,
nondecreasing regularly varying profile (see~\cite{bgt}): its ratio
$A(2u)/A(u)$ has a finite limit at infinity, and continuity bounds
that ratio on the remaining compact interval.
We recall the logarithmic scale used in the introduction,
\begin{equation}\label{eq:logarithmic-scale}
 \ell(r):=\log(e+r),\qquad r\geq0.
\end{equation}
For a profile $A$ and $s\ge d/2$, recall the spectral weight $w_{s,A}$ and
write $E_{s,A}=E_{w_{s,A}}$ for the energy introduced in
\eqref{eq:general-spectral-energy}. Using the Fourier representation
justified in Appendix~\ref{app:fourier-spectrum}, we write
\begin{equation}\label{eq:common-spectral-energy}
 \begin{split}
 w_{s,A}(\omega)&=
 \frac{(1+|\omega|^2)^{-s}}{A(\ell(|\omega|^2))},\\
 E_{s,A}(\lambda)^2&=
 \int_{\R^d}w_{s,A}(\omega)|\widehat\lambda(\omega)|^2\,d\omega.
 \end{split}
\end{equation}
Since $A$ is nondecreasing and $A(1)>0$, we have
\[
 0<w_{s,A}(\omega)
 \leq A(1)^{-1}(1+|\omega|^2)^{-s}.
\]
Note that $w_{s,A}$ is radially nonincreasing.
By Lemma~\ref{lem:profile:integrability}, $w_{s,A}$ is integrable for
$s>d/2$, and also for $s=d/2$ when $A$ is admissible, so we can normalize
the positive even weight by
\begin{equation}\label{eq:fourier-density}
 Z_{s,A}=\int_{\R^d}w_{s,A}(\omega)\,d\omega,
 \qquad q_{s,A}=Z_{s,A}^{-1}w_{s,A}.
\end{equation}

Using this density in \eqref{eq:fourier-kernel} and
\eqref{eq:fourier-feature-map}, we obtain the kernel
$k_{s,A}=k_{q_{s,A}}$ and the real Hilbert feature map
$\Phi_{s,A}=\Phi_{q_{s,A}}$. For this normalized weight,
\eqref{eq:general-energy-discrepancy} reads
$\varepsilon_{k_{s,A}}(\lambda)=(2\pi)^{d/2}Z_{s,A}^{-1/2}E_{s,A}(\lambda)$
for every finite signed measure $\lambda$. Moreover, positivity of
$q_{s,A}$ ensures, by Proposition~\ref{prop:general-spectral-kernel},
that the kernel distinguishes finite signed measures. Multiplying $A$
by a positive constant divides both $w_{s,A}$ and $Z_{s,A}$ by that
factor, so $q_{s,A}$ and its kernel remain unchanged.

With $A\equiv1$, the denominator in \eqref{eq:common-spectral-energy}
disappears and we recover the Sobolev spectral weight, whereas choosing
$A(u)=u^\gamma$, $\gamma\geq0$, gives its single-logarithm refinement, with
denominator $(\log(e+|\omega|^2))^\gamma$. To connect these weights
with Sobolev spaces, consider the reciprocal-weight integral
$\int |\widehat F(\omega)|^2/w_{s,A}(\omega)\,d\omega$ for a
function $F$ on $\R^d$: when $A\equiv1$, this is the squared
$H^s(\R^d)$ norm, whereas general $A$ modifies its frequency weight
by the factor $A(\ell(|\omega|^2))$. For the canonical
logarithmic and iterated-logarithmic choices, the resulting spaces
belong to the refined Sobolev scale~\cite{mikhailetsmurach}.
We collect further classical kernel examples and comparisons in
Table~\ref{tab:classical-kernels} in Appendix~\ref{app:classical-comparison}.
As mentioned in the introduction, our spectral profiles are also
related to the ones developed in Caetano and
Moura~\cite[Definitions~2.1 and~3.1]{caetanomoura}: in particular,
\[
 \Theta(r)=A(1+\log_2(1/r)),\qquad 0<r\le1,
\]
satisfies their conditions on the function parameter.

\begin{remark}[Other logarithmic scales]\label{rem:profile:logarithmic-scales}
Replacing $\ell$ in \eqref{eq:common-spectral-energy} by any continuous
function $\widetilde\ell:[0,\infty)\to[1,\infty)$ satisfying
$\widetilde\ell(r)\asymp\log r$ as $r\to\infty$ gives a spectral weight
comparable to $w_{s,A}$. Indeed, the two scales are comparable on bounded
intervals by continuity and positivity, and near infinity by hypothesis, so
\eqref{eq:profile:comparable-arguments} gives the comparison of the weights
on all of $\R^d$. It follows that the weights are integrable for the same
parameters and that their second moments are finite for the same parameters,
giving the same Lipschitz criterion in Proposition~\ref{prop:spectral-kernel}.
Whenever the weights are integrable, their comparison persists after
normalization in \eqref{eq:fourier-density}, so the corresponding kernel
discrepancies are comparable as well. We can therefore apply
Section~\ref{sec:comparable} to transfer the sharp inverse orders obtained
for $w_{s,A}$ in Section~\ref{sec:inverse-results} to the new kernel.
\end{remark}

To state exactly when these features are Lipschitz, put
$s_{\mathrm F}=1+d/2$.
\begin{proposition}[Lipschitz admissibility]\label{prop:spectral-kernel}
The profile feature map $\Phi_{s,A}$ is Lipschitz on a ball of positive
radius if and only if
\begin{equation}\label{eq:family-lipschitz-range}
 s>s_{\mathrm F},\qquad\text{or}\qquad
 s=s_{\mathrm F}\ \text{and }A\text{ is admissible}.
\end{equation}
\end{proposition}
We prove Proposition~\ref{prop:spectral-kernel} in
Appendix~\ref{app:profile-calculus}.

In particular, at the
critical exponent $s=s_{\mathrm F}$, we can see explicitly why
the refinement matters: with $A\equiv1$, the spectral density has an
infinite second moment and the corresponding feature map is not
Lipschitz, whereas by choosing an admissible profile we obtain Lipschitz
features while keeping the same polynomial decay exponent.

\subsection{Assembled feature maps}
\label{sec:assembled-family}
We now combine rescaled copies of any fixed Lipschitz feature map from
the profile family, allowing their coefficients to vary across scales
while retaining Lipschitz continuity. Fix a spectral profile $A_\ast$ and an exponent $s_\ast$ satisfying
the Lipschitz criterion \eqref{eq:family-lipschitz-range}, and put
\[
 q_\ast=q_{s_\ast,A_\ast},\qquad
 H_\ast=L^2(q_\ast;\R^2),\qquad \Phi_\ast=\Phi_{q_\ast},
\]
where we use the Fourier realization
\eqref{eq:fourier-feature-map} on all of $\R^d$.
By this choice, Propositions~\ref{prop:spectral-kernel}
and~\ref{prop:general-spectral-kernel} give a finite second moment
and the global Lipschitz bound
\[
 \Lip(\Phi_\ast)\le L_\ast,
 \qquad L_\ast^2=\int_{\R^d}|\omega|^2q_\ast(\omega)\,\dd\omega<\infty.
\]
To combine the copies of $H_\ast$, we use the Hilbert direct sum
\[
 H_\oplus:=\bigoplus_{j\ge0}H_\ast
 =\left\{(v_j)_{j\ge0}:v_j\in H_\ast,\quad
       \sum_{j\ge0}\|v_j\|_{H_\ast}^2<\infty\right\},
\]
equipped with the norm
\[
 \|(v_j)_{j\ge0}\|_{H_\oplus}^{\,2}
 =\sum_{j\ge0}\|v_j\|_{H_\ast}^2.
\]
To keep the Lipschitz bound independent of $j$, we multiply
$\Phi_\ast(2^jx)$ by $2^{-j}$, compensating for the factor $2^j$
introduced by the dilation. For a sequence $\mathbf a=(a_j)_{j\ge0}$
with $a_j\ge0$ and $0<\sum_{j\ge0}a_j<\infty$, we therefore define
\begin{equation}\label{eq:universal:assembled-features}
 \Phi_\ast[\mathbf a](x)
 =\bigl(\sqrt{a_j}\,2^{-j}\Phi_\ast(2^jx)\bigr)_{j\ge0}
 \in H_\oplus,\qquad x\in\R^d.
\end{equation}
Throughout the results on this assembled family, the base parameters
$(s_\ast,A_\ast)$ remain fixed, so we mark them by $\ast$ in
$\Phi_\ast[\mathbf a]$ and suppress them in the associated weights and
moduli below.

\begin{proposition}[Sums of dilated profile features]
\label{prop:universal:assembly}
For every fixed base $(s_\ast,A_\ast)$ and every sequence $\mathbf a$
as above, the map
\eqref{eq:universal:assembled-features} is well defined and satisfies
\begin{equation}\label{eq:universal:assembly-bounds}
 \|\Phi_\ast[\mathbf a](x)\|_{H_\oplus}^2=\sum_{j\ge0}a_j2^{-2j},\qquad
 \Lip(\Phi_\ast[\mathbf a])^2\le L_\ast^2\sum_{j\ge0}a_j.
\end{equation}
Its kernel has the positive, radially nonincreasing spectral weight
\begin{equation}\label{eq:universal:assembled-weight}
 w_{\mathbf a}(\omega)
 =\sum_{j\ge0}a_j2^{-(d+2)j}q_\ast(2^{-j}\omega),
\end{equation}
which is integrable and has finite second moment. For every finite
signed measure $\lambda$,
\[
 \varepsilon_{\Phi_\ast[\mathbf a]}(\lambda)^2
 =(2\pi)^d E_{w_{\mathbf a}}(\lambda)^2.
\]
In particular, this mean embedding distinguishes finite signed measures.
\end{proposition}

We prove Proposition~\ref{prop:universal:assembly} in Appendix~\ref{app:assembled-features}.

To identify the assembled kernel with the Fourier construction of
Section~\ref{sec:fourier-kernel}, we write it as
$Z_{w_{\mathbf a}}k_{q_{w_{\mathbf a}}}$, where
$Z_{w_{\mathbf a}}=\sum_j a_j2^{-2j}$. We treat the inverse bounds and their sharpness together with
those of the profile weights in Sections~\ref{sec:spectral-family}
and~\ref{sec:spectral-sharpness}.

\section{Oscillatory witnesses}
\label{sec:general-witnesses}

To determine whether an inverse bound of the form
\eqref{eq:inverse-problem} can be improved, we need pairs of
probability measures whose integration error remains large while their
feature discrepancy is small. For this purpose, we
look for pairs of measures which allow us to separate the test error and the discrepancy bound into contributions
from individual perturbations, so that we can vary their amplitudes
and compare the resulting sums.
We construct such pairs by extending Example~6 of Sriperumbudur et al.~\cite{sriperumbudur2010},
who use a single trigonometric perturbation of a density to study how the kernel
discrepancy varies with its frequency: we perturb a fixed smooth density with a sum of trigonometric functions, imposing zero means
with respect to the density to preserve mass and bounding the sum of the
amplitudes to preserve nonnegativity. When we use the oscillations as test functions, we then recover the individual amplitudes
via orthogonality with respect to the density, obtaining a lower bound for total variation
and, after rescaling the tests to satisfy the smoothness requirement,
for $D_\beta$.

We formulate this construction for continuous Hilbert feature maps in
Proposition~\ref{prop:general-oscillatory-witnesses}, so that we can apply it both to our profile and assembled kernels and to
arbitrary Lipschitz maps.
For a compact set $K\subset\operatorname{int}\B^d$ and $B>0$, write
$\mathcal P(K,B)\subset\mathcal P(K)$ for the measures with smooth
densities bounded by $B$.

\begin{proposition}[Oscillatory witnesses for Hilbert feature maps]
\label{prop:general-oscillatory-witnesses}
There exist a compact set $K\subset\operatorname{int}\B^d$, a smooth
probability density $\rho$ supported in $K$, and constants $n_0>1$, $B>0$,
all depending only on $d$, with the following properties. For $j\ge1$,
set
\begin{equation}\label{osc:frequency-sets}
 \begin{split}
 \Gamma_j&=\{\mathbf m\in\mathbb Z^d:2^j\le m_1<2^{j+1},\quad
                 0\le m_l<2^j\ \text{for }2\le l\le d\},\\
 n_j&=n_0 2^j,\qquad h_j=n_j^{-1}.
 \end{split}
\end{equation}
At each scale $j$, choose any vector $\mathbf m^{(j)}\in\Gamma_j$
and put $u_j(x)=\cos(n_0\mathbf m^{(j)}\cdot x)$.
For a continuous map $\Phi:\B^d\to H$ into a real Hilbert space,
define
\begin{equation}\label{osc:individual-coefficients}
 e_j(\Phi)=\left\|\int\rho(x)u_j(x)\Phi(x)\dd x\right\|_H.
\end{equation}
For every finite nonempty set $I\subset\{1,2,\ldots\}$ and amplitudes
$\theta_j\ge0$, $j\in I$, with $0<\sum_{j\in I}\theta_j\le1$, every choice of
signs $\sigma_j\in\{-1,1\}$ defines probability measures
$\mathsf{P}_\sigma,\mathsf{Q}_\sigma\in\mathcal P(K,B)$ with densities
\[
 p_\sigma=\rho\left(1+\sum_{j\in I}\theta_j\sigma_j u_j\right),
 \qquad
 q_\sigma=\rho\left(1-\sum_{j\in I}\theta_j\sigma_j u_j\right).
\]
For every $\beta>0$, their difference $\lambda_\sigma=\mathsf{P}_\sigma-\mathsf{Q}_\sigma$
satisfies
\begin{equation}\label{eq:general-oscillatory-witnesses}
 D_\beta(\lambda_\sigma)
 \ge b_\beta
 \begin{cases}
 \displaystyle\sum_{j\in I}\theta_jh_j^\beta,&\beta\notin\mathbb N,\\
 \displaystyle\max_{j\in I}\theta_jh_j^\beta,&\beta\in\mathbb N,
 \end{cases}
 \qquad
 \|\lambda_\sigma\|_{\TV}
 \ge\max_{j\in I}\theta_j,
\end{equation}
where $b_\beta>0$ depends only on $d$ and $\beta$.
For the same set $I$ and amplitudes, there is a choice of signs,
independent of $\beta$, for which
\begin{equation}\label{eq:general-oscillatory-discrepancy}
 \varepsilon_\Phi(\lambda_\sigma)
 \le2\left(\sum_{j\in I}\theta_j^2e_j(\Phi)^2\right)^{1/2}.
\end{equation}
\end{proposition}

The proof of Proposition~\ref{prop:general-oscillatory-witnesses} is given in Appendix~\ref{app:oscillatory-construction}.

\begin{remark}\label{rem:oscillatory:frequency-sets}
The definition of the sets $\Gamma_j$ in \eqref{osc:frequency-sets} is
driven by technical convenience: nothing below depends on their exact
shape, only on their dyadic size and on the special role of the first
coordinate. All vectors in $\Gamma_j$ have comparable length,
$2^j\le|\mathbf m|\le\sqrt{d+3}\,2^j$, so the frequencies $n_0\mathbf m$
lie between $n_j$ and $\sqrt{d+3}\,n_j$. A single scale $h_j=n_j^{-1}$
therefore controls the whole block, whatever
$\mathbf m^{(j)}\in\Gamma_j$ we choose, with comparison constants
depending only on $d$, resulting in $h_j^\beta\asymp2^{-\beta j}$. The
first coordinate, chosen arbitrarily, is separated from the others so that
it alone carries the size of the frequency, a role used both in the
orthogonality of Appendix~\ref{app:oscillatory-construction} and in the
Bessel estimate of Appendix~\ref{app:oscillatory-selection}.
\end{remark}

\section{Cutoff moduli and optimized witnesses}
\label{sec:cutoff-witnesses}
This section develops the technical core of our approach, providing a
discrete framework in which we will compare witness bounds, inverse
estimates and integral conditions. We establish the general estimates
here before applying them in Section~\ref{sec:sharpness-obstructions}, where
their roles in sharpness and universal realization will become clear.

For a continuous Hilbert feature map $\Phi:\B^d\to H$, we express the
objective described in Section~\ref{sec:general-witnesses} through the
worst-case test error $R_{\Phi,\beta}(t)$ of
\eqref{eq:universal:worst-case-modulus}, the largest test error compatible
with a discrepancy limit $t$.
Recall from Section~\ref{sec:introduction} that if $\psi$ satisfies
\eqref{eq:inverse-problem} with $M_0=2$, then
\eqref{eq:universal:worst-case-modulus} gives
$R_{\Phi,\beta}(t)\le C\psi(t)$ for $0\le t\le t_0$, and that $\psi$ is
attainable when some Lipschitz Hilbert feature map realizes it.
For a fixed map $\Phi$, the same
inequality shows that any lower bound for $R_{\Phi,\beta}$ restricts how rapidly
an inverse modulus for that map can decay.

\subsection{Coefficient costs and amplitude optimization}
\label{sec:strategy-witnesses}
To obtain lower bounds for $R_{\Phi,\beta}$, we return to the pairs of
probability measures constructed in Section~\ref{sec:general-witnesses}.
Proposition~\ref{prop:general-oscillatory-witnesses} bounds their test error
from below and their discrepancy from above in terms of the chosen
oscillations and their amplitudes, which we can therefore use to control
the two quantities entering the definition of $R_{\Phi,\beta}$.

The construction allows us to choose the frequency vectors within the
sets $\Gamma_j$, the finite set of scales and their nonnegative
amplitudes, whose sum must be at most one, while keeping the density and
the probability class fixed. Since the constants in the bounds are
independent of these choices, we can vary these parameters when
constructing the lower bounds. Here we study the choice of scales and amplitudes, leaving the frequency
vectors $\mathbf m^{(j)}\in\Gamma_j$ to the two places where they are
chosen: explicitly, as $\mathbf m^{(j)}=2^je_1=(2^j,0,\ldots,0)$, for the profile and
assembled families (Theorem~\ref{thm:spectral-sharpness}, proved in
Appendix~\ref{app:profile-sharpness}), and tailored to
the given map for an arbitrary Lipschitz one
(Lemma~\ref{lem:ulog-summability}).

To isolate the role of the individual oscillatory discrepancies in
Proposition~\ref{prop:general-oscillatory-witnesses} while avoiding
complications when they vanish, we write the amplitude calculation in terms
of an arbitrary positive sequence $\mathbf c=(c_j)_{j\ge0}$ satisfying
\[
 e_{j+1}(\Phi)^2
 =\varepsilon_\Phi(\rho u_{j+1}\dd x)^2
 \le c_j,\qquad j\ge0.
\]
We discuss the choice of $\mathbf c$ for the profile and assembled families
in Section~\ref{sec:strategy-coefficients} and for an arbitrary Lipschitz map
in Section~\ref{sec:strategy-modulus}.

For noninteger $\beta$ and nonnegative amplitudes satisfying
$0<\sum_{j=0}^J\theta_{j+1}\le1$, Proposition~\ref{prop:general-oscillatory-witnesses}
supplies a probability difference satisfying
\begin{equation}\label{eq:universal:optimized-witness-pairing}
 \begin{gathered}
 D_\beta(\lambda_\sigma)
 \ge b_\beta(2n_0)^{-\beta}
       \sum_{j=0}^J2^{-\beta j}\theta_{j+1},\\
 \varepsilon_\Phi(\lambda_\sigma)
 \le2\left(\sum_{j=0}^J\theta_{j+1}^2c_j\right)^{1/2}.
 \end{gathered}
\end{equation}
In the first bound, the right-hand side is the integration error
of $\lambda_\sigma$ against the oscillatory test used to prove
Proposition~\ref{prop:general-oscillatory-witnesses}, which belongs to the
unit test class, and the factors $2^{-\beta j}$ come from rescaling
the oscillations to satisfy this unit bound.

With $\beta$ and $\mathbf c$ fixed, we choose the amplitudes (up to a scale factor) to
make the discrepancy bound as small as possible relative to the test
contribution. We illustrate this choice for noninteger $\beta$, when the
test contribution is a sum; see Appendix~\ref{osc:app-choices} for the
maximum required at integer smoothness.

Writing
\[
 S(\theta)=\sum_{j=0}^J2^{-\beta j}\theta_{j+1},
 \qquad
 V(\theta)^2=\sum_{j=0}^J\theta_{j+1}^2c_j
\]
for the test sum and the quadratic sum in these bounds, we seek a constant
$C_J$, independent of the amplitudes, such that
$S(\theta)^2\le C_JV(\theta)^2$.
Applying Cauchy--Schwarz to the factors $\theta_{j+1}\sqrt{c_j}$ and
$2^{-\beta j}/\sqrt{c_j}$ gives
\[
 \left(\sum_{j=0}^{J}\theta_{j+1}\sqrt{c_j}\,
       \frac{2^{-\beta j}}{\sqrt{c_j}}\right)^2
 = S(\theta)^2
 \le\left(\sum_{j=0}^{J}\frac{2^{-2\beta j}}{c_j}\right)V(\theta)^2.
\]
We denote the coefficient in this inequality by
$\mathcal Q_{\mathbf c,\beta}(J)$, extending the definition to include
the corresponding maximum at integer smoothness (see Appendix~\ref{osc:app-choices}):
\begin{equation}\label{eq:response-cost}
 \mathcal Q_{\mathbf c,\beta}(J)=
 \begin{cases}
 \displaystyle\sum_{j=0}^J\frac{2^{-2\beta j}}{c_j},
       &\beta\notin\mathbb N,\\[6pt]
 \displaystyle\max_{0\le j\le J}\frac{2^{-2\beta j}}{c_j},
       &\beta\in\mathbb N,
 \end{cases}
 \qquad J\ge0.
\end{equation}
In the noninteger case considered here, taking square roots yields
\[
 S(\theta)\le\sqrt{\mathcal Q_{\mathbf c,\beta}(J)}\,V(\theta),
\]
and equality in this Cauchy--Schwarz comparison is attained by choosing
\[
 \theta_{j+1}=\kappa\frac{2^{-\beta j}}{c_j},\qquad0\le j\le J,
\]
where $\kappa>0$ fixes the common amplitude scale. This choice gives
\[
 S(\theta)=\kappa\mathcal Q_{\mathbf c,\beta}(J),
 \qquad
 V(\theta)^2=\kappa^2\mathcal Q_{\mathbf c,\beta}(J),
\]
so the ratio $S(\theta)^2/V(\theta)^2$ equals
$\mathcal Q_{\mathbf c,\beta}(J)$, which is therefore the smallest constant $C_J$ for which
the quadratic comparison holds for every admissible choice of amplitudes.

Substituting these identities into
\eqref{eq:universal:optimized-witness-pairing}, we obtain
\[
 D_\beta(\lambda_\sigma)\gtrsim\kappa\mathcal Q_{\mathbf c,\beta}(J),
 \qquad
 \varepsilon_\Phi(\lambda_\sigma)
 \le2\kappa\sqrt{\mathcal Q_{\mathbf c,\beta}(J)}.
\]

For our kernel families, the coefficient cost $\mathcal Q_{\mathbf c,\beta}(J)$ will acquire a concrete
interpretation in Section~\ref{sec:inverse-results}, where retaining
progressively more frequency bands produces functions in the RKHS that
approximate the smooth tests.

Plugging these inequalities into the definition of $R_{\Phi,\beta}$ gives
us the lower bound sought at the beginning of this section,
\[
 R_{\Phi,\beta}\!\left(2\kappa\sqrt{\mathcal Q_{\mathbf c,\beta}(J)}\right)
 \gtrsim \kappa\mathcal Q_{\mathbf c,\beta}(J).
\]
Since the witnesses and the bounds depend on $J$ and $\kappa$, we must
choose these parameters for each sufficiently small discrepancy limit $t>0$, ensuring that
$2\kappa\sqrt{\mathcal Q_{\mathbf c,\beta}(J)}\le t$
and expressing the resulting lower bound in terms of $t$. We make this
choice in Section~\ref{osc:amplitude-choices}, once the discretization of
Section~\ref{sec:abstract-cutoff} is in place.

\subsection{The discrete cutoff formula}
\label{sec:abstract-cutoff}
We now introduce the discretization that we will use to control inverse
moduli and to characterize which ones are attainable. On the one hand,
given a fixed feature map $\Phi$, we seek a map from our kernel families
whose inverse modulus $\psi$ is controlled by the worst-case test error of
$\Phi$: for each sufficiently small $t>0$ there is a witness
$\lambda_\sigma$ with $\varepsilon_\Phi(\lambda_\sigma)\le t$ and
$\psi(t)\lesssim D_\beta(\lambda_\sigma)\le R_{\Phi,\beta}(t)$. On the other hand, we seek
necessary and sufficient integral conditions for an inverse modulus to
be attainable by a Lipschitz Hilbert feature map on differences of
probability measures.

The discretization lets us treat both questions in terms of sequences.
It relates the witness bounds to the coefficients $\mathbf c$ introduced in
Section~\ref{sec:strategy-witnesses}.

We fix
$\beta>0$, let $Q=(Q_J)_{J\ge0}$ be a positive nondecreasing
sequence of finite numbers, and define
\begin{equation}\label{eq:abstract-cutoff-modulus}
 L_J(t)=2^{-\beta J}+t\sqrt{Q_J},\qquad
 \Psi_Q(t)=\min\{1,\inf_{J\ge0}L_J(t)\},\qquad t\ge0.
\end{equation}
For our kernel families, $Q_J$ will be determined by the spectral weight on
the frequency bands $0,\dots,J$, and at discrepancy level $t$ the part of the
test error carried by those frequencies will be $t\sqrt{Q_J}$.
When $Q$ is the coefficient cost \eqref{eq:response-cost}, we write the
corresponding modulus
$\responsePsi_{\mathbf c,\beta}(t)=\Psi_{\mathcal Q_{\mathbf c,\beta}}(t)$
for $t\ge0$.
Because each coefficient cost is finite, positive and nondecreasing
in $J$, the properties established below apply to it without any assumption
on the limit or summability of $c_j$.
Note that both $L_J$ and $\Psi_Q$ depend on $\beta$ through the term
$2^{-\beta J}$, which we suppress for notational convenience; it is kept in
$\responsePsi_{\mathbf c,\beta}$ because the cost itself carries it, and
because a single choice of $\mathbf c$ will later serve a whole range of
$\beta$.

For small $t>0$, we choose a cutoff $J=J(t)$ for which $L_J(t)$
estimates the infimum in \eqref{eq:abstract-cutoff-modulus} up to a
fixed factor. The two nonnegative terms satisfy
\begin{equation}\label{eq:cutoff-maximum-comparison}
 \max\{2^{-\beta J},\,t\sqrt{Q_J}\}
 \le L_J(t)
 \le2\max\{2^{-\beta J},\,t\sqrt{Q_J}\}.
\end{equation}
Keeping $0<t\le1/\sqrt{Q_0}$ fixed, we vary the cutoff $J$ to make the larger of the
two contributions as small as possible. For the indices satisfying
$2^{-\beta J}\ge t\sqrt{Q_J}$, the maximum in
\eqref{eq:cutoff-maximum-comparison} equals $2^{-\beta J}$ and decreases
as $J$ increases. For the subsequent indices, the maximum equals
$t\sqrt{Q_J}$ and is nondecreasing as $J$ increases. Since increasing
$J$ reduces the maximum in the first regime but cannot reduce it in
the second, we select the largest index
satisfying $2^{-\beta J}\ge t\sqrt{Q_J}$, and then verify how closely
$L_J(t)$ estimates the infimum.

Solving this inequality for $t$ gives the thresholds
\begin{equation}\label{eq:cutoff-thresholds}
 \tau_J=\frac{2^{-\beta J}}{\sqrt{Q_J}},\qquad
 \tau_J\sqrt{Q_J}=2^{-\beta J},\qquad
 L_J(\tau_J)=2\,2^{-\beta J}.
\end{equation}

We now use this grid to estimate $\Psi_Q(t)$ on each interval $(\tau_{J+1},\tau_J]$.
By monotonicity of $Q$, we have
\[
 \frac{\tau_{J+1}}{\tau_J}
 =2^{-\beta}\sqrt{\frac{Q_J}{Q_{J+1}}}
 \le2^{-\beta}<1,
\]
so the thresholds decrease strictly to zero and every $t\in(0,\tau_0]$
belongs to a unique interval $(\tau_{J+1},\tau_J]$. We select the
corresponding index $J$, which is the last index for which
$t\sqrt{Q_J}\le2^{-\beta J}$, and consequently obtain
\[
 2^{-\beta J}\le L_J(t)\le2\,2^{-\beta J}.
\]
To verify that this choice also controls the infimum, we compare all
the other lines with these bounds. For $k\le J$, the intercept of
$L_k$ is at least $2^{-\beta J}$, whereas for $k\ge J+1$, monotonicity
of $Q$ and the inequality $t>\tau_{J+1}$ give
\[
 L_k(t)\ge t\sqrt{Q_k}\ge t\sqrt{Q_{J+1}}
 >\tau_{J+1}\sqrt{Q_{J+1}}=2^{-\beta(J+1)}.
\]
Consequently, for the fixed $t$ and the index $J$ selected by
$\tau_{J+1}<t\le\tau_J$, we have $L_k(t)\ge2^{-\beta(J+1)}$
for every $k\ge0$, while the selected line satisfies
$L_J(t)\le2\,2^{-\beta J}$. Since both $1$ and $\inf_{k\ge0}L_k(t)$ are at least
$2^{-\beta(J+1)}$, definition \eqref{eq:abstract-cutoff-modulus} gives
\[
 \Psi_Q(t)=\min\left\{1,\inf_{k\ge0}L_k(t)\right\}
 \ge2^{-\beta(J+1)}.
\]
Combining this with $\Psi_Q(t)\le L_J(t)\le2\,2^{-\beta J}$, we obtain
\[
 \Psi_Q(t)\le L_J(t)
 \le2\,2^{-\beta J}
 =2^{\beta+1}2^{-\beta(J+1)}
 \le2^{\beta+1}\Psi_Q(t),
 \qquad \tau_{J+1}<t\le\tau_J.
\]
We can therefore estimate the modulus from the interval containing
$t$, without requiring the selected line to attain the infimum or the
thresholds to be intersections of consecutive lines.

\Needspace{20\baselineskip}
The following lemma collects the properties of this grid and shows how to
build a similar one for a general modulus.
In particular, given an inverse modulus $\psi$ as in part~\ref{item:discrete:recovery}, we can construct a grid in a similar fashion, obtaining a cost sequence $Q_\psi$ such that
$\Psi_{Q_\psi}(t)\asymp\psi(t)/\psi(t_0)$ on $[0,t_0]$.
In Section~\ref{sec:strategy-modulus} we will determine how rapidly the level points $\tau_j$
must decrease for the inverse bound by $\psi$ to be attainable. Since
$\psi(t)/\psi(t_0)\asymp 2^{-\beta j}$ throughout $(\tau_{j+1},\tau_j]$, we can express
the resulting necessary and sufficient summability conditions as integral conditions on $\psi$.

\begin{lemma}[Discretization of inverse moduli]
\label{lem:cutoff-discretization}
Let $\beta>0$, and let $Q$, $\Psi_Q$ and $\tau_j$ be as in
\eqref{eq:abstract-cutoff-modulus} and \eqref{eq:cutoff-thresholds}.
\begin{enumerate}[label=(\roman*),font=\normalfont,leftmargin=*,itemsep=4pt]
\item\label{item:discrete:forward}
\emph{Grid estimates.} The thresholds decrease to zero. For each $j\ge0$,
\[
 \begin{aligned}
 \Psi_Q(t)&\asymp L_j(t)\asymp 2^{-\beta j}
     &&(\tau_{j+1}<t\le\tau_j),\\
 2^{-\beta j}&\le\Psi_Q(\tau_j)\le\min\{1,2\,2^{-\beta j}\},
 \end{aligned}
\]
with constants depending only on $\beta$.

\noindent \emph{Rescaling.} The modulus $\Psi_Q$ is nondecreasing, and for $C>0$ and $t\ge0$,
\[
 \min\{1,C\}\Psi_Q(t)\le\Psi_Q(Ct)\le\max\{1,C\}\Psi_Q(t).
\]

\noindent \emph{Cost comparison.} Let $\widetilde Q$ be another positive nondecreasing sequence of finite costs.
If $C>0$ satisfies $Q_j\le C\widetilde Q_j$ at every index, then
\[
 \Psi_Q(t)\le\max\{1,\sqrt C\}\Psi_{\widetilde Q}(t),\qquad t\ge0.
\]

\item\label{item:discrete:recovery}
Conversely, let $t_0\in(0,1)$ and let $\psi:[0,t_0]\to[0,\infty)$
be nondecreasing, positive on $(0,t_0]$, and continuous at zero with
$\psi(0)=0$. Suppose that $\psi(t)/t$ is nonincreasing. With
$r_0=\psi(t_0)$, define the level points of $\psi$ and their cost $Q=Q_\psi$ by
\[
 \tau_j=\max\{t\in[0,t_0]:\psi(t)\le r_0 2^{-\beta j}\},\qquad
 Q_\psi(j)=\left(\frac{2^{-\beta j}}{\tau_j}\right)^2.
\]
Then $Q_\psi$ is positive and nondecreasing, and $\Psi_{Q_\psi}(t)\asymp\psi(t)/r_0$ on $[0,t_0]$, with constants
depending only on $\beta$.
Since $2^{-\beta j}/\sqrt{Q_\psi(j)}=\tau_j$, the level grid of $\psi$ is precisely the threshold grid in \eqref{eq:cutoff-thresholds} for this cost, with $\tau_0=t_0$.
\end{enumerate}
\end{lemma}

We complete the proof in Appendix~\ref{app:cutoff-modulus}.

\subsection{Optimized oscillatory witnesses}
\label{osc:amplitude-choices}

We now put the pieces together, using the grid
\eqref{eq:cutoff-thresholds} with $Q_J=\mathcal Q_{\mathbf c,\beta}(J)$.
For each $0<t\le\tau_0$, we seek a witness $\lambda_\sigma$ with
$\varepsilon_\Phi(\lambda_\sigma)\le t$ such that
\[
 R_{\Phi,\beta}(t)\ge D_\beta(\lambda_\sigma)
 \gtrsim\responsePsi_{\mathbf c,\beta}(t).
\]
We do this for two purposes. For sharpness, we will show that when
$\mathbf c$ is chosen from the spectral weight of a profile or assembled
map $\Phi$ and $\psi$ denotes the inverse modulus obtained from that weight, we have $\responsePsi_{\mathbf c,\beta}\asymp\psi$.
The witness bound \eqref{eq:optimized-witness-lower-bound} then gives $R_{\Phi,\beta}(t)\gtrsim\psi(t)$ for all sufficiently small $t>0$, proving sharpness. For universality, we will use the coefficients $c_j$ bounding the squared oscillatory discrepancies $e_{j+1}(\Phi)^2$ of an
arbitrary Lipschitz map $\Phi$ to construct an assembled map whose
inverse modulus is bounded above by a constant multiple of
$\responsePsi_{\mathbf c,\beta}$.

We show the calculations for noninteger $\beta$, combining the threshold grid with
the amplitude calculation in Section~\ref{sec:strategy-witnesses}
and choosing the cutoff $J$ and the common amplitude factor $\kappa$ so
that $\varepsilon_\Phi(\lambda_\sigma)\le t$ and
$D_\beta(\lambda_\sigma)\gtrsim\responsePsi_{\mathbf c,\beta}(t)$. It therefore suffices to
satisfy
\[
 2\kappa\sqrt{\mathcal Q_{\mathbf c,\beta}(J)}\le t,
 \qquad
 \kappa\mathcal Q_{\mathbf c,\beta}(J)
 \gtrsim\responsePsi_{\mathbf c,\beta}(t).
\]

With the coefficient sequence $\mathbf c$ and the exponent $\beta$ fixed,
we use the threshold grid \eqref{eq:cutoff-thresholds} for
$Q_J=\mathcal Q_{\mathbf c,\beta}(J)$. For each $0<t\le\tau_0$, we
apply this grid to $t/2$ to absorb the factor $2$ in
\eqref{eq:universal:optimized-witness-pairing}, choosing the first
index $J$ with $\tau_J\le t/2$. Thus
\[
 \tau_J\le\frac t2<\tau_{J-1}.
\]
Since $t/2$ lies between these two thresholds, monotonicity and the
threshold bounds in Lemma~\ref{lem:cutoff-discretization}\ref{item:discrete:forward} give
\[
 2^{-\beta J}\le\responsePsi_{\mathbf c,\beta}(t/2)
 \le2\,2^{-\beta(J-1)}=2^{\beta+1}2^{-\beta J}.
\]
Applying the rescaling estimate in Lemma~\ref{lem:cutoff-discretization}\ref{item:discrete:forward} with factor
$2$, we then obtain
\[
 \responsePsi_{\mathbf c,\beta}(t/2)
 \le\responsePsi_{\mathbf c,\beta}(t)
 \le2\responsePsi_{\mathbf c,\beta}(t/2).
\]
We therefore have $\responsePsi_{\mathbf c,\beta}(t)\asymp2^{-\beta J}$,
with constants depending only on $\beta$.

With this index fixed, we choose the common amplitude factor
by requiring
\[
 \kappa\mathcal Q_{\mathbf c,\beta}(J)=2^{-\beta J},
 \qquad\text{that is,}\qquad
 \kappa=\frac{2^{-\beta J}}{\mathcal Q_{\mathbf c,\beta}(J)}.
\]
In Step~2 of Appendix~\ref{osc:app-choices}, we verify that this choice
satisfies $\sum_{j=0}^J\theta_{j+1}\le1$, as required for the probability
construction. Moreover, it satisfies both requirements above, since
\[
 2\kappa\sqrt{\mathcal Q_{\mathbf c,\beta}(J)}=2\tau_J\le t,
 \qquad
 \kappa\mathcal Q_{\mathbf c,\beta}(J)=2^{-\beta J}
 \asymp\responsePsi_{\mathbf c,\beta}(t).
\]
Combining these identities with
\eqref{eq:universal:optimized-witness-pairing}, we obtain a probability
difference admissible in \eqref{eq:universal:worst-case-modulus} whose
integration error against the same admissible oscillatory test is
comparable to $\responsePsi_{\mathbf c,\beta}(t)$, and hence
\begin{equation}\label{eq:optimized-witness-lower-bound}
 R_{\Phi,\beta}(t)\ge D_\beta(\lambda_\sigma)
 \gtrsim\responsePsi_{\mathbf c,\beta}(t),\qquad0<t\le\tau_0.
\end{equation}

When $c_j\to0$, we can also keep the total variation bounded away
from zero by adding an auxiliary oscillation of fixed amplitude
at a sufficiently high frequency, where its discrepancy
contribution is small, as detailed in Step~3 of
Appendix~\ref{osc:app-choices}.

The following corollary summarizes this construction
and the lower bound \eqref{eq:optimized-witness-lower-bound}
for every $\beta>0$.

\begin{corollary}[Optimized oscillatory witnesses]
\label{cor:oscillatory:choices}
Let $\rho$, $h_j$, $u_j$, $K$ and $B$ be as in
Proposition~\ref{prop:general-oscillatory-witnesses}. Fix a continuous
map $\Phi:\B^d\to H$ and the oscillations $u_j$, so that the
coefficients $e_j(\Phi)$ in \eqref{osc:individual-coefficients} are
fixed. Fix a positive sequence $\mathbf c=(c_j)_{j\ge0}$ such that
\[
 e_{j+1}(\Phi)^2\le c_j\quad(j\ge0),
 \qquad c_j\longrightarrow0.
\]
For every $\beta>0$, use the cost in \eqref{eq:response-cost} and $\responsePsi_{\mathbf c,\beta}$ as defined after \eqref{eq:abstract-cutoff-modulus}.
Put $\tau_J=2^{-\beta J}/\sqrt{\mathcal Q_{\mathbf c,\beta}(J)}$
and $d_\ast=b_\beta(2n_0)^{-\beta}/4$. For every $J\ge0$,
there are $\mathsf{P}_J,\mathsf{Q}_J\in\mathcal P(K,B)$ whose difference
$\lambda_J=\mathsf{P}_J-\mathsf{Q}_J$ satisfies
\begin{equation}\label{eq:response-witnesses}
 \varepsilon_\Phi(\lambda_J)\le\tau_J,
 \qquad D_\beta(\lambda_J)\ge d_\ast2^{-\beta J},
 \qquad \tfrac12\le\|\lambda_J\|_{\TV}\le2.
\end{equation}
Consequently, for every $0<t\le\tau_0$, there are
$\mathsf{P}_t,\mathsf{Q}_t\in\mathcal P(K,B)$ such that $\lambda_t=\mathsf{P}_t-\mathsf{Q}_t$
satisfies
\begin{equation}\label{eq:response-continuous-witnesses}
 \varepsilon_\Phi(\lambda_t)\le t,
 \qquad D_\beta(\lambda_t)
       \ge2^{-\beta-1}d_\ast\responsePsi_{\mathbf c,\beta}(t),
 \qquad \tfrac12\le\|\lambda_t\|_{\TV}\le2.
\end{equation}
\end{corollary}

We complete the proof in Appendix~\ref{osc:app-choices}.

\section{Main results}
\label{sec:sharpness-obstructions}

\subsection{Ideas behind sharpness and universality}
\label{sec:inverse-strategy}
We now lay out the main ideas behind the sharpness and universality arguments in the following order: how to use the witnesses to establish sharpness of the inverse modulus
for a map from our kernel families (Section~\ref{sec:strategy-coefficients});
how to use the level grid to derive necessary integral conditions
for an inverse bound to be attainable by a Lipschitz feature map
(Section~\ref{sec:strategy-modulus});
how to use assemblies of a fixed base to realize every such inverse bound
(Section~\ref{sec:strategy-assembly}).

\subsubsection{Sharpness for profile and assembled maps}
\label{sec:strategy-coefficients}
Consider a profile or assembled map $\Phi$ with spectral weight $w$.
In Section~\ref{sec:general-inverse} we will partition frequency space
into disjoint bands $\mathcal A_j$, $j\ge0$, so that, as anticipated in
Section~\ref{sec:strategy-witnesses}, we can approximate a given test function
by retaining the bands up to $J$. Computing their cost $Q_{w,\beta}(J)$
gives us an explicit choice of the sequence $Q_J$ in
\eqref{eq:abstract-cutoff-modulus}, with which we control the inverse
modulus of $\Phi$ by
\[
 R_{\Phi,\beta}(t)\lesssim
 \Psi_{w,\beta}(t)=\min\left\{1,\inf_{J\ge0}
       \left(2^{-\beta J}+t\sqrt{Q_{w,\beta}(J)}\right)\right\},
 \qquad t\ge0.
\]

Moreover, we will show that
\begin{equation}\label{eq:spectral-witness-coefficients}
 e_{j+1}(\Phi)^2\le c_j=C_w\operatorname*{ess\,inf}_{\omega\in\mathcal A_j}w(\omega),
 \qquad
 \mathcal Q_{\mathbf c,\beta}(J)=Q_{w,\beta}(J)/C_w,
\end{equation}
with $C_w>0$ independent of $j$. With this choice, comparison in
\eqref{eq:abstract-cutoff-modulus} gives the required relation
$\responsePsi_{\mathbf c,\beta}\asymp\Psi_{w,\beta}$.
Applying the witness estimate of Corollary~\ref{cor:oscillatory:choices}
to these coefficients, we obtain
the matching lower bound and hence $R_{\Phi,\beta}(t)\asymp\Psi_{w,\beta}(t)$
for all sufficiently small $t>0$.

\subsubsection{From the level grid to the necessary integral criterion}
\label{sec:strategy-modulus}
Fix $\beta>0$ and $t_0\in(0,1)$, and let $\psi$ be an inverse modulus on
$[0,t_0]$. We would like to determine from $\psi$ alone whether there exists a
Lipschitz feature map $\Phi$ satisfying $R_{\Phi,\beta}(t)\lesssim\psi(t)$
throughout this interval. For this purpose we may replace $\psi$
by its reduced modulus $\widehat\psi\le\psi$, for which $\widehat\psi(t)/t$
is nonincreasing, while preserving the inverse bound with the same constant
(Lemma~\ref{lem:inverse-modulus-reduction}). We continue to write $\psi$ for the
reduced modulus and assume $r_0=\psi(t_0)>0$.

For the level grid $(\tau_j)$
of Lemma~\ref{lem:cutoff-discretization}\ref{item:discrete:recovery}, the
associated cost $Q_\psi(j)=2^{-2\beta j}/\tau_j^2$ satisfies
$\Psi_{Q_\psi}\asymp\psi/r_0$ on $[0,t_0]$.
In other words, we can recover $\psi/r_0$ up to constants from its level grid.
To study which inverse bounds are attainable, we compare the rate at which the
levels $\tau_j$ decay with the geometric decay $2^{-s_{\mathrm F}j}$, whose
role we will explain below. We measure their
relative decay by the squared ratio
\[
 v_j=\left(\frac{\tau_j}{2^{-s_{\mathrm F}j}}\right)^2
    =\frac{2^{2(s_{\mathrm F}-\beta)j}}{Q_\psi(j)},
 \qquad s_{\mathrm F}=1+d/2.
\]

To see what this comparison means for the inverse bound, fix a discrepancy
$0<t\le t_0$. In Section~\ref{sec:abstract-cutoff} we chose $J(t)$ as the last
index for which $\tau_j\ge t$, so that $\psi(t)/r_0\asymp 2^{-\beta J(t)}$.
On the geometric reference grid, the corresponding cutoff $J_{\mathrm F}(t)$
satisfies $2^{-s_{\mathrm F}(J_{\mathrm F}(t)+1)}<t\le 2^{-s_{\mathrm F}J_{\mathrm F}(t)}$,
so evaluating $2^{-\beta j}$ at this cutoff gives the power modulus
$t^{\beta/s_{\mathrm F}}\asymp 2^{-\beta J_{\mathrm F}(t)}$. At the grid points
of $\psi$, we can read the comparison between the two moduli directly from
$v_j$, since $\psi(\tau_j)=r_0 2^{-\beta j}$ gives
\[
 \frac{\psi(\tau_j)}{r_0\,\tau_j^{\beta/s_{\mathrm F}}}
 =\left(\frac{2^{-s_{\mathrm F}j}}{\tau_j}\right)^{\beta/s_{\mathrm F}}
 =v_j^{-\beta/(2s_{\mathrm F})}.
\]
Thus, when $v_j\to\infty$, the level grid decays more slowly than the reference
grid and $\psi(t)=o(t^{\beta/s_{\mathrm F}})$, whereas when $v_j\to0$, the grid
decays faster and $t^{\beta/s_{\mathrm F}}=o(\psi(t))$.

To see how we can characterize the attainability of $\psi$ in terms of $(v_j)$,
consider first how we might choose a profile or assembled map to attain the bound.
As discussed in Section~\ref{sec:strategy-coefficients}, we have
$R_{\Phi,\beta}\lesssim\Psi_{w,\beta}$, so it suffices to find a spectral weight
$w$ with $Q_{w,\beta}(J)\lesssim Q_\psi(J)$ for every $J$. For the coefficients
in \eqref{eq:spectral-witness-coefficients}, the term with index $j$ in
\eqref{eq:response-cost} gives
\[
 \frac{2^{-2\beta j}}{c_j}
 \le \mathcal Q_{\mathbf c,\beta}(j)
 \lesssim Q_\psi(j)
 =\frac{2^{-2\beta j}}{\tau_j^2}.
\]
Hence $c_j\gtrsim\tau_j^2$, and by \eqref{eq:spectral-witness-coefficients}
we need $w\gtrsim\tau_j^2$ almost everywhere on $\mathcal A_j$.
For $j\ge1$, this band has volume of order $2^{dj}$, and
$|\omega|^2\asymp2^{2j}$ throughout the band. Since $d+2=2s_{\mathrm F}$,
we obtain
\[
 v_j=2^{2s_{\mathrm F}j}\tau_j^2
 \asymp \int_{\mathcal A_j}|\omega|^2\tau_j^2\,\dd\omega
 \lesssim \int_{\mathcal A_j}|\omega|^2w(\omega)\,\dd\omega.
\]
Summing over the disjoint bands gives $\sum_jv_j<\infty$, since the second
moment is finite for a Lipschitz spectral map by
Proposition~\ref{prop:general-spectral-kernel}.

On the other hand, Section~\ref{sec:cutoff-witnesses} suggests another way to approach
the question of whether a Lipschitz feature map can attain the bound by $\psi$.
We can look for a sequence $\mathbf c$ whose coefficient modulus satisfies
$\responsePsi_{\mathbf c,\beta}\lesssim\psi$, and ask when such coefficients exist.

Indeed, given a Lipschitz feature map $\Phi$, we will be able to select oscillation
frequencies as in Lemma~\ref{lem:ulog-summability} for which the squared discrepancies
admit positive majorants $c_j\ge e_{j+1}(\Phi)^2$ satisfying
$\sum_j2^{2s_{\mathrm F}j}c_j<\infty$. For these same coefficients, the witnesses
of Section~\ref{osc:amplitude-choices} give $\responsePsi_{\mathbf c,\beta}\lesssim
R_{\Phi,\beta}$ near zero. Thus, if $\Phi$ attains the bound by $\psi$, we can
find coefficients with this weighted summability for which
$\responsePsi_{\mathbf c,\beta}\lesssim\psi$.

We will then reconcile the two approaches by combining the coefficient criterion
of Lemma~\ref{lem:universal:coefficient-criterion} with the grid comparisons of
Lemma~\ref{lem:cutoff-integrals}. For $\beta<s_{\mathrm F}$, or for
$\beta=s_{\mathrm F}\in\mathbb N$, such a sequence $\mathbf c$ exists if and
only if $\sum_jv_j<\infty$. At the noninteger endpoint $\beta=s_{\mathrm F}$,
the corresponding condition is $\sum_j(j+1)v_j<\infty$, while for
$\beta>s_{\mathrm F}$ ordinary summability holds for every positive reduced
modulus. In particular, for $0<\beta\le s_{\mathrm F}$, divergence of the
corresponding series rules out the bound by $\psi$, since every Lipschitz map
attaining it would supply such a sequence.

We can now see why $2^{-s_{\mathrm F}j}$ is a critical rate of decay for the
level grid. On the reference grid itself $v_j=1$ at every scale, and for
$0<\beta\le s_{\mathrm F}$ the associated power $t^{\beta/s_{\mathrm F}}$ is
the first unattainable power (Corollary~\ref{cor:universal:power-log-rates}(i)).
Moreover, for a fixed reduced modulus $\psi$, the same exponent $s_{\mathrm F}$
marks the threshold beyond which summability becomes automatic. To see how
$\beta$ enters the criterion, recall that for each $j\ge1$ the grid point
$\tau_j$ moves toward zero as $\beta$ increases, since by construction
$\psi(\tau_j)=r_0 2^{-\beta j}$. Using this identity, we can write
\[
 v_j
 =\left(\frac{\tau_j}{\bigl(\psi(\tau_j)/r_0\bigr)^{s_{\mathrm F}/\beta}}\right)^2
 =\left(2^{(s_{\mathrm F}-\beta)j}\frac{r_0\tau_j}{\psi(\tau_j)}\right)^2.
\]
For $\beta<s_{\mathrm F}$, the ratio $r_0\tau_j/\psi(\tau_j)$ must decay fast
enough to offset the growing factor $2^{(s_{\mathrm F}-\beta)j}$ and make the
squares summable. Increasing $\beta$ relaxes this requirement in two ways:
the geometric factor grows more slowly, and we evaluate $t/\psi(t)$ at smaller
$\tau_j$, where its value can only decrease. At $\beta=s_{\mathrm F}$ the
geometric factor is exactly one. Even at the noninteger endpoint, where we sum
$(j+1)v_j$, the weight $j+1$ grows more slowly than the geometric weight
$2^{2(s_{\mathrm F}-\beta)j}$ present at every $\beta<s_{\mathrm F}$. A modulus
can therefore first become attainable at the endpoint after failing the
ordinary summability test for every smaller $\beta$.

Once $\beta>s_{\mathrm F}$, the geometric factor itself decays. Since
$\psi(t)/t$ is nonincreasing, $r_0\tau_j/\psi(\tau_j)\le t_0$, so
$v_j\le t_0^2\,2^{-2(\beta-s_{\mathrm F})j}$. The level grid of every positive
reduced modulus then decays faster than the reference grid by a geometric
factor, and summability is automatic.

We finally interpret the summability of $v_j$ in terms of the modulus $\psi$.
On $I_j=(\tau_{j+1},\tau_j]$, the values of $\psi$ stay within a factor
$2^\beta$ of $\psi(\tau_j)=r_0 2^{-\beta j}$, while
$\tau_{j+1}\le 2^{-\beta}\tau_j$ gives $\int_{I_j}t\,dt\asymp\tau_j^2$. Hence
\[
 \frac{v_j}{r_0^{2s_{\mathrm F}/\beta}}
 =\frac{\tau_j^2}{\psi(\tau_j)^{2s_{\mathrm F}/\beta}}
 \asymp
 \int_{I_j}\left(\frac{1}{\psi(t)^{s_{\mathrm F}/\beta}}\right)^2t\,dt.
\]
Since these intervals partition $(0,t_0]$, the series $\sum_jv_j$ converges
exactly when this integral is finite over $(0,t_0]$. At the noninteger
critical index, the condition $\sum_j(j+1)v_j<\infty$ is likewise equivalent
to finiteness of the integral with the additional weight $\ell(1/t)$,
as established in Lemma~\ref{lem:cutoff-integrals}\ref{item:grid:target-cost}.

\subsubsection{Sufficiency of the integral criterion and universal realization by assemblies}
\label{sec:strategy-assembly}
Suppose now that $\psi$ satisfies the necessary integral condition at a fixed
$\beta$. Can we construct a Lipschitz feature map attaining the bound by $\psi$?
For this direction, the coefficient criterion of Section~\ref{sec:strategy-modulus}
gives us control at every cutoff. Applying Lemma~\ref{lem:universal:coefficient-criterion}
with $Q_J=Q_\psi(J)$, we can choose one positive sequence $\mathbf c$ satisfying
\[
 \sum_{j\ge0}2^{2s_{\mathrm F}j}c_j<\infty,\qquad
 \mathcal Q_{\mathbf c,\beta}(J)\le C Q_\psi(J)
 \quad\text{for every }J\ge0.
\]
It therefore suffices to construct a Lipschitz map whose spectral weight is
bounded below by a constant times $c_j$ on each band $\mathcal A_j$, since
its cutoff cost will then be bounded by a constant times
$\mathcal Q_{\mathbf c,\beta}(J)$.

We can do this with dilates of any fixed
Lipschitz profile base $\Phi_\ast$ from Section~\ref{sec:assembled-family}.
Keeping the $j$th summand in the assembled weight
\eqref{eq:universal:assembled-weight}, we obtain
\[
 w_{\mathbf a}(\omega)
 \ge a_j2^{-2s_{\mathrm F}j}q_\ast(2^{-j}\omega)
 \gtrsim a_j2^{-2s_{\mathrm F}j},
 \qquad \omega\in\mathcal A_j.
\]
We therefore take $a_j=2^{2s_{\mathrm F}j}c_j$. With this choice the weighted
summability of the $c_j$ gives $\sum_j a_j<\infty$, as required for Lipschitz
continuity in Proposition~\ref{prop:universal:assembly}, while the lower bound
on each band gives
\[
 Q_{w_{\mathbf a},\beta}(J)
 \lesssim\mathcal Q_{\mathbf c,\beta}(J)
 \le C Q_\psi(J)
 \qquad\text{for every }J\ge0.
\]
Through the cutoff comparison of
Lemma~\ref{lem:cutoff-discretization}\ref{item:discrete:forward}, the inverse
estimate for the assembled weight will then give
$R_{\Phi_\ast[\mathbf a],\beta}(t)\lesssim\psi(t)$ throughout $[0,t_0]$.

So far we have chosen the assembly for a particular bound $\psi$ and a
particular test smoothness $\beta$. If instead we are given a Lipschitz
feature map $\Phi$, we will show that we can choose one assembly whose
inverse bounds are at least as good as those of $\Phi$ for every $\beta>0$.
In fact, we can use the coefficient sequence $\mathbf c$ obtained from
$\Phi$ in Section~\ref{sec:strategy-modulus}, since both the oscillation
frequencies and the majorants $c_j\ge e_{j+1}(\Phi)^2$ in
\eqref{eq:universal:response-majorant} are chosen independently of $\beta$.
Taking $a_j=2^{2s_{\mathrm F}j}c_j$ therefore gives a single Lipschitz assembly
satisfying, for every $\beta>0$,
\begin{equation}\label{eq:universal:response-comparison}
 R_{\Phi_\ast[\mathbf a],\beta}(t)
 \lesssim\responsePsi_{\mathbf c,\beta}(t)
 \lesssim R_{\Phi,\beta}(t)
 \qquad\text{near zero},
\end{equation}
where the first inequality follows from the lower bound on the assembled weight
and the second from the witness estimate of Section~\ref{osc:amplitude-choices}
for $\Phi$. The comparison constants and the interval may depend on $\beta$.

There is also room to increase each $a_j$ by a factor
$\gamma_j\uparrow\infty$ slowly enough to preserve summability. This puts more
weight on the high-frequency bands while keeping the assembly Lipschitz. For
$0<\beta\le s_{\mathrm F}$, we will use the resulting reduction in cutoff cost
to obtain the strict improvement
$R_{\Phi_\ast[\mathbf a],\beta}(t)=o(R_{\Phi,\beta}(t))$ as $t\downarrow0$,
still with one assembly for all such $\beta$
(Theorem~\ref{thm:universal:integral-obstruction}(i)).

\subsection{Sharp inverse bounds for profile and assembled weights}
\label{sec:inverse-results}
We now turn to the main results, beginning with the inverse problem
\eqref{eq:inverse-problem} for the general spectral weights of
Section~\ref{sec:fourier-kernel}. For these weights we derive a homogeneous
bound for finite signed measures and identify the resulting cutoff modulus
with the sequence form studied in Section~\ref{sec:cutoff-witnesses}. After evaluating it for the
profile and assembled weights, we then compare it with the optimized
witnesses to establish the sharp inverse moduli of both families.

\subsubsection{Inverse bounds for Fourier kernels}\label{sec:general-inverse}
For a finite signed measure $\lambda$ supported in $\B^d$, put
$M=\|\lambda\|_{\TV}$ and consider a test
$f\in\mathcal C^\beta(\B^d)$. For an integer $J\geq0$, we approximate
$f$ on $\B^d$ by a function $F_J$ on $\R^d$ whose Fourier transform vanishes for
$|\omega|>2^{J+1}$. Its construction and the justification of the
Fourier integrals below are given in Appendix~\ref{app:frequency-truncation}.
Splitting
\[
 \int f\dd\lambda
 =\int(f-F_J)\dd\lambda+\int F_J\dd\lambda,
\]
we apply the total-variation bound to the first integral. If $F_J$ belongs
to the RKHS $\mathcal H_k(\R^d)$ of a continuous kernel $k$, we can bound
the second integral by RKHS duality as in Appendix~\ref{app:rkhs-duality},
which gives
\begin{equation}\label{eq:inverse-fourier-mechanism}
 \left|\int f\dd\lambda\right|
 \leq M\|f-F_J\|_{\infty,\B^d}
 +\varepsilon_k(\lambda)\|F_J\|_{\mathcal H_k(\R^d)}.
\end{equation}

This is a standard strategy for problems of this kind.
Kanagawa, Sriperumbudur and Fukumizu~\cite[Theorem~1]{kanagawasriperumbudurfukumizu}
use this same decomposition and RKHS bound for a quadrature rule on a
domain $\Omega\subset\R^d$. For nodes $x_i$, weights $a_i$ and target
probability measure $\mathsf P$, the quadrature error is integration
against $\lambda=\sum_{i=1}^n a_i\delta_{x_i}-\mathsf P$. For a test
of integer smoothness $1\leq\beta\leq r$, they use a frequency cutoff
$\sigma$ to obtain
\eqref{eq:inverse-fourier-mechanism} with $M\leq1+\sum_{i=1}^n|a_i|$.
Their fixed kernel $k_r(x,y)=\kappa_r(x-y)$ has spectral weight
$\widehat\kappa_r(\omega)\asymp(1+|\omega|^2)^{-r}$ with $r>d/2$,
so its RKHS norm is equivalent to the $H^r(\Omega)$ norm. By the duality recalled in Appendix~\ref{app:rkhs-duality}, the discrepancy
$\varepsilon_{k_r}(\lambda)$ equals the worst-case quadrature error, which they
denote by $e_n$.

On the flat torus, Borda~\cite[Theorem~1]{borda} uses the same approach
to approximate a $\beta$-H\"older test, $0<\beta\leq1$, by a trigonometric
polynomial with frequencies $|m|<R$ and integrates the polynomial
against a difference $\lambda=\mathsf P-\mathsf Q$ of probability measures.
Although Borda does not state it explicitly, one can obtain the analogue
of \eqref{eq:inverse-fourier-mechanism} using the kernel
\[
 k^{(R)}(x,y)=\sum_{\substack{m\in\mathbb Z^d\\0<|m|<R}}
       \frac{\cos(m\cdot(x-y))}{|m|^2},\qquad R>0.
\]

Modeste and Dombry~\cite[Lemma~26]{modeste} follow a similar strategy,
convolving a Lipschitz test with a Gaussian kernel that damps high
frequencies without imposing a cutoff.

In all four arguments, the smoothness of the test controls the uniform
approximation error in the first term of \eqref{eq:inverse-fourier-mechanism},
while the estimates for the second term depend on the choice of kernel, both through
the form of the discrepancy and through the bound on the RKHS norm of the
approximant. In our setting, the Fourier characterization of the whole-space RKHS norm gives
$\|F_J\|_{\mathcal H_{k_{q_w}}(\R^d)}=(2\pi)^{-d/2}\|\widehat F_J/\sqrt{q_w}\|_2$.
Combining this identity with \eqref{eq:general-energy-discrepancy} and $q_w=w/Z_w$,
we can write the second term of \eqref{eq:inverse-fourier-mechanism} as
\[
 \varepsilon_{k_{q_w}}(\lambda)\|F_J\|_{\mathcal H_{k_{q_w}}(\R^d)}
 =E_w(\lambda)\mathcal N_w(F_J),\qquad
 \mathcal N_w(F_J)=
 \left(\int_{\R^d}\frac{|\widehat F_J(\omega)|^2}{w(\omega)}\dd\omega\right)^{1/2},
\]
whenever the integral is finite.

To estimate $\mathcal N_w(F_J)$ uniformly over the unit ball of tests,
we need to control $1/w$ on the retained frequencies. We therefore partition
frequency space into the ball $\mathcal A_0=\{|\omega|\leq2\}$ and the
annuli $\mathcal A_j=\{2^j<|\omega|\leq2^{j+1}\}$, $j\geq1$, and define
\begin{equation}\label{eq:general-frequency-cost}
 b_j(w)=\operatorname*{ess\,sup}_{\omega\in\mathcal A_j}\frac1{w(\omega)}.
\end{equation}
On each range $\mathcal A_j$, we can thus bound $1/w$ by $b_j(w)$ almost
everywhere. We require $b_j(w)<\infty$ for every $j$, equivalently that
$w$ be bounded below almost everywhere by a positive constant on each
bounded frequency ball, with the constant allowed to depend on the ball.
This holds for every strictly positive continuous weight, whereas
positivity almost everywhere alone does not suffice. Moreover, with the
chosen parametrization of the annuli, the reciprocal of the frequency
magnitude decays exponentially with the index $j$, as
$|\omega|^{-1}\asymp2^{-j}$ on $\mathcal A_j$ for $j\geq1$.
When we retain the bands up to $J$, the bound
$\|f-F_J\|_{\infty,\B^d}\lesssim2^{-\beta J}$ for tests in the unit ball of
$\mathcal C^\beta(\B^d)$ gives the geometric approximation levels of
Section~\ref{sec:abstract-cutoff}.
Moreover, as explained in Appendix~\ref{app:profile-calculus}, for the
profile weights of Section~\ref{sec:family-weights} we can exploit
$\ell(|\omega|^2)\asymp1+j$ and doubling to replace
$A(\ell(|\omega|^2))$ by the comparable value $A(1+j)$ throughout
each annulus.

We start by expressing the bound in
\eqref{eq:inverse-fourier-mechanism} in terms of $b_j(w)$ for a general
even nonnegative integrable weight.

\begin{theorem}[Inverse bound from frequency truncation]
\label{thm:general-spectral-inverse}
Let $w$ be an even nonnegative integrable weight with
$0<Z_w<\infty$ and $b_j(w)<\infty$ for every $j\geq0$.
Fix $\beta>0$. For every finite signed measure $\lambda$ supported in
$\B^d$, with $M=\|\lambda\|_{\TV}$, and every integer $J\geq0$,
\begin{equation}\label{eq:general-inverse-truncation}
 D_\beta(\lambda)\leq CM2^{-J\beta}+CE_w(\lambda)
 \begin{cases}
 \displaystyle\left(\sum_{j=0}^Jb_j(w)2^{-2j\beta}\right)^{1/2},
       &\beta\notin\mathbb N,\\[6pt]
 \displaystyle\left(\max_{0\leq j\leq J}b_j(w)2^{-2j\beta}\right)^{1/2},
       &\beta\in\mathbb N.
 \end{cases}
\end{equation}
The constant $C$ depends only on $d$ and $\beta$, and is independent of
$w$, $\lambda$ and $J$.
\end{theorem}
The proof of Theorem~\ref{thm:general-spectral-inverse} is given in
Appendix~\ref{app:frequency-truncation}.

For noninteger $\beta$, the sum in
\eqref{eq:general-inverse-truncation} comes from bounding each retained
frequency range separately, whereas for integer $\beta=k$ the Lipschitz
condition on derivatives of order $k-1$ gives the inclusion
$\mathcal C^k\subset W^{k,\infty}$ of Section~\ref{sec:measures-tests}, which
allows us to control these ranges together, so the sum can be replaced by the largest factor
$b_j(w)2^{-2jk}$.

We now optimize the bound in \eqref{eq:general-inverse-truncation} in terms
of $J$, and to do so we write
\begin{equation}\label{eq:fourier-cutoff-cost}
 Q_{w,\beta}(J)=\begin{cases}
 \sum_{j=0}^Jb_j(w)2^{-2j\beta},&\beta\notin\mathbb N,\\
 \max_{0\le j\le J}b_j(w)2^{-2j\beta},&\beta\in\mathbb N.
 \end{cases}
\end{equation}
After dividing \eqref{eq:general-inverse-truncation} by $M>0$,
we obtain a bound for $D_\beta(\lambda)/M$ that depends on the measure
only through $t=E_w(\lambda)/M$. We also know that
$D_\beta(\lambda)/M\leq1$. To combine these estimates, we take the
infimum over the cutoffs and include the minimum with $1$, defining,
for $t\geq0$,
\begin{equation}\label{eq:general-cutoff-modulus}
 \Psi_{w,\beta}(t)=\min\left\{1,\inf_{J\ge0}
       \left(2^{-J\beta}+t\sqrt{Q_{w,\beta}(J)}\right)\right\},
\end{equation}
where the infimum is over nonnegative integers. We thus recover the general form \eqref{eq:abstract-cutoff-modulus}
with $Q_J=Q_{w,\beta}(J)$, so the properties and threshold estimates
of Section~\ref{sec:abstract-cutoff} apply to this Fourier modulus.
Replacing $C$ by
$\max\{C,1\}$, we obtain from Theorem~\ref{thm:general-spectral-inverse}
\[
 D_\beta(\lambda)\le C M\Psi_{w,\beta}(E_w(\lambda)/M).
\]

By taking $c_j=b_j(w)^{-1}$, we
recover exactly $\mathcal Q_{\mathbf c,\beta}(J)=Q_{w,\beta}(J)$ and
$\responsePsi_{\mathbf c,\beta}=\Psi_{w,\beta}$. More generally, if
$b_j(w)\le C/c_j$ for every $j$, we obtain
$Q_{w,\beta}(J)\le C\mathcal Q_{\mathbf c,\beta}(J)$ at every cutoff,
and the comparison in Lemma~\ref{lem:cutoff-discretization}\ref{item:discrete:forward} bounds
$\Psi_{w,\beta}$ by a constant multiple of
$\responsePsi_{\mathbf c,\beta}$.

\begin{remark}[Convergence on a fixed support]
Under the hypotheses of Theorem~\ref{thm:general-spectral-inverse},
for finite signed measures $\lambda_n,\lambda$ supported in a common
compact set $K$ with uniformly bounded total variation,
$E_w(\lambda_n-\lambda)\to0$ is equivalent to convergence against
every $f\in C(K)$. The forward implication follows from the inverse
bound at $\beta=1$ on a ball containing $K$ and uniform approximation
of continuous tests by Lipschitz functions, while the reverse follows
by dominated convergence in the spectral integral.
\end{remark}

\subsubsection{Inverse moduli for profile and assembled weights}\label{sec:spectral-family}
We now evaluate the frequency-cutoff bound
\eqref{eq:general-inverse-truncation} for the profile weights
$w_{s,A}$ and the assembled weights $w_{\mathbf a}$ introduced in
Sections~\ref{sec:family-weights} and~\ref{sec:assembled-family}.
Both weights are even, positive and continuous, and both are integrable,
by Lemma~\ref{lem:profile:integrability} and
Proposition~\ref{prop:universal:assembly} respectively. They are therefore
bounded below by a positive constant on each bounded frequency ball and
satisfy the hypotheses of Theorem~\ref{thm:general-spectral-inverse}.

For the profile weights, we use the notation
\begin{equation}\label{eq:profile:cutoff}
 \Psi_{s,A,\beta}(t):=\Psi_{w_{s,A},\beta}(t),\qquad t\ge0,
\end{equation}
and express this modulus explicitly in terms of $s$, $A$ and $\beta$.
For the assembled weights $w_{\mathbf a}$ defined in
\eqref{eq:universal:assembled-weight} from the fixed base
$(s_\ast,A_\ast)$, we define
\begin{equation}\label{eq:universal:effective-coefficients}
 \widetilde a_j
 =\sum_{k=0}^{j}
       \frac{a_k2^{-2(s_\ast-s_{\mathrm F})(j-k)}}{A_\ast(1+j-k)}
  +\sum_{k>j}a_k2^{-2s_{\mathrm F}(k-j)},\qquad j\ge0.
\end{equation}
The coefficients in \eqref{eq:universal:effective-coefficients} are positive and
finite, and in \eqref{eq:universal:assembly-annular-comparison} we show that
$w_{\mathbf a}(\omega)\asymp2^{-2s_{\mathrm F}j}\widetilde a_j$ throughout
$\mathcal A_j$. Note that keeping only the term $k=j$ in
\eqref{eq:universal:effective-coefficients} gives
$\widetilde a_j\ge a_j/A_\ast(1)$, and thus recovers the lower bound on
$w_{\mathbf a}$ used in Section~\ref{sec:strategy-assembly}.
Using $w_{\mathbf a}(\omega)\asymp2^{-2s_{\mathrm F}j}\widetilde a_j$ in the Fourier
bound \eqref{eq:general-inverse-truncation} leads us to define, for each $\beta>0$,
\begin{equation}\label{eq:universal:assembly-cutoff-cost}
 Q_{\mathbf a,\beta}(J)=
 \begin{cases}
 \displaystyle\sum_{j=0}^{J}
   \frac{2^{2(s_{\mathrm F}-\beta)j}}{\widetilde a_j},
       &\beta\notin\mathbb N,\\[6pt]
 \displaystyle\max_{0\le j\le J}
   \frac{2^{2(s_{\mathrm F}-\beta)j}}{\widetilde a_j},
       &\beta\in\mathbb N,
 \end{cases}
\end{equation}
and define
\begin{equation}\label{eq:universal:assembly-cutoff-modulus}
 \Psi_{\mathbf a,\beta}(t):=\Psi_{Q_{\mathbf a,\beta}}(t)
 =\min\left\{1,\inf_{J\ge0}
    \left(2^{-\beta J}+t\sqrt{Q_{\mathbf a,\beta}(J)}\right)\right\},
 \qquad t\ge0,
\end{equation}
where the infimum is over nonnegative integers. In the general
coefficient notation of \eqref{eq:response-cost} and Section~\ref{sec:abstract-cutoff},
these are exactly $\mathcal Q_{\mathbf c,\beta}$ and
$\responsePsi_{\mathbf c,\beta}$ with
$c_j=2^{-2s_{\mathrm F}j}\widetilde a_j$.

\begin{theorem}[Inverse moduli for profile and assembled weights]\label{thm:spectral-inverse}
Fix $\beta>0$, and let $w$ be either a profile weight $w_{s,A}$ with $s\ge d/2$
and $A$ admissible when $s=d/2$, or $w_{\mathbf a}$, assembled from any fixed
base $(s_\ast,A_\ast)$ as in Section~\ref{sec:assembled-family}, with
$\mathbf a$ a nonnegative nonzero summable sequence. For every finite signed
measure $\lambda$ supported in $\B^d$, with
$M=\|\lambda\|_{\TV}>0$ and $E=E_w(\lambda)$, we have
\begin{equation}\label{eq:common-spectral-upper}
 D_\beta(\lambda)\le C M\Psi_{w,\beta}(E/M).
\end{equation}
The right side is read as zero when $M=0$, and the bound also holds
on every fixed ball $\B_R^d$, with constants depending on $R$.

For $w=w_{s,A}$, write $T(t)=\ell(1/t)$ for $t>0$. Then
\begin{equation}\label{eq:profile:orders}
 \Psi_{s,A,\beta}(t)\asymp
 \begin{cases}
 t^{\beta/s}A(T(t))^{\beta/(2s)},&0<\beta<s,\\
 t\sqrt{T(t)A(T(t))},&\beta=s\notin\mathbb N,\\
 t\sqrt{A(T(t))},&\beta=s\in\mathbb N,\\
 t,&\beta>s,
 \end{cases}
 \qquad t\downarrow0.
\end{equation}
For $w=w_{\mathbf a}$, the weight satisfies
\begin{equation}\label{eq:universal:assembly-annular-comparison}
 w_{\mathbf a}(\omega)\asymp
 2^{-2s_{\mathrm F}j}\widetilde a_j,
 \qquad \omega\in\mathcal A_j,\quad j\ge0,
\end{equation}
with comparison constants depending on the fixed base but independent
of $j$ and $\mathbf a$, and consequently
\begin{equation}\label{eq:universal:assembly-cutoff-comparison}
 Q_{w_{\mathbf a},\beta}(J)\asymp Q_{\mathbf a,\beta}(J),
 \qquad
 \Psi_{w_{\mathbf a},\beta}(t)\asymp\Psi_{\mathbf a,\beta}(t),
\end{equation}
with constants depending on the fixed base and $\beta$, but independent
of $\mathbf a$, $J\ge0$ and $t\ge0$. In particular,
\eqref{eq:common-spectral-upper} also holds with
$\Psi_{\mathbf a,\beta}$ in place of $\Psi_{w_{\mathbf a},\beta}$.
\end{theorem}

We prove Theorem~\ref{thm:spectral-inverse} in
Appendix~\ref{app:profile-cutoff-evaluation}.

For $A\equiv1$, $\beta=1$ and $s>d/2$ with $s\ge1$, \eqref{eq:profile:orders} gives
$\Psi_{s,1,1}(t)\asymp t^{1/s}$, so \eqref{eq:common-spectral-upper} and
$\|\mathsf P-\mathsf Q\|_{\TV}\le2$ yield
$W_1(\mathsf P,\mathsf Q)\le CE_{s,1}(\mathsf P-\mathsf Q)^{1/s}$ for probability
measures supported in a fixed ball. In the case $p=2$, the Toscani--Fourier distance of
Mohammadi~\cite[Section~5.2]{mohammadi} is obtained, up to a constant, by
replacing $(1+|\omega|^2)^{-s}$ with the larger weight $|\omega|^{-2s}$
in $E_{s,1}(\mathsf P-\mathsf Q)$. When $s<1+d/2$, we therefore recover the exponent $1/s$ in
Mohammadi's Proposition~39 on a fixed ball.

\begin{remark}\label{rem:profile:test-smoothness}
To see why the profile modulus in \eqref{eq:profile:orders} has four different
orders, fix $s$ and consider how the Fourier energy of a test depends on its
smoothness $\beta$. For a test in the unit ball of $\mathcal C^\beta(\B^d)$,
let $F$ be its compactly supported extension from Appendix~\ref{app:frequency-truncation}
and write $I_j=\int_{\mathcal A_j}|\widehat F(\omega)|^2\dd\omega$
for its Fourier energy on band $j$. In proving \eqref{eq:general-inverse-truncation}
we use
\[
 I_j\lesssim 2^{-2\beta j}\quad(\beta>0),\qquad
 \sum_{j\ge0}2^{2\beta j}I_j\le\|F\|_{H^\beta(\R^d)}^2\lesssim1
 \quad(\beta\in\mathbb N).
\]
Bounding each $b_j(w)I_j$ by the first estimate and summing from $j=0$ to $J$ gives the sum in \eqref{eq:fourier-cutoff-cost}. For integer $\beta$,
we can write $b_j(w)I_j=(b_j(w)2^{-2\beta j})(2^{2\beta j}I_j)$ and take
the largest first factor outside the sum, since the second estimate controls
the sum of the remaining factors.

Consider first $A\equiv1$ with $s>d/2$. Since $b_j(w_{s,1})\asymp 2^{2sj}$,
the coefficient $b_j(w_{s,1})2^{-2\beta j}$ has order $2^{2(s-\beta)j}$.
When $\beta<s$, the last retained term is comparable to both the sum
and the maximum in \eqref{eq:fourier-cutoff-cost}, so the discrepancy term
in \eqref{eq:general-cutoff-modulus} has order $t\,2^{(s-\beta)J}$.
As we retain more bands, this term grows while the truncation error
$2^{-\beta J}$ decreases. Following the argument in Section~\ref{sec:abstract-cutoff}, we choose the cutoff $J$ so that the two terms
are comparable, that is, $2^{-\beta J}\asymp t\,2^{(s-\beta)J}$, or
equivalently $2^{-sJ}\asymp t$. At this cutoff both terms have order
$2^{-\beta J}=(2^{-sJ})^{\beta/s}\asymp t^{\beta/s}$.
When $\beta>s$, the coefficients decay geometrically, so we can make the
truncation error arbitrarily small while keeping the discrepancy term of order $t$.

At $\beta=s$, still with $A\equiv1$, the product $b_j(w_{s,1})2^{-2sj}$
lies between two positive constants independent of $j$, since
$b_j(w_{s,1})\asymp 2^{2sj}$. For noninteger $s$, the sum in \eqref{eq:fourier-cutoff-cost}
contains one such term for each $j=0,\ldots,J$, so
$Q_{w_{s,1},s}(J)\asymp J+1$ for every $J\ge0$.
The discrepancy term in \eqref{eq:general-cutoff-modulus} therefore has order
$t\sqrt{J+1}$, and we choose $J=J(t)$ by balancing it against the
truncation error, that is, $2^{-sJ}\asymp t\sqrt{J+1}$.
Taking logarithms gives $J+1\asymp T(t)=\ell(1/t)$ as $t\downarrow0$,
and hence the inverse modulus has order $t\sqrt{T(t)}$. For integer $s$, the Sobolev
estimate above already controls the sum of the energies $2^{2sj}I_j$ over
all bands, so we need only multiply this sum by
$\max_{0\le j\le J} b_j(w_{s,1})2^{-2sj}$. Since this maximum is
comparable to one independently of $J$, the discrepancy term has order
$t$ for every $J$, and the same balance gives $2^{-sJ}\asymp t$ and
a linear inverse modulus.

For a general profile $A$, we have $b_j(w_{s,A})2^{-2sj}\asymp A(1+j)$,
so the distinction is now between summing the values $A(1+j)$ and taking
their maximum. By monotonicity, the maximum is $A(J+1)$. To estimate the
sum, observe that for every $j$ with $J/2\le j\le J$ we have
$1+j\le J+1\le 2(1+j)$, so by doubling $A(1+j)$ is comparable to
$A(J+1)$ on at least half of the retained bands. The sum is therefore
comparable to $(J+1)A(J+1)$. As we show in Appendix~\ref{app:profile-cutoff-evaluation},
the cutoff obtained by balancing the two terms in \eqref{eq:general-cutoff-modulus}
still satisfies $J+1\asymp T(t)$, so by doubling we also have $A(J+1)\asymp A(T(t))$.
Taking square roots in \eqref{eq:general-cutoff-modulus}, we recover the
two critical bounds in \eqref{eq:profile:orders}, $t\sqrt{T(t)A(T(t))}$
for noninteger $s$ and $t\sqrt{A(T(t))}$ for integer $s$.
\end{remark}

\begin{remark}[Admissibility and the inverse modulus]
\label{rem:profile:admissibility-modulus}
Using the explicit orders in \eqref{eq:profile:orders}, we can rewrite
profile admissibility as an integral condition on the inverse modulus:
for $0<\beta\le s$, the profile $A$ describes what remains after
removing from the modulus the explicit terms involving powers and
logarithms of $t$.
Putting $\psi=\Psi_{s,A,\beta}$ and taking $t_0\in(0,1)$, we substitute
\eqref{eq:profile:orders} and change variables by $u=T(t)$, with
$\dd u=-\dd t/[t(1+et)]$, to obtain
\[
 \int_{T(t_0)}^\infty\frac{\dd u}{A(u)}
 \asymp\int_0^{t_0}\frac{\dd t}{tA(T(t))}
 \asymp
 \begin{cases}
 \displaystyle\int_0^{t_0}\frac{t\,T(t)}{\psi(t)^{2}}\dd t,
       &\beta=s\notin\mathbb N,\\[6pt]
 \displaystyle\int_0^{t_0}\frac{t}{\bigl(\psi(t)^{s/\beta}\bigr)^{2}}\dd t,
       &\beta<s\ \text{or}\ \beta=s\in\mathbb N.
 \end{cases}
\]
Since the displayed integrals are finite precisely when $A$ is
admissible in the sense of Definition~\ref{def:profile:admissible}, at
$s=s_{\mathrm F}$ we can express the Lipschitz condition of
Proposition~\ref{prop:spectral-kernel} directly in terms of the inverse
modulus. In
Theorem~\ref{thm:universal:integral-obstruction}(ii), we will extend
this characterization to general inverse moduli.
\end{remark}

\subsubsection{Sharpness for profile and assembled weights}
\label{sec:spectral-sharpness}
To match the upper bounds of Theorem~\ref{thm:spectral-inverse},
we apply Corollary~\ref{cor:oscillatory:choices} with the coefficients $c_j=C_w/b_j(w)$ described in
Section~\ref{sec:strategy-coefficients}.

\begin{theorem}[Sharpness with smooth probability witnesses]
\label{thm:spectral-sharpness}
Fix $\beta>0$, and let $w$ be either a profile weight $w_{s,A}$ with $s\ge d/2$
and $A$ admissible when $s=d/2$, or $w_{\mathbf a}$, assembled from any fixed
base $(s_\ast,A_\ast)$ as in Section~\ref{sec:assembled-family}, with
$\mathbf a$ a nonnegative nonzero summable sequence. With $K$ and $B$ as in
Proposition~\ref{prop:general-oscillatory-witnesses}, there are
constants $C,t_0>0$ such that, for every $0<t\le t_0$, there are
$\mathsf{P}_t,\mathsf{Q}_t\in\mathcal P(K,B)$ whose difference $\lambda_t=\mathsf{P}_t-\mathsf{Q}_t$
satisfies
\begin{equation}\label{eq:fixed-weight-lower}
 0<E_w(\lambda_t)\le t,
 \qquad D_\beta(\lambda_t)\ge C\Psi_{w,\beta}(t).
\end{equation}
These witnesses can also satisfy $\|\lambda_t\|_{\TV}\asymp1$,
uniformly in $t$.
\end{theorem}
We prove Theorem~\ref{thm:spectral-sharpness} in Appendix~\ref{app:profile-sharpness}.

Since $\|\mathsf{P}-\mathsf{Q}\|_{\TV}\le2$ for probability
differences, we can combine Theorem~\ref{thm:spectral-inverse} and
the rescaling estimate in Lemma~\ref{lem:cutoff-discretization}\ref{item:discrete:forward} with the
witnesses in \eqref{eq:fixed-weight-lower} to obtain
\begin{equation}\label{eq:spectral-sharp-modulus}
 \sup_{\substack{\mathsf{P},\mathsf{Q}\in\mathcal P(\B^d)\\E_w(\mathsf{P}-\mathsf{Q})\le t}}
 D_\beta(\mathsf{P}-\mathsf{Q})\asymp\Psi_{w,\beta}(t),\qquad t\downarrow0.
\end{equation}
The same comparison holds when the supremum is restricted to
$\mathcal P(K,B)$. Thus the explicit profile orders
\eqref{eq:profile:orders} and the coefficient formula
\eqref{eq:universal:assembly-cutoff-modulus} describe the sharp
inverse moduli of their respective weights: no uniform bound can
replace either modulus by a function of smaller order, even on this
fixed class of smooth probabilities.

\begin{remark}[Inverse bounds beyond the Lipschitz range]
\label{rem:profile:beyond-lipschitz}
The inverse orders of Theorem~\ref{thm:spectral-inverse} and their
sharpness in Theorem~\ref{thm:spectral-sharpness} hold for every integrable profile weight with
$s\ge d/2$, and therefore also for maps that are not Lipschitz: by
Proposition~\ref{prop:spectral-kernel} the map $\Phi_{s,A}$ is Lipschitz
only for $s>s_{\mathrm F}$, or for $s=s_{\mathrm F}$ with $A$ admissible, so
the whole range $d/2\le s<s_{\mathrm F}$ lies outside it.
\end{remark}

\subsection{Universal inverse bounds through assemblies}
\label{sec:universal}
We now turn to the realization of inverse bounds by assemblies on a fixed
Lipschitz profile base.
We begin with the frequency-selection estimate announced in
Section~\ref{sec:strategy-modulus} and then state the universal comparison
and the integral criterion for attainability.

\subsubsection{Frequency selection and summability}
\label{osc:frequency-selection}

For each Lipschitz map $\Phi$, we choose one frequency vector from each
$\Gamma_j$, independently of $\beta$, so that the corresponding coefficients
$e_j(\Phi)$ satisfy the weighted bound \eqref{eq:ulog-sum-bound}. We use this bound
to obtain positive majorants $c_j\ge e_{j+1}(\Phi)^2$ with
$\sum_{j\ge0}2^{2s_{\mathrm F}j}c_j<\infty$.

\begin{lemma}[Frequency selection and summability]
\label{lem:ulog-summability}
Let $s_{\mathrm F}=1+d/2$ and use the density, frequency sets and scales
from Proposition~\ref{prop:general-oscillatory-witnesses}. For every
$L$-Lipschitz map $\Phi:\B^d\to H$, there is a choice
$\mathbf m^{(j)}\in\Gamma_j$, independent of the test index $\beta$, for which
\begin{equation}\label{eq:ulog-sum-bound}
 \sum_{j\ge1}h_j^{-2s_{\mathrm F}}e_j(\Phi)^2\le CL^2.
\end{equation}
The constant $C$ depends only on $d$.
\end{lemma}

We prove Lemma~\ref{lem:ulog-summability} in Appendix~\ref{app:oscillatory-selection}.

Since $h_{j+1}\asymp2^{-j}$, Lemma~\ref{lem:ulog-summability} gives
\begin{equation}\label{eq:universal:individual-weighted-sum}
 \sum_{j\ge0}2^{2s_{\mathrm F}j}e_{j+1}(\Phi)^2<\infty.
\end{equation}
Since some $e_{j+1}(\Phi)$ may vanish, we choose positive
majorants, for example
\begin{equation}\label{eq:universal:response-majorant}
 c_j=e_{j+1}(\Phi)^2+2^{-(2s_{\mathrm F}+1)j},\qquad j\ge0.
\end{equation}
The added contribution to the weighted sum in
\eqref{eq:universal:individual-weighted-sum} is
$\sum_{j\ge0}2^{-j}=2$, so $\sum_j2^{2s_{\mathrm F}j}c_j<\infty$
and, in particular, $c_j\to0$.

\subsubsection{Realization and integral conditions}
\label{sec:universal-realization}
We can now state the main theorem on universal realization. In both parts we fix a Lipschitz profile base in advance, as in Section~\ref{sec:assembled-family}.
In part~\textup{(i)}, given a Lipschitz map $\Phi$, we obtain a single assembly
$\Phi_\ast[\mathbf a]$ on that base whose worst-case test error $R_{\Phi_\ast[\mathbf a],\beta}$
is controlled near zero by $R_{\Phi,\beta}$ for every $\beta>0$. For
$0<\beta\le s_{\mathrm F}$, the ratio $R_{\Phi_\ast[\mathbf a],\beta}(t)/R_{\Phi,\beta}(t)$
tends to zero as $t\downarrow0$.
In part~\textup{(ii)}, we fix $\beta>0$ and characterize the inverse bounds
$\psi$ attainable by Lipschitz Hilbert feature maps. Each such bound can be
realized on the same base by an assembly chosen for $\beta$ and $\psi$.

\begin{theorem}[Universal realization of attainable inverse moduli]
\label{thm:universal:integral-obstruction}
Fix any base $q_\ast=q_{s_\ast,A_\ast}$ satisfying the Lipschitz
assumptions of Section~\ref{sec:assembled-family}, and write $\Phi_\ast$ for
its feature map.
\begin{enumerate}[label=(\roman*),font=\normalfont,leftmargin=*,itemsep=4pt]
\item For every Lipschitz map $\Phi:\B^d\to H$, there is one
positive summable sequence $\mathbf a$, independent of the test
smoothness, such that for every $\beta>0$ there are constants
$C_\beta,t_\beta>0$ with
\begin{equation}\label{eq:universal:domination}
 R_{\Phi_\ast[\mathbf a],\beta}(t)
 \le C_\beta R_{\Phi,\beta}(t),\qquad 0<t\le t_\beta.
\end{equation}
Moreover, for every $0<\beta\le s_{\mathrm F}$, the same sequence
satisfies
\begin{equation}\label{eq:universal:continuous-improvement}
 R_{\Phi_\ast[\mathbf a],\beta}(t)
 =o\!\left(R_{\Phi,\beta}(t)\right)
 \qquad(t\downarrow0).
\end{equation}
The constants and the convergence rate may depend on $\Phi$, the
fixed base and $\beta$, while the assembled map remains the same
for all $\beta$.

\item Fix $\beta>0$ and $t_0\in(0,1)$, and let
$\psi:[0,t_0]\to[0,\infty)$ be nondecreasing and positive on
$(0,t_0]$, with $\psi(0)=\lim_{t\downarrow0}\psi(t)=0$. Define
\[
 \widehat\psi(0)=0,\qquad
 \widehat\psi(t)=t\inf_{0<u\le t}\frac{\psi(u)}u
 \quad(0<t\le t_0).
\]
There exist a real Hilbert space $H$, a Lipschitz map
$\Phi:\B^d\to H$ and a constant $C>0$ such that
$R_{\Phi,\beta}(t)\le C\psi(t)$ for all $t\in[0,t_0]$
if and only if
\begin{equation}\label{eq:universal:attainable-moduli}
 \begin{cases}
 \displaystyle\int_0^{t_0}
       \frac{t\,\ell(1/t)}{\widehat\psi(t)^{2}}\dd t<\infty,
       &\beta=s_{\mathrm F}\notin\mathbb N,\\[6pt]
 \displaystyle\int_0^{t_0}
       \frac{t}{\bigl(\widehat\psi(t)^{s_{\mathrm F}/\beta}\bigr)^{2}}\dd t<\infty,
       &\text{otherwise}.
 \end{cases}
\end{equation}
We read the integral as $+\infty$ if $\widehat\psi(t)=0$ for some
$t\in(0,t_0]$, and when $\psi(t)/t$ is nonincreasing, we have
$\widehat\psi=\psi$.
Whenever the criterion holds, the bound on $[0,t_0]$ can be realized by
an assembly $\Phi_\ast[\mathbf a]$ on the fixed base, with $\mathbf a$
chosen for the given $\beta$ and $\psi$. For
$0<\beta\le s_{\mathrm F}$, the assembly can be chosen so that
$R_{\Phi_\ast[\mathbf a],\beta}(t)=o(\psi(t))$ as $t\downarrow0$.

\end{enumerate}
\end{theorem}

We close this section with two corollaries of Theorem~\ref{thm:universal:integral-obstruction}.
The first translates the integral conditions in \eqref{eq:universal:attainable-moduli}
into restrictions on how rapidly an attainable inverse modulus can tend to zero
and gives the exact thresholds for powers and their logarithmic corrections.
In the second, we extend the universal
comparison and the integral criterion to signed measures of uniformly bounded
total variation.

\begin{corollary}[Attainable power and logarithmic bounds]
\label{cor:universal:power-log-rates}
Let $\beta,t_0$ and $\psi$ be as in Theorem~\ref{thm:universal:integral-obstruction}\textup{(ii)}.
Write $s=s_{\mathrm F}$, $p=2s/\beta$ and $T(t)=\ell(1/t)$.
\begin{enumerate}[label=(\roman*),font=\normalfont,leftmargin=*,itemsep=4pt]
\item If $\psi(t)\asymp t^a$ near zero for some $a>0$, then $\psi$ is
attainable if and only if $a\le1$ and $a<\beta/s$. When $\beta>s$,
the linear order is attainable and is optimal even among continuous feature maps.
\item Suppose $0<\beta\le s$ and set
\[
 b_\ast=
 \begin{cases}
  1, & \beta=s\notin\mathbb N,\\[2pt]
  1/p=\beta/(2s), & 0<\beta<s\ \text{or}\ \beta=s\in\mathbb N.
 \end{cases}
\]
If $\psi(t)\asymp t^{\beta/s}T(t)^b(\log T(t))^c$ near zero for some
$b,c\in\mathbb R$, then $\psi$ is attainable if and only if either
$b>b_\ast$ or both $b=b_\ast$ and $c>1/p$.
\end{enumerate}
If $\asymp$ is replaced by $\lesssim$ in either hypothesis, the stated conditions
on the exponents remain necessary for attainability.
\end{corollary}

\begin{corollary}[Extension to signed measures]
\label{cor:universal:signed}
Theorem~\ref{thm:universal:integral-obstruction} remains valid when
probability differences are replaced throughout by finite signed
measures $\lambda$ supported in $\B^d$ with
$\|\lambda\|_{\TV}\le2$, including in the supremum defining
$R_{\Phi,\beta}$ in \eqref{eq:universal:worst-case-modulus}.
For an arbitrary nonzero finite signed measure $\lambda$ supported
in $\B^d$, the corresponding homogeneous estimates follow by
applying these bounds to $2\lambda/\|\lambda\|_{\TV}$.
\end{corollary}

We prove Theorem~\ref{thm:universal:integral-obstruction} and
Corollaries~\ref{cor:universal:power-log-rates} and~\ref{cor:universal:signed} in
Appendix~\ref{app:universal-realization-proof}.

\section{Discussion}\label{sec:discussion}
We have studied how accurately a kernel discrepancy controls integration
against smooth tests and how much one can gain by changing the kernel.
For profile and assembled Fourier kernels, we determined the sharp
inverse moduli by matching upper bounds with pairs of smooth probability
densities. Among all Lipschitz point feature maps, we characterized the
attainable inverse bounds by an integral criterion and showed that every
such bound can be realized by assembling dilations of a single fixed
profile base. At and below the critical smoothness $s_{\mathrm F}=1+d/2$,
there is nevertheless no optimal kernel in this class, since for each
Lipschitz point feature map we can construct an assembly whose inverse
modulus has strictly smaller order.

We plan to investigate which of these restrictions persist when we pass
from mean embeddings to kernels on probability measures whose feature
maps depend nonlinearly on the measure. For a mean embedding, prescribing
forward Lipschitz stability in $W_p$ for any $p\ge1$ already entails
stability in $W_1$, as one sees by first testing the bound on point masses
and then averaging the resulting Lipschitz point features. Once we allow
nonlinear dependence on the measure, we can ask which inverse bounds for
$D_\beta$ are compatible with stability in $W_p$ and how they vary with
$p$. At $\beta=1$, in particular, this asks how accurately one can
recover $W_1$ from a Hilbert distance when forward stability is required
only in $W_p$.

Once an embedding has been chosen, we would also like to understand how
much of its control over integration errors is preserved under projection
onto a common finite-dimensional subspace, particularly in applications
where many measures must be stored and compared. Given a fixed number of
coordinates, one could study how well such a subspace approximates all
embedded probabilities and combine the resulting projection error with
the inverse modulus. One could then compare kernels at the same dimension
and determine whether a sharper inverse bound for the full embedding
still gives better control of integration errors from the distances
actually computed.

\appendix
\section{Analytic tools and spectral constructions}\label{sec:background}
In~\ref{app:rkhs-duality}--\ref{app:fourier-basics} we collect the facts about RKHS duality,
extension of smooth tests, and Fourier transforms and Sobolev norms used below.
In~\ref{app:fourier-spectrum}--\ref{app:assembled-features} we prove
Propositions~\ref{prop:general-spectral-kernel}, \ref{prop:spectral-kernel} and~\ref{prop:universal:assembly}
for general Fourier features, profile features and assembled features, respectively.

\subsection{Feature spaces and RKHS duality}\label{app:rkhs-duality}
To express the discrepancy of Section~\ref{sec:mmd} as a supremum over test functions, we use $\Phi_k$ to associate a function $f_h$ with each vector $h\in H_k$. These functions form the reproducing kernel Hilbert space $\mathcal H_k$ of $k$.
\[
 f_h(x)=\langle h,\Phi_k(x)\rangle_{H_k},\qquad
 \mathcal H_k=\{f_h:h\in H_k\},\qquad
 \|f\|_{\mathcal H_k}=\inf_{f_h=f}\|h\|_{H_k}.
\]
To see where the infimum is attained, let $V$ be the closed linear span of the feature vectors and project any representative $h$ orthogonally onto $V$. Since the discarded component is orthogonal to every $\Phi_k(x)$, the projection represents the same function and has smaller norm unless $h$ already lies in $V$. Within $V$ the
representative is unique, since a vector in $V$ orthogonal to every
feature is zero. Using the scalar products of these unique
representatives then equips $\mathcal H_k$ with its Hilbert structure.
With this scalar product, $k(\cdot,x)=f_{\Phi_k(x)}$ belongs to $\mathcal H_k$ and reproduces evaluation, in the sense that $f(x)=\langle f,k(\cdot,x)\rangle_{\mathcal H_k}$ for every $f\in\mathcal H_k$. For $f_h\in\mathcal H_k$, represented by $h\in H_k$, and a finite signed measure $\lambda$, we have
\[
 \int f_h(x)\dd\lambda(x)
 =\int\langle h,\Phi_k(x)\rangle_{H_k}\dd\lambda(x)
 =\langle h,T_k\lambda\rangle_{H_k},
\]
since taking the scalar product with a fixed $h$ commutes with integration. Using the definition of $\varepsilon_k(\lambda)$ and Cauchy--Schwarz, with equality attained by normalizing $T_k\lambda$ when it is nonzero, we can write
\[
 \varepsilon_k(\lambda)
 =\|T_k\lambda\|_{H_k}
 =\sup_{\|h\|_{H_k}\leq1}
       |\langle h,T_k\lambda\rangle_{H_k}|.
\]
To express this supremum over the RKHS unit ball, we use
$\|f_h\|_{\mathcal H_k}\leq\|h\|_{H_k}$ and the fact that every
$f\in\mathcal H_k$ has a minimum-norm representative $h\in V$ with
$\|h\|_{H_k}=\|f\|_{\mathcal H_k}$. Combining these two facts with
the identity $\int f_h\dd\lambda=\langle h,T_k\lambda\rangle_{H_k}$,
we obtain
\[
 \varepsilon_k(\lambda)
 =\sup_{\|h\|_{H_k}\leq1}\Big|\int f_h\dd\lambda\Big|
 =\sup_{\|f\|_{\mathcal H_k}\leq1}\Big|\int f\dd\lambda\Big|.
\]
More generally, for any $f\in\mathcal H_k$, choosing its minimum-norm representative $h$ and applying Cauchy--Schwarz gives
\[
 \Big|\int f\dd\lambda\Big|
 =|\langle h,T_k\lambda\rangle_{H_k}|
 \leq\|h\|_{H_k}\varepsilon_k(\lambda)
 =\|f\|_{\mathcal H_k}\varepsilon_k(\lambda).
\]
For differences of probability measures, the discrepancy is therefore an integral probability metric in the sense described in the introduction, with the RKHS unit ball as its class of test functions.

\subsection{Extension of smooth tests}
\label{app:extension}
The proof of Theorem~\ref{thm:general-spectral-inverse} in Appendix~\ref{app:frequency-truncation} requires an extension of each test from the ball to a compactly supported function on $\R^d$ with controlled $\mathcal C^\beta$ norm.

\begin{lemma}[Bounded smooth-domain extension]
\label{lem:extension}
For every $\beta>0$, each $f\in\mathcal C^\beta(\B^d)$ has an extension
$Ef\in\mathcal C^\beta(\R^d)$ such that
\[
 (Ef)|_{\B^d}=f,\qquad
 \|Ef\|_{\mathcal C^\beta(\R^d)}
 \leq C_{d,\beta}\|f\|_{\mathcal C^\beta(\B^d)}.
\]
The extension may be chosen supported in a fixed larger ball.
\end{lemma}
\begin{proof}
Stein's extension theorem for smooth domains~\cite[Chapter~VI]{stein}
provides an extension with the stated norm bound, including for the
integer classes $C^{k-1,1}$. Multiplying this extension by a fixed
smooth cutoff that equals one on $\B^d$ then gives compact support
while preserving the restriction to the ball and changing the norm
bound only by a constant depending on $d$ and $\beta$.
\end{proof}

It follows that the intrinsic norm on the ball is equivalent to the
restriction norm
\[
 \|f\|_{\mathrm{res},\beta}
 :=\inf_{F|_{\B^d}=f}\|F\|_{\mathcal C^\beta(\R^d)}.
\]
Indeed, restriction decreases each derivative supremum and increment
seminorm, while the extension just constructed gives the reverse
inequality. These two observations yield
$\|f\|_{\mathcal C^\beta}\le\|f\|_{\mathrm{res},\beta}
\le C_{d,\beta}\|f\|_{\mathcal C^\beta}$.

\subsection{Fourier transforms and Sobolev norms}\label{app:fourier-basics}
We write $C_c^\infty(U)$ for smooth functions with compact support in
the open set $U$.
\paragraph{Fourier transforms on complex spaces.}
Our Sobolev test functions are real-valued, but their Fourier transforms can be complex-valued. Throughout this subsection we therefore write $L^p(\R^d)$ for $L^p(\R^d;\mathbb C)$ and use the scalar product $\langle f,h\rangle=\int f\overline h$ on $L^2(\R^d)$.

For $f\in L^1(\R^d;\mathbb C)$, our Fourier transform is
\[
 \widehat f(\xi)=(\mathcal Ff)(\xi)
 =(2\pi)^{-d/2}\int_{\R^d}e^{-i x\cdot\xi}f(x)\dd x.
\]
For $a\in L^1(\R^d)$, the inverse transform is
\[
 (\mathcal F^{-1}a)(x)=(2\pi)^{-d/2}
          \int_{\R^d}e^{i x\cdot\xi}a(\xi)\dd\xi.
\]
By the Fourier--Plancherel theorem, the transforms above extend from $L^1\cap L^2$ to mutually inverse unitary operators on $L^2(\R^d;\mathbb C)$. In particular, for $f,h\in L^2(\R^d;\mathbb C)$,
\begin{equation}\label{eq:fourier-plancherel-pairing}
 \int f(x)\overline{h(x)}\dd x
 =\int\widehat f(\xi)\overline{\widehat h(\xi)}\dd\xi.
\end{equation}

\paragraph{Real-valued functions and symmetry.}
The identity $e^{-it}=\cos t-i\sin t$ gives
$\overline{e^{it}}=e^{-it}$.
For $a\in L^1\cap L^2$, conjugating the inverse integral and
changing $\xi$ to $-\xi$ therefore give
\begin{equation}\label{eq:fourier-conjugation}
 \overline{\mathcal F^{-1}a}
 =\mathcal F^{-1}\bigl(\overline{a(-\cdot)}\bigr).
\end{equation}
To extend this identity to an arbitrary $a\in L^2$, use the truncations
$a_R=a\mathbf1_{\{|\xi|\leq R\}}$. They belong to $L^1\cap L^2$
by Cauchy--Schwarz on the finite-volume ball and converge to $a$ in
$L^2$. Since the inverse transform, reflection and complex conjugation
preserve $L^2$ distances, the identity passes to the limit, and injectivity
of the inverse transform then gives
\begin{equation}\label{eq:fourier-real-criterion}
 \mathcal F^{-1}a\text{ is real-valued}
 \quad\Longleftrightarrow\quad
 a(-\xi)=\overline{a(\xi)}\text{ for almost every }\xi.
\end{equation}
In particular, if $a$ is real-valued and even, then
\eqref{eq:fourier-real-criterion} shows that $\mathcal F^{-1}a$ is
real-valued, and applying the same argument to the forward transform
shows that $\mathcal Fa$ is real-valued as well.

\paragraph{Continuous representatives and Sobolev norms.}

If $f\in L^2$ also satisfies $\widehat f\in L^1$, the inverse
integral above defines a function $g$ that is continuous at every
point, by dominated convergence with the integrable bound
$|\widehat f(\xi)|$. Fourier inversion gives $g=f$ almost everywhere,
so $g$ is a continuous representative of $f$.
We will
verify this integrability condition for Sobolev functions of order
$t>d/2$ below, using weighted Cauchy--Schwarz.

For $f,g\in L^1(\R^d)$, define convolution by
$(f*g)(x)=\int f(x-y)g(y)\dd y$. Fubini and the change of variable
$z=x-y$ give the first of the following identities, while for
$f\in C_c^\infty(\R^d)$, integration by parts and differentiation
under the integral give the second and third, respectively:
\begin{equation}\label{eq:fourier-basic-identities}
 \widehat{f*g}=(2\pi)^{d/2}\widehat f\,\widehat g,
 \qquad \widehat{\partial^\eta f}(\xi)=(i\xi)^\eta\widehat f(\xi),
 \qquad \widehat{x^\eta f}(\xi)=i^{|\eta|}\partial_\xi^\eta\widehat f(\xi).
\end{equation}
The derivative identities extend by $L^2$ approximation whenever the corresponding
weak derivative or weighted function belongs to $L^2$.

To express this connection with spatial smoothness, for $t\geq0$
we use the real Sobolev space $H^t(\R^d)$ of real functions
$F\in L^2(\R^d)$ with the complex inner product in Fourier variables
and finite norm
\[
 \|F\|_{H^t(\R^d)}
 :=\|(1+|\xi|^2)^{t/2}\widehat F(\xi)\|_2.
\]
For an integer $k\geq1$, Plancherel and the derivative identities
in \eqref{eq:fourier-basic-identities}
identify $H^k(\R^d)=W^{k,2}(\R^d)$ with the functions whose weak
derivatives through order $k$ belong to $L^2$, with equivalent norm
\begin{equation}\label{eq:sobolev-derivative-norm}
 \|f\|_{H^k(\R^d)}^2
 \asymp \sum_{|\eta|\leq k}\|\partial^\eta f\|_2^2.
\end{equation}
Indeed, $\|\partial^\eta f\|_2^2
=\int|\xi^\eta|^2|\widehat f(\xi)|^2\dd\xi$ and
$\sum_{|\eta|\leq k}|\xi^\eta|^2\asymp(1+|\xi|^2)^k$, with
comparison constants depending only on $d$ and $k$. For $k=1$ the
identity is exact:
$\|f\|_{H^1}^2=\|f\|_2^2+\|\nabla f\|_2^2$.
It is this control of all derivatives together that gives the
integer-index improvement in Theorem~\ref{thm:general-spectral-inverse}.

Returning to continuous representatives, we can now verify the required
Fourier integrability for every $F\in H^t(\R^d)$ with $t>d/2$.
Weighted Cauchy--Schwarz gives
\begin{align*}
 \|\widehat F\|_1
 &=\int_{\R^d}
       \bigl[(1+|\xi|^2)^{t/2}|\widehat F(\xi)|\bigr]
       (1+|\xi|^2)^{-t/2}\dd\xi\\
 &\leq\|F\|_{H^t(\R^d)}
       \left(\int_{\R^d}(1+|\xi|^2)^{-t}\dd\xi\right)^{1/2}
 <\infty.
\end{align*}
The radial tail of the last integral is comparable to
$\int_1^\infty r^{d-1-2t}\dd r$ and converges because $2t>d$.
We may therefore apply the inversion argument above to obtain a
continuous representative of $F$ on all of $\R^d$, with
$\|F\|_\infty\leq(2\pi)^{-d/2}\|\widehat F\|_1
\leq C_{d,t}\|F\|_{H^t}$.

On the ball we use the restriction norm
\[
 \|f\|_{H^{t}(\B^d)}
 =\inf\bigl\{\|\widetilde f\|_{H^{t}(\R^d)}:
             \widetilde f|_{\B^d}=f\bigr\}.
\]
When $t>d/2$, a continuous representative
on the closed ball is obtained by restricting the representative of any
extension. Note that the choice of extension does not matter, as two continuous extensions that agree almost everywhere on the ball agree throughout its interior, and then on its boundary by continuity.

\paragraph{Fourier transforms of finite measures.}
For the Fourier transform of a finite signed measure $\lambda$ on
$\R^d$, as defined in Section~\ref{sec:fourier-kernel}, the same
symmetry follows by conjugating the defining integral and using that
$\lambda$ is real:
\begin{equation}\label{eq:fourier-measure-symmetry}
 \widehat\lambda(-\xi)=\overline{\widehat\lambda(\xi)}.
\end{equation}
When $\dd\lambda=h\dd x$ with $h\in L^1(\R^d)$, we recover
$\widehat\lambda=\widehat h$, but the measure formulation also covers
atoms and measures without a density. In all these cases the transform
is bounded by
$|\widehat\lambda(\xi)|\leq(2\pi)^{-d/2}\|\lambda\|_{\TV}$
and is continuous: the latter follows by dominated convergence against
$|\lambda|$, since the exponentials have modulus one.

To use this transform in test integrals, let
$g\in L^1(\R^d;\mathbb C)$ and let $G=\mathcal F^{-1}g$ denote
its bounded continuous inverse-integral representative. For uniqueness
and weighted duality, we will use the pairing identity
\begin{equation}\label{eq:fourier-measure-pairing}
 \begin{aligned}
 \int_{\R^d}G(x)\dd\lambda(x)
 &=(2\pi)^{-d/2}\int_{\R^d}g(\xi)
       \left(\int_{\R^d}e^{ix\cdot\xi}\dd\lambda(x)\right)\dd\xi\\
 &=\int_{\R^d}g(\xi)\overline{\widehat\lambda(\xi)}\dd\xi.
 \end{aligned}
\end{equation}
To justify interchanging the two integrals, note that the absolute
integral is
\[
 (2\pi)^{-d/2}\int\!\int
       |e^{ix\cdot\xi}g(\xi)|\dd\xi\dd|\lambda|(x)
 =(2\pi)^{-d/2}\|\lambda\|_{\TV}\|g\|_1<\infty.
\]
Fubini therefore justifies the first equality in
\eqref{eq:fourier-measure-pairing}, while the definition of
$\widehat\lambda$ and reality of $\lambda$ give the second. No reality assumption
on $G$ was needed for the pairing itself. If
$g(-\xi)=\overline{g(\xi)}$ almost everywhere, however, conjugating
the inverse integral and reflecting $\xi$ show that $G$ is real-valued.
Whenever $g\in L^1\cap L^2$, its inverse-integral representative
also agrees with the inverse $L^2$ transform.

Applying this pairing to smooth tests shows that the transform determines
the measure uniquely:
\begin{equation}\label{eq:fourier-measure-uniqueness}
 \widehat\lambda=0\text{ almost everywhere}
 \quad\Longrightarrow\quad \lambda=0.
\end{equation}
Indeed, continuity first gives $\widehat\lambda=0$ everywhere.
For $f\in C_c^\infty(\R^d)$, the Sobolev estimate above gives
$\widehat f\in L^1$. Fourier inversion and
\eqref{eq:fourier-measure-pairing} then give
\[
 \int f\dd\lambda
 =\int\widehat f(\xi)\overline{\widehat\lambda(\xi)}\dd\xi=0.
\]
Since $\lambda$ is finite, uniform approximation by smooth compactly supported functions extends this identity to every continuous compactly supported test. It follows that $\lambda=0$, which proves \eqref{eq:fourier-measure-uniqueness} and, by application to the difference of two measures, gives uniqueness.

For this finite signed measure and $t>d/2$, the negative Sobolev norm is
\[
 \|\lambda\|_{H^{-t}(\R^d)}^2
 =\int_{\R^d}(1+|\xi|^2)^{-t}
             |\widehat\lambda(\xi)|^2\dd\xi.
\]
This is finite because $\widehat\lambda$ is bounded and
$(1+|\xi|^2)^{-t}$ is integrable, as verified above. The opposite
Sobolev indices arise from splitting the Fourier pairing into
reciprocal weights: for $F\in H^t(\R^d)$,
\eqref{eq:fourier-measure-pairing} and Cauchy--Schwarz give
\begin{align*}
 \left|\int F\dd\lambda\right|
 &=\left|\int
       \bigl[(1+|\xi|^2)^{t/2}\widehat F(\xi)\bigr]
       \overline{\bigl[(1+|\xi|^2)^{-t/2}
                       \widehat\lambda(\xi)\bigr]}\dd\xi\right|\\
 &\leq\|(1+|\xi|^2)^{t/2}\widehat F\|_2
       \|(1+|\xi|^2)^{-t/2}\widehat\lambda\|_2
 =\|F\|_{H^t}\|\lambda\|_{H^{-t}}.
\end{align*}
The following Sobolev instance of the RKHS duality in
Appendix~\ref{app:rkhs-duality} shows that this bound gives the exact
norm of the integration functional on $H^t(\R^d)$.
\begin{proposition}[Standard Sobolev duality]
\label{prop:sobolev-measure-duality}
Let $t>d/2$ and let $\lambda$ be a finite signed measure on
$\R^d$. Using the continuous representative of each
$F\in H^t(\R^d)$, we have
\begin{equation}\label{eq:sobolev-measure-duality}
 \sup_{\|F\|_{H^t(\R^d)}\leq1}\left|\int F\dd\lambda\right|
 =\|\lambda\|_{H^{-t}(\R^d)}.
\end{equation}
\end{proposition}
\begin{proof}
We first identify the representer of evaluation in $H^t(\R^d)$.
Write $w_t(\xi)=(1+|\xi|^2)^{-t}$ and define $K_x$ through
\[
 \widehat{K_x}(\xi)=(2\pi)^{-d/2}e^{-ix\cdot\xi}w_t(\xi).
\]
Since $w_t$ is integrable, $\|K_x\|_{H^t}^2=(2\pi)^{-d}\int w_t<\infty$,
while $\widehat{K_x}(-\xi)=\overline{\widehat{K_x}(\xi)}$ implies, by
\eqref{eq:fourier-real-criterion}, that $K_x$ is real.
Fourier inversion therefore gives, for every
$F\in H^t(\R^d)$,
\[
 \langle F,K_x\rangle_{H^t}
 =(2\pi)^{-d/2}\int\widehat F(\xi)e^{ix\cdot\xi}\dd\xi
 =(\mathcal F^{-1}\widehat F)(x)=F(x),
\]
so $H^t(\R^d)$ is an RKHS with canonical feature map $x\mapsto K_x$.
This map is uniformly bounded by the norm identity above and continuous
by dominated convergence, so its mean
$M_\lambda=\int K_x\dd\lambda(x)$ exists for every finite signed
measure on $\R^d$. Commuting the Fourier transform with this integral
and applying Fubini then give
\[
 \widehat{M_\lambda}(\xi)
 =(2\pi)^{-d/2}w_t(\xi)\int e^{-ix\cdot\xi}\dd\lambda(x)
 =w_t(\xi)\widehat\lambda(\xi).
\]
The duality argument in Appendix~\ref{app:rkhs-duality} applies to this
bounded continuous feature map on $\R^d$, and hence
\[
 \sup_{\|F\|_{H^t}\leq1}\left|\int F\dd\lambda\right|
 =\|M_\lambda\|_{H^t}
 =\left(\int w_t(\xi)|\widehat\lambda(\xi)|^2\dd\xi\right)^{1/2}
 =\|\lambda\|_{H^{-t}}.
\]
\end{proof}
\subsection{Spectral identities and Lipschitz continuity}
\label{app:fourier-spectrum}
To justify the mean-coordinate and norm identities
\eqref{eq:fourier-mean-coordinates}--\eqref{eq:fourier-mean-norm}, we
check the integrability of the Fourier features before proving the
stability and injectivity assertions of
Proposition~\ref{prop:general-spectral-kernel}.

\begin{proof}[Proof of the spectral identities and Proposition~\ref{prop:general-spectral-kernel}]
Let $q$ be an even probability density and write $H=H_q=L^2(q;\R^2)$.
By \eqref{eq:fourier-kernel}, $k_q$ is the scalar product of the features
\eqref{eq:fourier-feature-map}, each of norm one. In particular, for
any finite collection of points $x_i$ and real coefficients $\zeta_i$,
we have
\[
 \sum_{i,j}\zeta_i\zeta_jk_q(x_i,x_j)
 =\left\|\sum_i \zeta_i\Phi_q(x_i)\right\|_H^2\geq0,
\]
which is the positive definiteness of $k_q$.

As established in Section~\ref{sec:fourier-kernel}, $\Phi_q$ is
continuous into $H$. Its image is separable because $\R^d$ is separable, so
continuity and the constant norm one ensure Bochner integrability
against every finite signed measure $\lambda$. The mean-coordinate
calculation \eqref{eq:fourier-mean-coordinates} can be justified by
testing this integral against $h=(h_1,h_2)\in H$, since Cauchy--Schwarz
and $\int q=1$ give
\[
 \int\!\int
 |h(\omega)\cdot\Phi_q(x)(\omega)|q(\omega)\dd\omega\dd|\lambda|(x)
 \leq\|\lambda\|_{\TV}\int|h(\omega)|q(\omega)\dd\omega
 \leq\|\lambda\|_{\TV}\|h\|_H<\infty.
\]
We may therefore use Fubini to identify the scalar product with $h$
as $\int(C_\lambda h_1+S_\lambda h_2)q$, with the coordinates defined
in Section~\ref{sec:fourier-kernel}. Both belong to $L^2(q)$, so the
identity holds in $H$, justifying \eqref{eq:fourier-mean-coordinates}
and hence the norm formula \eqref{eq:fourier-mean-norm} with its
normalization.

If $q>0$ almost everywhere and $\varepsilon_{k_q}(\lambda)=0$,
the nonnegative integrand in the spectral identity must vanish almost
everywhere. Positivity of $q$ then gives $\widehat\lambda=0$ almost
everywhere, and hence $\lambda=0$ by the finite-measure uniqueness
statement \eqref{eq:fourier-measure-uniqueness}.

For the Lipschitz bound, the kernel identity already proved gives
$\|\Phi_q(x)-\Phi_q(y)\|_H^2=2-2k_q(x,y)$.
Using $2(1-\cos u)=4\sin^2(u/2)\leq u^2$ and then
$|\omega\cdot(x-y)|\leq|\omega|\,|x-y|$, we obtain
\begin{align*}
 \|\Phi_q(x)-\Phi_q(y)\|_H^2
 &=\int 2\bigl(1-\cos(\omega\cdot(x-y))\bigr)
                          q(\omega)\dd\omega\\
 &\leq\int|\omega\cdot(x-y)|^2q(\omega)\dd\omega\\
 &\leq|x-y|^2\int|\omega|^2q(\omega)\dd\omega.
\end{align*}
When the second moment is finite, taking square roots gives the global Lipschitz bound \eqref{eq:fourier-general-lipschitz}.

For necessity, suppose that $\Phi_q$ is $L$-Lipschitz on a ball
of positive radius. Take an interior point $x$ of that ball and
a coordinate unit vector $e_j$. The kernel identity gives
\[
 \frac{\|\Phi_q(x+he_j)-\Phi_q(x)\|_{H_q}^2}{h^2}
 =\int\frac{2(1-\cos(h\omega_j))}{h^2}q(\omega)\dd\omega.
\]
For sufficiently small nonzero $h$, both points lie in the ball and
the left side is bounded by $L^2$. Since the nonnegative integrands
on the right converge pointwise to $\omega_j^2q(\omega)$, we may use
Fatou's lemma to conclude that
\[
 \int\omega_j^2q(\omega)\dd\omega
 \leq\liminf_{h\to0}
 \int\frac{2(1-\cos(h\omega_j))}{h^2}q(\omega)\dd\omega
 \leq L^2.
\]
Summing over the $d$ coordinate directions proves that the second
spectral moment is finite.

\end{proof}

\subsection{Profile comparisons and the second moment}
\label{app:profile-calculus}
We derive the comparisons for changes of scale and sums over frequency
bands that enter the inverse estimates in Appendix~\ref{app:profile-cutoff-evaluation}.
We then determine when the profile weight is integrable (Lemma~\ref{lem:profile:integrability})
and apply Proposition~\ref{prop:general-spectral-kernel} to the second moment of $q_{s,A}$
to prove Proposition~\ref{prop:spectral-kernel}.

Throughout this subsection, $A$ is a spectral profile as in
Definition~\ref{def:profile:admissible}, $D_A$ is its doubling constant,
and $p_A=\log_2D_A$. In each comparison below, the constants may depend
on the fixed profile and the stated fixed parameters, but are uniform
over all the indices, frequencies or arguments in the indicated ranges.

\begin{enumerate}[label=(\roman*),font=\normalfont\bfseries,leftmargin=*,itemsep=8pt]
\item \textbf{Comparable arguments and growth of the profile.}
For $u\geq t\geq1$, iterating doubling gives
\begin{equation}\label{eq:profile:power-comparison}
 1\leq\frac{A(u)}{A(t)}\leq D_A(u/t)^{p_A}.
\end{equation}
Indeed, choose the integer $m\geq0$ with $2^m\leq u/t<2^{m+1}$.
Monotonicity and the doubling inequality give
\[
 \begin{aligned}
 A(t)\leq A(u)\leq A(2^{m+1}t)
 &\leq D_AA(2^mt)\leq\cdots\leq D_A^{m+1}A(t)\\
 &=D_A(2^m)^{p_A}A(t)\leq D_A(u/t)^{p_A}A(t).
 \end{aligned}
\]
More precisely, if the ratio of the arguments is bounded by a fixed
$L\geq1$ in either direction, at most $\lceil\log_2L\rceil$
doublings suffice. Applying this observation in both directions gives
\begin{equation}\label{eq:profile:comparable-arguments}
 C_L^{-1}A(t)\leq A(u)\leq C_LA(t),\qquad
 C_L=D_A^{\lceil\log_2L\rceil},\qquad
 u,t\geq1,\quad L^{-1}\leq u/t\leq L.
\end{equation}
Thus $u\asymp t$ implies $A(u)\asymp A(t)$ with constants that
do not depend on the particular arguments. Taking reciprocals gives
the same comparison for $1/A$.
For adjacent integer arguments, $N\leq N+1\leq2N$ gives the useful
special case
\begin{equation}\label{eq:profile:unit-shift}
 A(N)\leq A(N+1)\leq D_AA(N),\qquad N\geq1.
\end{equation}
Taking $t=1$ in \eqref{eq:profile:power-comparison} and then taking
logarithms also gives
\begin{equation}\label{eq:profile:polynomial-growth}
 A(1)\leq A(u)\leq D_AA(1)u^{p_A}\quad(u\geq1),\qquad
 \log A(u)=O(\log u)\quad(u\to\infty).
\end{equation}

\item \textbf{Geometric frequency scales and logarithms.}
Recall the bands from \eqref{eq:general-frequency-cost}:
$\mathcal A_0=\{|\omega|\leq2\}$ and
$\mathcal A_j=\{2^j<|\omega|\leq2^{j+1}\}$ for $j\geq1$.
For a radius $R$ with $2^j\leq R\leq2^{j+1}$ and $j\geq1$,
we have, for each fixed $\gamma>0$,
\begin{equation}\label{eq:profile:dyadic-scales}
 R^{-\gamma}\asymp2^{-\gamma j},\qquad
 1+R^2\asymp2^{2j},\qquad
 \ell(R)\asymp\ell(R^2)\asymp1+j.
\end{equation}
The first comparison follows from
$2^{-\gamma(j+1)}\leq R^{-\gamma}\leq2^{-\gamma j}$, and the
second from $2^{2j}\leq1+R^2\leq1+2^{2j+2}$.
For the logarithms, $e\leq2^{j+1}$ gives
\[
 j\log2\leq\ell(R)\leq\log(e+2^{j+1})\leq(j+2)\log2,
\]
while $e\leq2^{2j+2}$ similarly gives
\[
 2j\log2\leq\ell(R^2)\leq\log(e+2^{2j+2})\leq(2j+3)\log2.
\]
Since $j\geq1$, both pairs of bounds are fixed multiples of $1+j$.
In particular, setting $R=|\omega|$ proves these comparisons
simultaneously for every $j\geq1$ and every $\omega\in\mathcal A_j$.

We will also change frequency scales by fixed multiplicative factors
or powers. For fixed $C,a>0$,
\begin{equation}\label{eq:profile:log-rescaling}
 \ell(CR^a)\asymp\ell(R),\qquad
 A(\ell(CR^a))\asymp A(\ell(R)),\qquad R\geq1.
\end{equation}
To see the first comparison for large $R$, write
$\ell(CR^a)=a\log R+\log(C+eR^{-a})=a\log R+O(1)$.
On the remaining bounded interval, the ratio of the two positive
continuous functions is bounded above and below, so the same comparison
holds for all $R\geq1$. We then apply
\eqref{eq:profile:comparable-arguments} to obtain the second comparison.
The constants may depend on $a$ and $C$, but not on $R$, and by monotonicity,
the same conclusion holds when the argument lies between two fixed
positive multiples of $R^a$.

\item \textbf{The weight on a frequency band.}
For $j\ge1$ and $\omega\in\mathcal A_j$, \eqref{eq:profile:dyadic-scales} gives $(1+|\omega|^2)^{-s}\asymp2^{-2sj}$, while \eqref{eq:profile:dyadic-scales} and \eqref{eq:profile:comparable-arguments} give $A(\ell(|\omega|^2))\asymp A(1+j)$. Substituting both estimates into the weight gives the first comparison below on these annuli, with constants independent of both $j$ and $\omega$.
\begin{equation}\label{eq:profile:annular-cost}
 \begin{aligned}
 w_{s,A}(\omega)
 =\frac{(1+|\omega|^2)^{-s}}{A(\ell(|\omega|^2))}
 &\asymp\frac{2^{-2sj}}{A(1+j)}
       &&(j\geq0,\ \omega\in\mathcal A_j),\\
 b_j(w_{s,A})&\asymp2^{2sj}A(1+j)
       &&(j\geq0).
 \end{aligned}
\end{equation}

To include $j=0$, we return to the exact definition
\eqref{eq:common-spectral-energy}, since $\mathcal A_0$ contains
zero and the estimate for $|\omega|^{-\gamma}$ does not apply
there. Using monotonicity in that definition, we obtain
\[
 \frac{5^{-s}}{A(\log(e+4))}
 \leq w_{s,A}(\omega)\leq\frac1{A(1)}
 \qquad(\omega\in\mathcal A_0),
\]
and \eqref{eq:profile:comparable-arguments} compares the fixed
arguments $\log(e+4)$ and $1$, proving the first line of
\eqref{eq:profile:annular-cost} also for this ball.
Having proved the weight bounds for every band, we take reciprocals
and the essential supremum on each one to obtain the second line of
\eqref{eq:profile:annular-cost}.

The same reasoning applies whenever two radii are comparable. For a
fixed $L\geq1$, we have
\begin{equation}\label{eq:profile:radial-comparison}
 w_{s,A}(re_1)\asymp w_{s,A}(Re_1)
 \qquad(R\geq1,\quad R/L\leq r\leq LR),
\end{equation}
because $1+r^2\asymp1+R^2$, and
\eqref{eq:profile:log-rescaling} and monotonicity compare the
logarithmic arguments before we apply
\eqref{eq:profile:comparable-arguments}.
All constants are independent of $r$ and $R$.
Consequently, for every fixed $n_0>0$, the geometric frequencies
$n_j=n_02^j$ satisfy
\begin{equation}\label{eq:profile:geometric-frequencies}
 w_{s,A}(n_je_1)
 \asymp\frac{2^{-2sj}}{A(1+j)}
 \asymp\frac{n_j^{-2s}}{A(j)},\qquad j\geq1.
\end{equation}
To obtain \eqref{eq:profile:geometric-frequencies}, we use
\eqref{eq:profile:radial-comparison} to compare $n_j$ with $2^j$,
\eqref{eq:profile:dyadic-scales} at $R=2^j$, and
\eqref{eq:profile:unit-shift} to replace $A(1+j)$ by $A(j)$,
and the constants may depend on $n_0$ but not on $j$.

\item \textbf{Sums over blocks of comparable indices.}
Fix $L\geq1$ and let $I$ be any nonempty finite set of positive
integers satisfying $N/L\leq j\leq LN$ for every $j\in I$, where
$N\geq1$. By \eqref{eq:profile:comparable-arguments}, every $A(j)$
is between $C_L^{-1}A(N)$ and $C_LA(N)$, with the same constants
for every index in the set. Summing these inequalities and their
reciprocals gives
\begin{equation}\label{eq:profile:block-comparison}
 \sum_{j\in I}A(j)\asymp\#I\,A(N),\qquad
 \sum_{j\in I}\frac1{A(j)}\asymp\frac{\#I}{A(N)}.
\end{equation}

In particular, for $I_N=\{\lceil N/2\rceil,\ldots,N\}$, with integer $N\geq2$,
we have $N/2\leq\#I_N=N-\lceil N/2\rceil+1\leq N$, and hence
\begin{equation}\label{eq:profile:reciprocal-block}
 \sum_{j\in I_N}\frac1{A(j)}
 \asymp\frac{\#I_N}{A(N)}\asymp\frac{N}{A(N)}.
\end{equation}
The reciprocal sum over all indices
$1,\ldots,N$ is not covered by this fixed-ratio comparison.
For the sum of $A$ itself, however, we can bound the entire prefix
from above by monotonicity and obtain a lower bound by retaining its
final block:
\[
 \frac{N}{2D_A}A(N)
 \leq\sum_{j\in I_N}A(j)
 \leq\sum_{j=1}^N A(j)\leq NA(N).
\]
The lower bound uses $A(j)\geq D_A^{-1}A(N)$ for $j\in I_N$.
Including the immediate case $N=1$, we therefore obtain
\begin{equation}\label{eq:profile:sum-asymptotic}
 \sum_{j=1}^N A(j)\asymp NA(N),\qquad N\geq1.
\end{equation}

\item \textbf{Sums with a geometric factor.}
For a fixed $\gamma>0$ and integer $J\geq0$, we retain the term $j=J$
for the lower bound. For the upper bound, we use $A(1+j)\leq A(1+J)$,
write $m=J-j$, and extend the resulting geometric sum to all $m\geq0$.
This gives
\begin{equation}\label{eq:profile:subcritical-sum}
 \begin{aligned}
 2^{\gamma J}A(1+J)
 &\leq\max_{0\leq j\leq J}2^{\gamma j}A(1+j)
 \leq\sum_{j=0}^J2^{\gamma j}A(1+j)\\
 &\leq2^{\gamma J}A(1+J)\sum_{m\geq0}2^{-\gamma m}.
 \end{aligned}
\end{equation}
Since the geometric series is finite, both the maximum and the sum
are comparable to the last term, uniformly in $J$.
For a decaying geometric factor, the polynomial growth bound
\eqref{eq:profile:polynomial-growth} gives
\begin{equation}\label{eq:profile:geometric-convergence}
 \sum_{j\geq0}2^{-\gamma j}A(1+j)
 \leq D_AA(1)\sum_{j\geq0}2^{-\gamma j}(1+j)^{p_A}<\infty.
\end{equation}
The series on the right converges by the ratio test, since the ratio of
consecutive terms is $2^{-\gamma}((j+2)/(j+1))^{p_A}$ and tends to $2^{-\gamma}<1$. At $\beta=s\notin\mathbb N$, we use \eqref{eq:profile:sum-asymptotic}
in Appendix~\ref{app:profile-cutoff-evaluation} to estimate
$\sum_{j=0}^{J}A(1+j)$ and obtain the first case of
\eqref{eq:profile:critical-cost}. At $s=s_{\mathrm F}$, the second-moment
series reduces to $\sum_{j\ge1}1/A(1+j)$. In the proof of
Proposition~\ref{prop:spectral-kernel} below, we compare this series with
the integral defining $F_A$ in \eqref{eq:profile:tail} to obtain the
critical case of \eqref{eq:family-lipschitz-range}.
\end{enumerate}

\begin{lemma}[Integrability of the profile weights]
\label{lem:profile:integrability}
Let $A$ be a spectral profile and $s>0$. Then
$Z_{s,A}=\int_{\R^d}w_{s,A}(\omega)\dd\omega$ is finite if and only if
$s>d/2$, or $s=d/2$ and $A$ is admissible.
\end{lemma}

\begin{proof}
In polar coordinates,
\[
 Z_{s,A}=\sigma_{d-1}\int_0^\infty
   \frac{r^{d-1}}{(1+r^2)^sA(\ell(r^2))}\dd r,
 \qquad \sigma_{d-1}=|S^{d-1}| .
\]
On $[0,1]$ the integrand is at most $A(1)^{-1}$, because $\ell(r^2)\ge\ell(0)=1$
and $A$ is nondecreasing, so that part is finite for every $s>0$. For $r\ge1$
we have $r^2\le1+r^2\le2r^2$, hence $2^{-s}r^{-2s}\le(1+r^2)^{-s}\le r^{-2s}$,
and therefore $Z_{s,A}<\infty$ if and only if
\[
 J=\int_1^\infty\frac{r^{d-1-2s}}{A(\ell(r^2))}\dd r<\infty .
\]
If $s>d/2$, then $A(\ell(r^2))\ge A(1)$ gives
$J\le A(1)^{-1}\int_1^\infty r^{d-1-2s}\dd r=A(1)^{-1}(2s-d)^{-1}<\infty$.

If $s=d/2$, substitute $u=\ell(r^2)$. Then $\dd u=2r(e+r^2)^{-1}\dd r$, so
$\dd r/r=\tfrac12(e+r^2)r^{-2}\dd u$ with $1\le(e+r^2)r^{-2}\le e+1$ for
$r\ge1$, and with $u_1=\ell(1)=\log(e+1)$ we obtain
\[
 \tfrac12F_A(u_1)\le J\le\tfrac{e+1}2F_A(u_1).
\]
Since $u_1>1$, Definition~\ref{def:profile:admissible} makes $F_A(u_1)$
finite exactly when $A$ is admissible.

If $s<d/2$, then \eqref{eq:profile:power-comparison} with $t=1$ gives
$A(u)\le D_AA(1)u^{p_A}$ for $u\ge1$. Since $e+r^2\le(e+1)r^2$ for $r\ge1$, we
have $\ell(r^2)\le\log(e+1)+2\log r$, so with $\delta=d-2s>0$ and $r=e^v$,
\[
 J\ge\frac{1}{D_AA(1)}\int_1^\infty
   \frac{r^{\delta-1}}{(\log(e+1)+2\log r)^{p_A}}\dd r
 =\frac{1}{D_AA(1)}\int_0^\infty
   \frac{e^{\delta v}}{(\log(e+1)+2v)^{p_A}}\dd v=\infty .
\]
\end{proof}

\begin{proof}[Proof of Proposition~\ref{prop:spectral-kernel}]
Write $q=q_{s,A}=Z_{s,A}^{-1}w_{s,A}$ as in \eqref{eq:fourier-density}.
Since $q$ is an even probability density, Proposition~\ref{prop:general-spectral-kernel}
reduces the Lipschitz criterion to the finiteness of its second moment.
On $\mathcal A_0=\{|\omega|\le2\}$ we have
$\int_{\mathcal A_0}|\omega|^2q(\omega)\dd\omega\le4\int_{\mathcal A_0}q(\omega)\dd\omega\le4$.

For $j\ge1$, the annulus $\mathcal A_j=\{2^j<|\omega|\le2^{j+1}\}$
has volume $|\B^d|(2^d-1)2^{dj}$, and $|\omega|^2\asymp2^{2j}$
throughout $\mathcal A_j$. Since $0<Z_{s,A}<\infty$ is independent of $j$,
\eqref{eq:profile:annular-cost} gives
$q(\omega)\asymp2^{-2sj}/A(1+j)$ uniformly on these annuli. We therefore obtain
\[
 \int_{\mathcal A_j}|\omega|^2q(\omega)\dd\omega
 \asymp\frac{2^{dj}2^{2j}2^{-2sj}}{A(1+j)}
 =\frac{2^{-2(s-s_{\mathrm F})j}}{A(1+j)},
 \qquad s_{\mathrm F}=1+d/2.
\]
The annuli are disjoint and cover $\{|\omega|>2\}$. Summing their
contributions, with comparison constants independent of $j$, we see that
the full second moment is finite exactly when
$\sum_{j\ge1}2^{-2(s-s_{\mathrm F})j}/A(1+j)$ converges.

If $s>s_{\mathrm F}$, then $A(1+j)\ge A(1)>0$, so the series is bounded
above by the convergent geometric series
$A(1)^{-1}\sum_{j\ge1}2^{-2(s-s_{\mathrm F})j}$.
If $d/2\le s<s_{\mathrm F}$,
\eqref{eq:profile:polynomial-growth} gives $A(1+j)\le D_AA(1)(1+j)^{p_A}$.
The $j$th term is therefore at least
$2^{2(s_{\mathrm F}-s)j}/[D_AA(1)(1+j)^{p_A}]$, which tends to infinity
because the numerator grows exponentially. Thus the series diverges.

At $s=s_{\mathrm F}$ the series reduces to $\sum_{j\ge1}1/A(1+j)$.
Since $1/A$ is nonincreasing, for each $j\ge1$ we have
\[
 \int_{j+1}^{j+2}\frac{du}{A(u)}
 \le \frac{1}{A(1+j)}
 \le \int_j^{j+1}\frac{du}{A(u)}.
\]
Summing these inequalities and using the definition of $F_A$ in
\eqref{eq:profile:tail}, we obtain
$F_A(2)\le\sum_{j\ge1}1/A(1+j)\le F_A(1)$.
Since $F_A(1)=\int_1^2du/A(u)+F_A(2)$ and
$\int_1^2du/A(u)\le1/A(1)<\infty$, the series converges exactly when
$F_A(1)<\infty$, which is the admissibility condition in
Definition~\ref{def:profile:admissible}.

In the finite-moment cases, Proposition~\ref{prop:general-spectral-kernel}
gives a global Lipschitz bound for $\Phi_{s,A}$. Conversely, if
$\Phi_{s,A}$ were Lipschitz on any ball of positive radius, the same
proposition would imply finiteness of the second moment. This proves
\eqref{eq:family-lipschitz-range}.
\end{proof}

\subsection{Sums of dilated profile features}
\label{app:assembled-features}
\begin{proof}[Proof of Proposition~\ref{prop:universal:assembly}]
Since the fixed Fourier feature map has
$\|\Phi_\ast(x)\|_{H_\ast}=1$ for every $x\in\R^d$, we have
\[
 \sum_{j\ge0}
       \|\sqrt{a_j}\,2^{-j}\Phi_\ast(2^jx)\|_{H_\ast}^2
 =\sum_{j\ge0}a_j2^{-2j}<\infty.
\]
Thus \eqref{eq:universal:assembled-features} defines a vector in
the Hilbert direct sum $H_\oplus$ and gives the stated norm. Applying the
global Lipschitz bound for $\Phi_\ast$ to each component, we obtain
\[
 \begin{aligned}
 \|\Phi_\ast[\mathbf a](x)-\Phi_\ast[\mathbf a](y)\|_{H_\oplus}^2
 &=\sum_{j\ge0}a_j2^{-2j}
       \|\Phi_\ast(2^jx)-\Phi_\ast(2^jy)\|_{H_\ast}^2\\
 &\le\sum_{j\ge0}a_j2^{-2j}L_\ast^2\,2^{2j}|x-y|^2
 =L_\ast^2\left(\sum_{j\ge0}a_j\right)|x-y|^2,
 \end{aligned}
\]
which proves \eqref{eq:universal:assembly-bounds}.

To identify the spectral weight, we use the Fourier representation
of the base kernel and change variables $\omega=2^j\xi$ in each
integral:
\[
 \begin{aligned}
 \langle\Phi_\ast[\mathbf a](x),\Phi_\ast[\mathbf a](y)\rangle_{H_\oplus}
 &=\sum_{j\ge0}a_j2^{-2j}
       \int_{\R^d}q_\ast(\xi)
          \cos\bigl(2^j\xi\cdot(x-y)\bigr)\,\dd\xi\\
 &=\sum_{j\ge0}
       \int_{\R^d}a_j2^{-(d+2)j}q_\ast(2^{-j}\omega)
          \cos\bigl(\omega\cdot(x-y)\bigr)\,\dd\omega\\
 &=\int_{\R^d}w_{\mathbf a}(\omega)
          \cos\bigl(\omega\cdot(x-y)\bigr)\,\dd\omega.
 \end{aligned}
\]
The interchange is justified by
$\sum_ja_j2^{-2j}\int q_\ast=\sum_ja_j2^{-2j}<\infty$.
For the fixed base $q_\ast=q_{s_\ast,A_\ast}$, positivity and
continuity follow from the corresponding properties of $A_\ast$,
and since $A_\ast$ is nondecreasing and $s_\ast>0$, $q_\ast$ is
also radially nonincreasing and bounded by $q_\ast(0)$. Thus
\[
 0\le a_j2^{-(d+2)j}q_\ast(2^{-j}\omega)
 \le q_\ast(0)a_j2^{-(d+2)j},\qquad \omega\in\R^d,
\]
and the summability of $\mathbf a$ gives uniform convergence of the series defining $w_{\mathbf a}$. Its sum is continuous by uniform convergence and radially nonincreasing because each summand is. Moreover, since $q_\ast$ is positive everywhere and at least one $a_j$ is positive, the sum is positive at every frequency.
Moreover, Tonelli's theorem and the same change of variables give
\[
 \begin{aligned}
 \int_{\R^d}w_{\mathbf a}(\omega)\,\dd\omega
 &=\sum_{j\ge0}a_j2^{-2j}>0,\\
 \int_{\R^d}|\omega|^2w_{\mathbf a}(\omega)\,\dd\omega
 &=\sum_{j\ge0}a_j
       \int_{\R^d}|\xi|^2q_\ast(\xi)\,\dd\xi
 =L_\ast^2\sum_{j\ge0}a_j<\infty.
 \end{aligned}
\]
To obtain the energy identity and injectivity asserted in
Proposition~\ref{prop:universal:assembly}, we apply
\eqref{eq:general-energy-discrepancy} and
Proposition~\ref{prop:general-spectral-kernel} to
$q_{w_{\mathbf a}}$, using the identity
$k_{\mathbf a}=Z_{w_{\mathbf a}}k_{q_{w_{\mathbf a}}}$ for the
assembled kernel.
\end{proof}

\section{Construction of oscillatory witnesses}
\label{app:oscillatory-sharpness}
In~\ref{app:oscillatory-tests} we prove the $\mathcal C^\beta$ estimate used in
Step~3 of~\ref{app:oscillatory-construction} to normalize the oscillatory tests.
In~\ref{app:oscillatory-construction} we prove Proposition~\ref{prop:general-oscillatory-witnesses}
by constructing the probability pairs and choosing the signs of their oscillations.

\subsection{Smoothness of oscillatory tests}\label{app:oscillatory-tests}
To use the oscillatory perturbations as tests, we first control their
smoothness at one frequency and over geometric sequences of frequencies.

\begin{lemma}[Smooth tests at one or several scales]
\label{lem:holder-synthesis}
For each scale $0<h\leq1$, let $u_h$ be a smooth function on $\R^d$ satisfying
$\|\partial^\nu u_h\|_\infty\leq C_m h^{-m}$ whenever $|\nu|=m$.
For each $\beta>0$, the functions $h^\beta u_h$ have uniformly bounded
$\mathcal C^\beta$ norm, with a bound depending only on $d$, $\beta$
and $C_0,\ldots,C_{\lceil\beta\rceil}$.
To combine several scales, fix $b>1$ and $0<h_0\leq1$, and choose
the values $h_j$ from the geometric sequence $h_j=h_0b^{-j}$,
$j\geq0$. If $\beta$ is noninteger, then for every finite set of
indices $I\subset\mathbb N_0$, the sum
$F=\sum_{j\in I}h_j^\beta u_{h_j}$ also has uniformly bounded
$\mathcal C^\beta$ norm, with a bound depending additionally on $b$
but independent of the choice of $I$ and the number of selected scales.
\end{lemma}
\begin{proof}
Write $\beta=r+\alpha$ with $0<\alpha\leq1$. To bound the
$\mathcal C^\beta$ norm in \eqref{eq:holder-norm}, we first control
the supremum norms of all derivatives through order $r$: for
$|\eta|\leq r$, the hypothesis and $h\leq1$ give
\[
 \|\partial^\eta(h^\beta u_h)\|_\infty
 =h^\beta\|\partial^\eta u_h\|_\infty
 \leq C_{|\eta|}h^{\beta-|\eta|}\leq C_{|\eta|}.
\]
It remains to bound the $\alpha$-H\"older seminorms of the derivatives
of order $r$. Fix $|\nu|=r$, write $g=\partial^\nu(h^\beta u_h)$,
and let $t=|x-y|>0$. Applying the supremum bound to both values gives
\[
 |g(x)-g(y)|\leq |g(x)|+|g(y)|
 \leq2C_rh^{\beta-r}=2C_rh^\alpha.
\]
To obtain a bound that also uses the distance $t$, observe that the
derivatives of order $r+1$ give
$\|\nabla g\|_\infty\leq\sqrt d\,C_{r+1}h^{\alpha-1}$.
The fundamental theorem of calculus along the segment from $y$ to $x$
therefore yields
\[
 |g(x)-g(y)|
 =\left|\int_0^1\nabla g\bigl(y+s(x-y)\bigr)\cdot(x-y)\dd s\right|
 \leq t\|\nabla g\|_\infty
 \leq\sqrt d\,C_{r+1}h^{\alpha-1}t.
\]
Combining these two estimates, with
$C=\max\{2C_r,\sqrt d\,C_{r+1}\}$, gives
\[
 |g(x)-g(y)|\leq Ch^\alpha\min\{1,t/h\}.
\]
When $t\geq h$, the first bound is at most $Ct^\alpha$ because
$h^\alpha\leq t^\alpha$, whereas for $0<t<h$ the second satisfies
$Ch^{\alpha-1}t=Ct^\alpha(t/h)^{1-\alpha}\leq Ct^\alpha$,
since $\alpha\leq1$. Thus $[g]_{\alpha,\R^d}\leq C$, which,
together with the supremum bounds above, proves the single-scale
assertion, including $\alpha=1$.
For $F=\sum_{j\in I}h_j^\beta u_{h_j}$ with $I\subset\mathbb N_0$
finite and $0<\alpha<1$, the triangle inequality and the increment
bound just proved give, for $|\nu|=r$,
\[
 |\partial^\nu F(x)-\partial^\nu F(y)|
 \leq\sum_{j\in I}Ch_j^\alpha\min\{1,t/h_j\}.
\]
Since every summand is nonnegative, we can enlarge $I$ to all
$j\geq0$, obtaining a bound independent of the selected scales.
Splitting this sum according to whether $h_j\geq t$ or $h_j<t$ yields
\begin{equation}\label{eq:ulog-holder-multiscale}
 \sum_j Ch_j^\alpha\min\{1,t/h_j\}
 \leq Ct\sum_{h_j\geq t}h_j^{\alpha-1}
       +C\sum_{h_j<t}h_j^\alpha.
\end{equation}
To bound the two sums in \eqref{eq:ulog-holder-multiscale}, first
suppose $0<t\leq h_0$. Since the full sequence $h_j$ decreases to
zero and $t\leq h_0$, there is a largest index $j_*$ with
$h_{j_*}\geq t$, so $h_{j_*}\geq t>h_{j_*+1}$.
The two geometric sums satisfy
\[
 \sum_{h_j\geq t}h_j^{\alpha-1}
 \leq h_{j_*}^{\alpha-1}\sum_{\ell\geq0}b^{-\ell(1-\alpha)}
 \leq Ct^{\alpha-1},
 \qquad \sum_{h_j<t}h_j^\alpha\leq Ct^\alpha.
\]
Multiplying the first estimate by $t$ and adding the second therefore
bounds the right-hand side of \eqref{eq:ulog-holder-multiscale} by
$C't^\alpha$ for $0<t\leq h_0$.
If instead $t>h_0$, every scale satisfies $h_j<t$, so the supremum
estimate for each increment gives
\[
 |\partial^\nu F(x)-\partial^\nu F(y)|
 \leq C\sum_{j\geq0}h_j^\alpha
 \leq C't^\alpha.
\]
Together, these estimates bound $[\partial^\nu F]_{\alpha,\R^d}$
independently of $I$, for every $|\nu|=r$.

To complete the $\mathcal C^\beta$ norm bound, we also need the
supremum norms of all derivatives through order $r$. Applying the
triangle inequality and the assumed derivative bounds gives
\[
 \|\partial^\eta F\|_\infty
 \leq C_{|\eta|}\sum_{j\in I}h_j^{\beta-|\eta|}
 \leq C_{|\eta|}\sum_{j\geq0}h_j^{\beta-|\eta|}\leq C,
 \qquad |\eta|\leq r.
\]
Since $\beta-|\eta|\geq\alpha>0$, the geometric series is bounded,
and combining these derivative estimates with the H\"older seminorm
bounds proves the assertion for $F$.

If $\beta$ is an integer, then $\alpha=1$, so every factor
$h_j^{\alpha-1}$ in the sum over $h_j\geq t$ equals one, and the
corresponding sum over $I$ is $\#\{j\in I:h_j\geq t\}$.
Dividing the increment estimate by $t$ would therefore leave the
number of these scales, which can be arbitrarily large, so this
argument does not give a Lipschitz bound uniform in $I$.
\end{proof}


\subsection{Probability pairs and sign selection}
\label{app:oscillatory-construction}\label{sec:fixed-sharpness}

\begin{proof}[Proof of Proposition~\ref{prop:general-oscillatory-witnesses}]
\proofstep{Step 1: Orthogonal oscillations.}
To allow frequency vectors with different directions while preserving
the cancellation in each coordinate, we start from a uniform density
on a cube and then smooth it by convolution.
Choose $a>0$ sufficiently small that
$\overline{\Omega}\subset\operatorname{int}\B^d$ for
$\Omega=(-2a,2a)^d$, and choose a nonnegative smooth probability density
$\eta$ supported in $(-a/2,a/2)^d$. We then set
\[
 \rho=(2a)^{-d}\mathbf1_{[-a,a]^d}*\eta,
 \qquad n_0=\pi/a,
 \qquad K=\supp\rho\subset[-3a/2,3a/2]^d\Subset \Omega,
\]
choosing $a<1$ so that all the scales $h_j$ are at most one. By
convolving with $\eta$ we obtain a smooth function, and since both
factors are nonnegative with integral one, $\rho$ is a probability
density.

To verify the required cancellation, fix a nonzero vector
$\mathbf m=(m_1,\ldots,m_d)\in\mathbb Z^d$. Substituting the
convolution formula, applying Fubini and setting $z=x-y$, we obtain
\[
 \begin{aligned}
 \int_{\R^d}\rho(x)\cos(n_0\mathbf m\cdot x)\dd x
 &=(2a)^{-d}\int_{\R^d}\int_{[-a,a]^d}
       \eta(x-y)\cos(n_0\mathbf m\cdot x)\dd y\dd x\\
 &=(2a)^{-d}\int_{[-a,a]^d}\int_{\R^d}
       \eta(z)\cos(n_0\mathbf m\cdot(y+z))\dd z\dd y\\
 &=\int_{\R^d}\eta(z)\left[\frac1{(2a)^d}
       \int_{[-a,a]^d}\cos(n_0\mathbf m\cdot(y+z))\dd y\right]\dd z.
 \end{aligned}
\]
These exchanges are justified by $|\cos|\le1$ and $\int\eta=1$,
which bound the absolute integral by one. To evaluate the integral
over the cube, choose a coordinate $l$ with $m_l\ne0$ and fix $z$
and the other coordinates of $y$. Since $n_0=\pi/a$, the phase is
$\pi m_ly_l/a+\vartheta$, where
$\vartheta=n_0(\sum_{r\ne l}m_ry_r+\mathbf m\cdot z)$ is independent
of $y_l$. Integration in that coordinate gives
\[
 \frac1{2a}\int_{-a}^a\cos\left(\frac{\pi m_ly_l}{a}+\vartheta\right)\dd y_l
 =\frac{\sin(\pi m_l+\vartheta)-\sin(-\pi m_l+\vartheta)}{2\pi m_l}=0,
\]
because the two sine arguments differ by the integer multiple
$2\pi m_l$ of $2\pi$. This holds for every choice of the fixed
variables, so integrating over the remaining coordinates and then
over $z$ proves $\int\rho(x)\cos(n_0\mathbf m\cdot x)\dd x=0$.

We now apply this cancellation to the chosen functions
$u_j(x)=\cos(n_0\mathbf m^{(j)}\cdot x)$. Since
$\mathbf m^{(j)}\in\Gamma_j$ has first coordinate at least
$2^j>0$, it is nonzero, and hence $\int\rho u_j=0$.
To compute the products, we use
$2\cos A\cos B=\cos(A-B)+\cos(A+B)$, which gives
\[
 \begin{aligned}
 \int\rho u_i u_j
 &=\frac12\int\rho(x)
       \cos(n_0(\mathbf m^{(i)}-\mathbf m^{(j)})\cdot x)\dd x\\
 &\quad+\frac12\int\rho(x)
       \cos(n_0(\mathbf m^{(i)}+\mathbf m^{(j)})\cdot x)\dd x.
 \end{aligned}
\]
For $i\ne j$, the vectors $\mathbf m^{(i)}$ and
$\mathbf m^{(j)}$ belong to disjoint sets $\Gamma_i$ and
$\Gamma_j$, so their difference is nonzero, while their sum is also
nonzero because both first coordinates are positive. Both vectors
are in $\mathbb Z^d$, so the cancellation just proved makes both
cosine integrals zero. For $i=j$, the difference is zero and the
first cosine equals one, whereas the sum is
$2\mathbf m^{(j)}\ne0$, so only the first integral contributes.
Using $\int\rho=1$, we therefore obtain
\[
 \begin{aligned}
 \int\rho u_j^2
 &=\tfrac12\int\rho(x)\dd x
   +\tfrac12\int\rho(x)\cos(2n_0\mathbf m^{(j)}\cdot x)\dd x\\
 &=\tfrac12\cdot1+\tfrac12\cdot0=\tfrac12.
 \end{aligned}
\]
Combining this with the case $i\ne j$, we conclude that
\[
 \int\rho u_i u_j
 =\begin{cases}
 0,&i\ne j,\\
 \tfrac12,&i=j,
 \end{cases}
 =\tfrac12\mathbf1_{i=j}.
\]

\proofstep{Step 2: Probability pairs.}
For the given finite set $I$ and any choice of signs, put
\[
 S_\sigma=\sum_{j\in I}\theta_j\sigma_ju_j,\qquad
 p_\sigma=\rho(1+S_\sigma),\qquad
 q_\sigma=\rho(1-S_\sigma).
\]
Since $|u_j|\le1$ and $\sum_{j\in I}\theta_j\le1$, we have
$|S_\sigma(x)|\le\sum_{j\in I}\theta_j\le1$ at every point, and hence
\[
 0\le\rho(1-|S_\sigma|)\le p_\sigma,q_\sigma
 \le\rho(1+|S_\sigma|)\le2\rho.
\]
Using the zero-mean identity from Step~1, we also obtain
\[
 \int\rho S_\sigma=\sum_{j\in I}\theta_j\sigma_j\int\rho u_j=0,
 \qquad
 \begin{aligned}
  \int p_\sigma&=\int\rho+\int\rho S_\sigma=1,\\
  \int q_\sigma&=\int\rho-\int\rho S_\sigma=1.
 \end{aligned}
\]
Since $\rho$ and the $u_j$ are smooth and $\rho$ is supported in $K$,
both densities are smooth and supported there. Thus
$\mathsf{P}_\sigma=p_\sigma\dd x$ and $\mathsf{Q}_\sigma=q_\sigma\dd x$ belong to
$\mathcal P(K,B)$ with $B=2\|\rho\|_\infty$ for every sign pattern.
To control the variation of their
difference $\lambda_\sigma=2\rho S_\sigma\dd x$, we test it
against one of its own oscillations $\sigma_i u_i$. For each $i\in I$,
orthogonality eliminates all terms with $j\ne i$, while
$\int\rho u_i^2=1/2$ and $\sigma_i^2=1$ give
\begin{equation}\label{osc:coefficient-pairing}
 \int\sigma_i u_i\dd\lambda_\sigma
 =2\sigma_i\sum_{j\in I}\theta_j\sigma_j\int\rho u_i u_j
 =2\sigma_i \theta_i\sigma_i\,\frac12=\theta_i.
\end{equation}
Since $|\sigma_i u_i|\le1$, the total-variation bound
\eqref{eq:tv} gives $\theta_i\le\|\lambda_\sigma\|_{\TV}$.
Taking the largest amplitude therefore yields
\begin{equation}\label{osc:variation}
 \|\lambda_\sigma\|_{\TV}\ge\max_{i\in I}\theta_i>0.
\end{equation}

\proofstep{Step 3: Smooth tests.}
We want to rescale the oscillations $\sigma_j u_j$ so that they become
admissible test functions for $D_\beta$.
By the frequency bounds in the remark at the end of
Section~\ref{sec:general-witnesses},
$2^j\le|\mathbf m^{(j)}|\le\sqrt{d+3}\,2^j$ for every
$\mathbf m^{(j)}\in\Gamma_j$. Differentiating the signed cosine
therefore gives, for $|\nu|=r$,
\[
 \begin{aligned}
 \|\partial^\nu(\sigma_ju_j)\|_\infty
 &=n_0^r\left(\prod_{l=1}^d|m_l^{(j)}|^{\nu_l}\right)
   \left\|\cos\left(n_0\mathbf m^{(j)}\cdot x+\frac{r\pi}{2}\right)\right\|_\infty\\
 &\le n_0^r\prod_{l=1}^d|m_l^{(j)}|^{\nu_l}
 \le(n_0|\mathbf m^{(j)}|)^r\le(d+3)^{r/2}h_j^{-r}.
 \end{aligned}
\]
We can therefore apply Lemma~\ref{lem:holder-synthesis} to the
signed functions, with constants independent of the signs and the
frequency choices. For each $\beta>0$, we choose $b_\beta>0$
depending only on $d$ and $\beta$ so that
$\|b_\beta\sigma_jh_j^\beta u_j\|_{\mathcal C^\beta}\le1$
for every $j$, and then use \eqref{osc:coefficient-pairing} to obtain
\[
 D_\beta(\lambda_\sigma)
 \ge b_\beta h_j^\beta\int\sigma_j u_j\dd\lambda_\sigma
 =b_\beta \theta_jh_j^\beta.
\]
Taking the maximum over $j$ proves the integer assertion, while
for noninteger $\beta$ we can apply the multiscale part of the same
lemma to the geometric scales $h_j=n_0^{-1}2^{-j}$ and obtain
\[
 \left\|\sum_{j\in I}\sigma_jh_j^\beta u_j\right\|_{\mathcal C^\beta}
 \le C_{d,\beta},
\]
where the constant is also independent of the finite set $I$.
After decreasing the
fixed $b_\beta$ if necessary so that $b_\beta C_{d,\beta}\le1$, we
can therefore use the admissible test
\[
 f_\sigma=b_\beta\sum_{j\in I}\sigma_jh_j^\beta u_j.
\]
By linearity, applying \eqref{osc:coefficient-pairing} to each
term now adds the separate contributions:
\[
 D_\beta(\lambda_\sigma)
 \ge\int f_\sigma\dd\lambda_\sigma
 =b_\beta\sum_jh_j^\beta\int\sigma_j u_j\dd\lambda_\sigma
 =b_\beta\sum_j\theta_jh_j^\beta.
\]
Because this calculation holds for every sign pattern, the signs
remain available for controlling the feature discrepancy.

\proofstep{Step 4: Sign selection.}
Write $z_j=\int\rho u_j\Phi$, so that $\|z_j\|_H=e_j(\Phi)$ and
$\int\Phi\dd\lambda_\sigma=2\sum_{j\in I}\theta_j\sigma_jz_j$.
All these integrals exist because $\Phi$ is continuous on the compact
support of $\rho$. To compute the average over all $2^{\#I}$ sign
patterns, fix $i,j\in I$ and pair each $\sigma\in\{-1,1\}^I$
with the pattern $\sigma^-$ that agrees with it except for
$\sigma_i^-=-\sigma_i$. This partitions the finite set of patterns
into $2^{\#I-1}$ disjoint pairs: if $i\ne j$, then
$\sigma_j^-=\sigma_j$, so the two products cancel, whereas if
$i=j$, both products equal one. Thus
\[
 \sigma_i\sigma_j+\sigma_i^-\sigma_j^-=2\mathbf1_{i=j},
 \qquad
 2^{-\#I}\sum_{\sigma\in\{-1,1\}^I}\sigma_i\sigma_j
 =2^{-\#I}2^{\#I-1}\,2\mathbf1_{i=j}=\mathbf1_{i=j}.
\]
We can consequently expand the squared Hilbert norm, interchange
the finite sums and use this identity to eliminate the mixed terms:
\begin{equation}\label{osc:sign-average}
 \begin{aligned}
 2^{-\#I}\sum_\sigma\varepsilon_\Phi(\lambda_\sigma)^2
 &=4\,2^{-\#I}\sum_\sigma
       \left\|\sum_{j\in I}\theta_j\sigma_jz_j\right\|_H^2\\
 &=4\,2^{-\#I}\sum_\sigma\sum_{i,j\in I}
           \theta_i\theta_j\sigma_i\sigma_j\langle z_i,z_j\rangle_H\\
 &=4\sum_{i,j\in I}\theta_i\theta_j
       \left(2^{-\#I}\sum_\sigma\sigma_i\sigma_j\right)
                    \langle z_i,z_j\rangle_H\\
 &=4\sum_{j\in I}\theta_j^2\|z_j\|_H^2
 =4\sum_{j\in I}\theta_j^2e_j(\Phi)^2.
 \end{aligned}
\end{equation}
Since at least one member of a finite collection is no larger than its
arithmetic mean, we can choose a sign pattern whose squared discrepancy
is bounded by the last expression. Taking its square root gives
\[
 \varepsilon_\Phi(\lambda_\sigma)
 \le2\left(\sum_{j\in I}\theta_j^2e_j(\Phi)^2\right)^{1/2}.
\]
Since neither the average nor the choice of signs involves $\beta$,
this pattern is independent of the test index and retains all the
probability, test and variation bounds established for every sign
pattern in Steps~2 and~3.
\end{proof}

\section{Inverse moduli, cutoff grids and optimized witnesses}
\label{app:inverse-moduli-grids}
In~\ref{app:worst-case-moduli} we establish the scaling properties of
$R_{\Phi,\beta}$ and justify replacing $\psi$ by its reduced modulus in an inverse bound.
In~\ref{app:cutoff-modulus} we complete the proof of Lemma~\ref{lem:cutoff-discretization}
and derive the integral comparisons used in Theorem~\ref{thm:universal:integral-obstruction}(ii).
In~\ref{osc:app-choices} we prove Corollary~\ref{cor:oscillatory:choices} on optimized oscillatory witnesses.

\subsection{The worst-case modulus and reduction of inverse bounds}
\label{app:worst-case-moduli}

\begin{lemma}[Properties of the worst-case modulus]
\label{lem:universal:modulus-properties}
Fix $\beta>0$ and a continuous map $\Phi:\B^d\to H$, and let
$R=R_{\Phi,\beta}$ be defined by \eqref{eq:universal:worst-case-modulus}, taking the supremum either over
all probabilities on $\B^d$ or over the class $\mathcal P(K,B)$
of Proposition~\ref{prop:general-oscillatory-witnesses}. Then:
\begin{enumerate}[label=(\roman*),font=\normalfont,leftmargin=*,itemsep=4pt]
\item\label{item:universal:R-basic}
The function $R$ is nondecreasing on $[0,\infty)$ and bounded
by $0\le R(t)\le2$. Moreover,
\begin{equation}\label{eq:universal:modulus-linear-lower}
 R(t)\ge R(1)\min\{1,t\}>0,\qquad t>0.
\end{equation}
\item\label{item:universal:R-rescaling}
For every $\gamma\ge1$ and $t\ge0$,
\begin{equation}\label{eq:universal:modulus-rescaling}
 R(\gamma t)\le\gamma R(t).
\end{equation}
\end{enumerate}
\end{lemma}

\begin{proof}
For $\gamma\ge1$ and $\lambda=\mathsf{P}-\mathsf{Q}$ with $\mathsf{P},\mathsf{Q}$ in the chosen class,
\[
 \frac{\lambda}{\gamma}
 =\left[\frac{\mathsf{P}}{\gamma}+\left(1-\frac1\gamma\right)\mathsf{Q}\right]-\mathsf{Q}
\]
is still a difference of probabilities in that class, since both
classes are convex. Thus, whenever $\varepsilon_\Phi(\lambda)\le\gamma t$,
homogeneity gives
\[
 \varepsilon_\Phi(\lambda/\gamma)
 =\frac{\varepsilon_\Phi(\lambda)}{\gamma}\le t,
 \qquad
 D_\beta(\lambda)=\gamma D_\beta(\lambda/\gamma)\le\gamma R(t).
\]
Taking the supremum over these differences proves
\eqref{eq:universal:modulus-rescaling}.

For part~\ref{item:universal:R-basic}, monotonicity follows from the
definition of $R$, while \eqref{eq:tv} and
$\|\mathsf{P}-\mathsf{Q}\|_{\TV}\le2$ give $0\le R(t)\le2$.
To prove positivity, apply
Proposition~\ref{prop:general-oscillatory-witnesses} to one
oscillation with amplitude $1/4$. The resulting pair satisfies
$D_\beta(\mathsf{P}-\mathsf{Q})>0$, and we choose
$t'\ge\max\{1,\varepsilon_\Phi(\mathsf{P}-\mathsf{Q})\}$.
By \eqref{eq:universal:modulus-rescaling},
\[
 0<D_\beta(\mathsf{P}-\mathsf{Q})\le R(t')\le t' R(1),
\]
so $R(1)>0$.
For $0<t\le1$, \eqref{eq:universal:modulus-rescaling} with
$\gamma=1/t$ gives $R(1)\le R(t)/t$, while for $t\ge1$
monotonicity gives $R(t)\ge R(1)$, so the two estimates prove
\eqref{eq:universal:modulus-linear-lower}.

\end{proof}

\begin{lemma}[Reduction of an inverse bound]
\label{lem:inverse-modulus-reduction}
Fix $\beta>0$ and $0<t_0<1$. Let $\psi:[0,t_0]\to[0,\infty)$
be nondecreasing and positive on $(0,t_0]$, with
$\psi(0)=\lim_{t\downarrow0}\psi(t)=0$.
Set $\widehat\psi(0)=0$ and
\[
 \widehat\psi(t)=t\inf_{0<r\le t}\frac{\psi(r)}r,
 \qquad 0<t\le t_0.
\]
Then $\widehat\psi$ is nondecreasing, $\widehat\psi(t)/t$ is
nonincreasing on $(0,t_0]$, and $\widehat\psi$ tends to zero at zero.
It is either positive on $(0,t_0]$ or identically zero.
Moreover, $\widehat\psi\le\psi$, with equality if $\psi(t)/t$
is nonincreasing. For each fixed Lipschitz map $\Phi:\B^d\to H$
and constant $C>0$, the inverse bound
$D_\beta(\mathsf P-\mathsf Q)\le C\psi(\varepsilon_\Phi(\mathsf P-\mathsf Q))$
for all probability pairs with discrepancy at most $t_0$ holds
if and only if it holds with $\widehat\psi$ and the same $C$.
\end{lemma}

\begin{proof}
For $0<t\le t_0$, the choice $r=t$ is included in the infimum,
so
\[
 0\le\widehat\psi(t)
 \le t\frac{\psi(t)}t=\psi(t).
\]
To compare two arguments, fix $0<u<v\le t_0$. Every $r$ in
$(0,u]$ also belongs to $(0,v]$, so the infimum over $(0,v]$
is no larger than the infimum over $(0,u]$. Consequently,
\[
 \frac{\widehat\psi(v)}v
 =\inf_{0<r\le v}\frac{\psi(r)}r
 \le\inf_{0<r\le u}\frac{\psi(r)}r
 =\frac{\widehat\psi(u)}u,
\]
which proves that $\widehat\psi(t)/t$ is nonincreasing.

To prove monotonicity of $\widehat\psi$ itself, we first write
its infimum over a fixed interval. Substituting $r=\theta t$,
with $0<\theta\le1$, gives
\[
 \widehat\psi(t)
 =\inf_{0<\theta\le1}t\frac{\psi(\theta t)}{\theta t}
 =\inf_{0<\theta\le1}\frac{\psi(\theta t)}\theta.
\]
For the fixed $0<u<v$ above, monotonicity of $\psi$ implies
$\psi(\theta u)/\theta\le\psi(\theta v)/\theta$ for every
$0<\theta\le1$. Taking infima over this same interval therefore
proves $\widehat\psi(u)\le\widehat\psi(v)$.

Together, the two monotonicity properties show that if
$\widehat\psi(t_\ast)=0$ at some $t_\ast\in(0,t_0]$, then
$\widehat\psi(t)\le\widehat\psi(t_\ast)=0$ for $t\le t_\ast$,
while $\widehat\psi(t)\le(t/t_\ast)\widehat\psi(t_\ast)=0$
for $t\ge t_\ast$. Thus $\widehat\psi$ either vanishes identically
or is positive throughout $(0,t_0]$. Also,
$0\le\widehat\psi(t)\le\psi(t)$ and the assumed limit of $\psi$
give $\lim_{t\downarrow0}\widehat\psi(t)=0$.
When $\psi(t)/t$ is already nonincreasing, we have
$\psi(r)/r\ge\psi(t)/t$ for every $0<r\le t$, with equality
at $r=t$. Hence $\inf_{0<r\le t}\psi(r)/r=\psi(t)/t$,
so $\widehat\psi=\psi$.

We now show that the inverse bound with $\psi$ holds if and
only if it holds with $\widehat\psi$, for the same map $\Phi$
and the same constant $C$. Suppose first that $\Phi$ satisfies
the asserted inverse bound with $\psi$. Taking the supremum
over pairs with discrepancy at most $t$, and using monotonicity
of $\psi$, gives $R_{\Phi,\beta}(t)\le C\psi(t)$ for
$0\le t\le t_0$. For $0<u\le t\le t_0$, the rescaling
inequality in Lemma~\ref{lem:universal:modulus-properties} then gives
\[
 R_{\Phi,\beta}(t)
 \le\frac tu R_{\Phi,\beta}(u)
 \le Ct\frac{\psi(u)}u.
\]
Taking the infimum over $0<u\le t$ proves
$R_{\Phi,\beta}(t)\le C\widehat\psi(t)$. At $t=0$ the same bound
follows from $\psi(0)=\widehat\psi(0)=0$. Therefore, for every
probability pair with $\varepsilon=\varepsilon_\Phi(\mathsf{P}-\mathsf{Q})\le t_0$,
\[
 D_\beta(\mathsf{P}-\mathsf{Q})
 \le R_{\Phi,\beta}(\varepsilon)
 \le C\widehat\psi(\varepsilon),
\]
which is the inverse bound with $\widehat\psi$.
Conversely, an inverse bound with $\widehat\psi$ implies the one
with $\psi$ because $\widehat\psi\le\psi$.
\end{proof}

\subsection{Cutoff grids, integral comparisons and recovery of a modulus}
\label{app:cutoff-modulus}
Parts~\ref{item:cutoff:grid}--\ref{item:cutoff:comparison} of the following lemma complete
the grid estimates of Lemma~\ref{lem:cutoff-discretization}\ref{item:discrete:forward},
and part~\ref{item:grid:target-cost} gives the recovery formula of
Lemma~\ref{lem:cutoff-discretization}\ref{item:discrete:recovery}.
Part~\ref{item:cutoff:local-balance} gives the local balance used in Appendix~\ref{app:profile-cutoff-evaluation}.
In parts~\ref{item:grid:general-cost} and~\ref{item:grid:target-cost} we express the integral criteria
as summability conditions, first for a given cutoff cost and then for a given modulus.

\begin{lemma}[The cutoff grid, integral comparisons and recovery of a modulus]
\label{lem:profile:cutoff-modulus}\label{lem:cutoff-integrals}\label{lem:universal:modulus-grid}
Let $\beta>0$, let $Q$ be a positive nondecreasing sequence of finite
numbers, and define $\Psi_Q$ and $\tau_J$ by
\eqref{eq:abstract-cutoff-modulus} and \eqref{eq:cutoff-thresholds}.
\begin{enumerate}[label=(\roman*),font=\normalfont,leftmargin=*,itemsep=4pt]
\item\label{item:cutoff:grid}
The thresholds satisfy
$\tau_{J+1}\le2^{-\beta}\tau_J$ and decrease strictly to zero.
For $\tau_{J+1}<t\le\tau_J$,
\begin{equation}\label{eq:cutoff-crossing}
 2^{-\beta(J+1)}\le\Psi_Q(t)
 \le\min\{1,2\,2^{-\beta J}\},
\end{equation}
while at each threshold we have the sharper lower bound
\begin{equation}\label{eq:cutoff-at-threshold}
 2^{-\beta J}\le\Psi_Q(\tau_J)
 \le\min\{1,2\,2^{-\beta J}\}.
\end{equation}
For $t\ge\tau_0$, we have $\Psi_Q(t)=1$.

\item\label{item:cutoff:regularity}
The function $\Psi_Q$ is nondecreasing and concave, vanishes
continuously at zero, and is positive for $t>0$, so
$\Psi_Q(t)/t$ is nonincreasing on $(0,\infty)$. For $M>0$ and
$E\ge0$, the expression $M\Psi_Q(E/M)$ is nondecreasing in both
variables, and for every $C>0$ and $t\ge0$,
\begin{equation}\label{eq:cutoff-rescaling}
 \min\{1,C\}\Psi_Q(t)
 \le\Psi_Q(Ct)
 \le\max\{1,C\}\Psi_Q(t).
\end{equation}

\item\label{item:cutoff:comparison}
If $\widetilde Q$ is another positive nondecreasing sequence of finite
numbers and $Q_J\le C\widetilde Q_J$ for every $J\ge0$, then
\begin{equation}\label{eq:cutoff-cost-comparison}
 \Psi_Q(t)\le\max\{1,\sqrt C\}\Psi_{\widetilde Q}(t),
 \qquad t\ge0.
\end{equation}
In particular, comparable costs give comparable moduli.

\item\label{item:cutoff:local-balance}
If $Q_{J+1}\le C Q_J$ for all $J\ge0$, with one constant $C\ge1$,
then for $\tau_{J+1}<t\le\tau_J$,
\begin{equation}\label{eq:cutoff-local-balance}
 t\asymp\tau_J,\qquad
 \Psi_Q(t)\asymp2^{-\beta J}\asymp t\sqrt{Q_J},
\end{equation}
with constants depending only on $\beta$ and $C$.

\item\label{item:grid:general-cost}
For $s>0$, put $p=2s/\beta$ and $v_j=\tau_j^2 2^{2sj}=2^{2(s-\beta)j}/Q_j$. On each threshold interval $(\tau_{j+1},\tau_j]$, the ordinary and logarithmically weighted integrals satisfy
\[
\begin{aligned}
 c\,v_j &\le \int_{\tau_{j+1}}^{\tau_j}\frac{t}{\Psi_Q(t)^p}\,dt \le C\,v_j,\\
 c\,v_j\ell(1/\tau_j) &\le \int_{\tau_{j+1}}^{\tau_j}\frac{t\ell(1/t)}{\Psi_Q(t)^p}\,dt \le C\,v_j\ell(1/\tau_j),
\end{aligned}
\]
where $0<c\le C<\infty$ depend only on $s$ and $\beta$. Summing over $0\le j<N$ gives the corresponding bounds on $(\tau_N,\tau_0]$ with the same constants. Since $\tau_N\downarrow0$, letting $N\to\infty$ gives
\begin{equation}\label{eq:cutoff-integral-series}
 \int_0^{\tau_0}\frac{t}{\Psi_Q(t)^p}\,dt
 \asymp\sum_{j\ge0}v_j
\end{equation}
and
\begin{equation}\label{eq:cutoff-log-integral-series}
 \int_0^{\tau_0}\frac{t\ell(1/t)}{\Psi_Q(t)^p}\,dt
 \asymp\sum_{j\ge0}v_j\ell(1/\tau_j).
\end{equation}
Thus each integral is finite if and only if the corresponding series converges. For the logarithmically weighted integral in \eqref{eq:cutoff-log-integral-series}, this is also equivalent to the simpler condition $\sum_{j\ge0}(j+1)v_j<\infty$.

\item\label{item:grid:target-cost}
With $s$ and $p$ as in part~\ref{item:grid:general-cost}, let $t_0\in(0,1)$.
Suppose that $\psi:[0,t_0]\to[0,\infty)$ is nondecreasing,
positive on $(0,t_0]$, with
$\psi(0)=\lim_{t\downarrow0}\psi(t)=0$, and that
$t\mapsto\psi(t)/t$ is nonincreasing. To construct the cost $Q=Q_\psi$, first define the level points of $\psi$ by
\begin{equation}\label{eq:universal:modulus-grid}
 \begin{gathered}
 r_0=\psi(t_0),\qquad r_j=r_0 2^{-\beta j},\\
 \tau_j=\max\{t\in[0,t_0]:\psi(t)\le r_j\},\qquad j\ge0.
 \end{gathered}
\end{equation}
These thresholds are positive and decrease from $\tau_0=t_0$ to zero, with
\[
 \psi(\tau_j)=r_j,\qquad
 \{t\in(0,t_0]:\psi(t)\le r_j\}=(0,\tau_j],\qquad
 \tau_j\le t_0 2^{-\beta j}.
\]
The target cost
\begin{equation}\label{eq:universal:target-cost}
 Q_\psi(j):=\left(\frac{2^{-\beta j}}{\tau_j}\right)^2
 =\frac1{r_0^2}\left(\frac{\psi(\tau_j)}{\tau_j}\right)^2
\end{equation}
is positive and nondecreasing. For every $0\le t\le t_0$, we have
\begin{equation}\label{eq:universal:target-cutoff}
 2^{-\beta}\frac{\psi(t)}{r_0}
 \le\min\left\{1,\inf_{J\ge0}
       \left(2^{-\beta J}+t\sqrt{Q_\psi(J)}\right)\right\}
 \le2^{\beta+1}\frac{\psi(t)}{r_0}.
\end{equation}
Put $v_j=\tau_j^2 2^{2sj}=2^{2(s-\beta)j}/Q_\psi(j)$ for $j\ge0$.
Then
\begin{equation}\label{eq:universal:ordinary-level-summability}
 \int_0^{t_0}\frac{t}{\psi(t)^p}\,dt
 \asymp\frac1{r_0^p}\sum_{j\ge0}v_j,
\end{equation}
and
\begin{equation}\label{eq:universal:critical-level-summability}
 \int_0^{t_0}\frac{t\ell(1/t)}{\psi(t)^p}\,dt
 \asymp\frac1{r_0^p}\sum_{j\ge0}v_j\ell(1/\tau_j).
\end{equation}
The latter integral is finite if and only if
$\sum_{j\ge0}(j+1)v_j<\infty$. The constants in the integral
comparisons depend only on $s$ and $\beta$.
\end{enumerate}
\end{lemma}

\begin{proof}[\normalfont\bfseries Proof of~\ref{item:cutoff:grid}]
Section~\ref{sec:abstract-cutoff} establishes the geometric decrease of the thresholds and \eqref{eq:cutoff-crossing} on each threshold interval.
At $t=\tau_J$, we obtain the sharper lower bound in
\eqref{eq:cutoff-at-threshold} by using the intercept for $k\le J$ and
the linear term for $k\ge J$: the former is at least $2^{-\beta J}$,
while the latter satisfies
\[
 \tau_J\sqrt{Q_k}\ge\tau_J\sqrt{Q_J}=2^{-\beta J}.
\]
Combining these bounds with $L_J(\tau_J)=2\,2^{-\beta J}$ and taking
the minimum with one gives \eqref{eq:cutoff-at-threshold}, since
$2^{-\beta J}\le1$. For $t\ge\tau_0$, we instead have
$t\sqrt{Q_k}\ge\tau_0\sqrt{Q_0}=1$ for every $k$, so the cap in
\eqref{eq:abstract-cutoff-modulus} gives $\Psi_Q(t)=1$.

\proofstep{Proof of~\ref{item:cutoff:regularity}.}
Since each line $L_J$ and the constant function one are nondecreasing,
their pointwise infimum is nondecreasing. To verify concavity, fix
$t,u\ge0$ and $0\le\theta\le1$ and write, for each line,
\[
 L_J(\theta t+(1-\theta)u)
 =\theta L_J(t)+(1-\theta)L_J(u)
 \ge\theta\Psi_Q(t)+(1-\theta)\Psi_Q(u).
\]
The same lower bound holds for the constant function one. Since the right-hand side is independent of $J$,
taking the infimum over all $L_J$ and the constant function one gives
$\Psi_Q(\theta t+(1-\theta)u)\ge\theta\Psi_Q(t)+(1-\theta)\Psi_Q(u)$, as required. At zero, the definition gives
$\Psi_Q(0)=\inf_J2^{-\beta J}=0$, and part~\ref{item:cutoff:grid}
gives positivity for $t>0$. As $t\downarrow0$, the selected index
$J(t)$ tends to infinity, so \eqref{eq:cutoff-crossing} gives
continuity at zero.
For $0<u<t$, concavity now gives
$\Psi_Q(u)\ge(u/t)\Psi_Q(t)$, proving that $\Psi_Q(t)/t$ is
nonincreasing.

To check the monotonicity needed when changing total variation or
energy, rewrite the scaled expression as
\[
 M\Psi_Q(E/M)
 =\min\left\{M,\inf_J
      \left(M2^{-\beta J}+E\sqrt{Q_J}\right)\right\}.
\]
Every quantity on the right is nondecreasing in each of $M$ and $E$,
so the same is true of their infimum. For $0<C\le1$, concavity at
zero and monotonicity give
$C\Psi_Q(t)\le\Psi_Q(Ct)\le\Psi_Q(t)$. Applying these inequalities
with factor $1/C$ when $C\ge1$ proves \eqref{eq:cutoff-rescaling}.

\proofstep{Proof of~\ref{item:cutoff:comparison}.}
If $Q_J\le C\widetilde Q_J$ for every $J$, comparison of each line
before taking the infimum gives
$\Psi_Q(t)\le\Psi_{\widetilde Q}(\sqrt C\,t)$, and
\eqref{eq:cutoff-rescaling} then proves
\eqref{eq:cutoff-cost-comparison}.

\proofstep{Proof of~\ref{item:cutoff:local-balance}.}
Under the additional assumption $Q_{J+1}\le C Q_J$, the interval
that selects $J$ satisfies
\[
 \tau_J\ge t>\tau_{J+1}
 =2^{-\beta}\sqrt{\frac{Q_J}{Q_{J+1}}}\,\tau_J
 \ge2^{-\beta}C^{-1/2}\tau_J.
\]
Thus $t\asymp\tau_J$ with constants depending only on $\beta$ and
$C$, and combining this with \eqref{eq:cutoff-crossing} and
$\tau_J\sqrt{Q_J}=2^{-\beta J}$ proves
\eqref{eq:cutoff-local-balance}.
\proofstep{Proof of~\ref{item:grid:general-cost} and~\ref{item:grid:target-cost}.}
We prove the two parts together, beginning with the construction in~\ref{item:grid:target-cost}.
We show that the level grid of $\psi$ is exactly the cutoff grid of $Q_\psi$ and that
$\psi/r_0$ is comparable to $\Psi_{Q_\psi}$, as asserted in \eqref{eq:universal:target-cutoff}.
Once these facts are established, the integral estimates in~\ref{item:grid:target-cost}
reduce to those in~\ref{item:grid:general-cost} with $Q=Q_\psi$, with the factor
$r_0^{-p}$ accounting for the normalization of $\psi$.
We therefore carry out the calculation for an arbitrary cutoff cost $Q$, first estimating
$\Psi_Q^{-p}$ on each cutoff interval and then computing the ordinary and logarithmically
weighted masses of that interval. Summing the resulting estimates gives both pairs of
integral comparisons, after which we prove the convergence criterion common to the
two weighted integrals.

\emph{The grid and target cost in~\ref{item:grid:target-cost}.}
For $0<u<v\le t_0$, the two monotonicity assumptions give
$1\le\psi(v)/\psi(u)\le v/u$, so $\psi$ is continuous on $(0,t_0]$ and,
by its assumed limit at zero, on $[0,t_0]$. Since $\psi(0)=0<r_j\le\psi(t_0)$,
each level $r_j$ is attained. By monotonicity, the rightmost point at which
$\psi=r_j$ is precisely $\tau_j$ in \eqref{eq:universal:modulus-grid}, and the
corresponding sublevel set in $[0,t_0]$ is $[0,\tau_j]$.

As the levels $r_j$ strictly decrease, so do their right endpoints $\tau_j$.
Since $\psi(t)/t$ is nonincreasing, we obtain
\[
 \frac{\tau_{j+1}}{\tau_j}
 \le\frac{\psi(\tau_{j+1})}{\psi(\tau_j)}
 =\frac{r_{j+1}}{r_j}=2^{-\beta},
\]
and hence $\tau_j\le t_0 2^{-\beta j}\to0$. By \eqref{eq:universal:target-cost},
$Q_\psi(j)$ is the square of the positive, nondecreasing sequence
$\psi(\tau_j)/(r_0\tau_j)$. Since $2^{-\beta j}/\sqrt{Q_\psi(j)}=\tau_j$, the threshold grid of $Q_\psi$
in \eqref{eq:cutoff-thresholds} coincides with the level grid of $\psi$.

\emph{Recovering $\psi/r_0$ from $Q_\psi$.}
For $0<t\le t_0$, choose $J$ so that $\tau_{J+1}<t\le \tau_J$.
By the definition of these endpoints, $r_{J+1}<\psi(t)\le r_J$, so
\[
 2^{-\beta(J+1)}<\frac{\psi(t)}{r_0}\le 2^{-\beta J}.
\]
On the same interval, \eqref{eq:cutoff-crossing} gives
\[
 2^{-\beta(J+1)}\le\Psi_{Q_\psi}(t)\le 2\,2^{-\beta J}.
\]
Comparing the two bounds proves \eqref{eq:universal:target-cutoff}
for $0<t\le t_0$, and at $t=0$ both functions vanish.

\emph{Integral estimates on the cutoff grid.}
We now return to an arbitrary cutoff cost $Q$. Writing $d\mu(t)=t\,dt$, we seek to estimate
\[
 \int_{(0,\tau_0]}\Psi_Q(t)^{-p}\,d\mu(t)
 \qquad\text{and}\qquad
 \int_{(0,\tau_0]}\Psi_Q(t)^{-p}\ell(1/t)\,d\mu(t).
\]
We split the domain into the threshold intervals $I_j=(\tau_{j+1},\tau_j]$.
By \eqref{eq:cutoff-crossing}, $\Psi_Q(t)\asymp 2^{-\beta j}$ throughout $I_j$,
so the factor common to both integrands satisfies
\[
 \Psi_Q(t)^{-p}\asymp 2^{2sj},\qquad t\in I_j,
\]
since $p=2s/\beta$. To evaluate the contribution of $I_j$, it therefore remains
to compute its ordinary mass $\mu(I_j)$ and its logarithmically weighted mass
$\int_{I_j}\ell(1/t)\,d\mu(t)$.

\emph{Ordinary integral.}
Since $\tau_{j+1}\le 2^{-\beta}\tau_j$, squaring gives
\[
 \tau_j^2-\tau_{j+1}^2
 \ge \tau_j^2-2^{-2\beta}\tau_j^2
 =(1-2^{-2\beta})\tau_j^2.
\]
Consequently,
\[
 \frac{1-2^{-2\beta}}{2}\tau_j^2
 \le\mu(I_j)=\frac{\tau_j^2-\tau_{j+1}^2}{2}
 \le\frac{\tau_j^2}{2}.
\]
Multiplying by $2^{2sj}$, we see that $I_j$ contributes a quantity comparable
to $v_j=2^{2sj}\tau_j^2$ to the ordinary integral.

\hypertarget{proof:cutoff-log-integral}{\emph{Logarithmic integral.}}
For a lower bound on the weighted mass of $I_j$, we use
$\ell(1/t)\ge\ell(1/\tau_j)$ throughout $I_j$, together with the lower
bound for $\mu(I_j)$ just proved. For the upper bound, we enlarge the
interval to $(0,\tau_j]$. Indeed, for every $r>0$, integration by parts gives
\[
 \int_0^r t\ell(1/t)\,dt
 =\frac{r^2}{2}\ell(1/r)+\frac12\int_0^r\frac{t}{1+et}\,dt,
\]
since $\frac{d}{dt}\ell(1/t)=-1/[t(1+et)]$ and $t^2\ell(1/t)\to0$ at zero.
The last term lies between zero and $r^2/4$, so $\ell(1/r)\ge1$ gives
\begin{equation}\label{eq:universal:log-primitive}
 \frac12r^2\ell(1/r)
 \le\int_0^r t\ell(1/t)\,dt
 \le\frac34r^2\ell(1/r).
\end{equation}
Taking $r=\tau_j$ and combining the upper and lower bounds, we obtain
\[
 \frac{1-2^{-2\beta}}{2}\tau_j^2\ell(1/\tau_j)
 \le\int_{I_j}\ell(1/t)\,d\mu(t)
 \le\frac34\tau_j^2\ell(1/\tau_j).
\]
Thus $I_j$ contributes a quantity comparable to $v_j\ell(1/\tau_j)$ to the
logarithmically weighted integral.

\emph{The comparisons in~\ref{item:grid:general-cost} and~\ref{item:grid:target-cost}.}
For the cost in part~\ref{item:grid:general-cost}, the two interval estimates give,
with constants depending only on $s$ and $\beta$,
\[
 \int_{I_j}\frac{t}{\Psi_Q(t)^p}\,dt\asymp v_j,
 \qquad
 \int_{I_j}\frac{t\ell(1/t)}{\Psi_Q(t)^p}\,dt\asymp v_j\ell(1/\tau_j).
\]
Summing over $0\le j<N$ gives the corresponding bounds on $(\tau_N,\tau_0]$ with
the same constants. Since $\tau_N\downarrow0$, monotone convergence gives
\eqref{eq:cutoff-integral-series} and \eqref{eq:cutoff-log-integral-series}.

For part~\ref{item:grid:target-cost}, take $Q=Q_\psi$, so that $\tau_0=t_0$.
By \eqref{eq:universal:target-cutoff}, replacing $\Psi_{Q_\psi}^{-p}$ by $\psi^{-p}$
multiplies both interval estimates by $r_0^{-p}$ up to constants depending only on
$s$ and $\beta$. Hence
\[
 \int_{\tau_{j+1}}^{\tau_j}\frac{t}{\psi(t)^p}\,dt\asymp r_0^{-p}v_j,
 \qquad
 \int_{\tau_{j+1}}^{\tau_j}\frac{t\ell(1/t)}{\psi(t)^p}\,dt
 \asymp r_0^{-p}v_j\ell(1/\tau_j).
\]
Summing over $j$ gives \eqref{eq:universal:ordinary-level-summability}
and \eqref{eq:universal:critical-level-summability}.

\emph{Finiteness of the logarithmically weighted integrals.}
It remains to show why the factor $\ell(1/\tau_j)$ in the series can be replaced
by $j+1$ when testing for convergence. We prove this for an arbitrary cutoff cost,
so the conclusion also applies to $Q_\psi$.

Since $\tau_j\le\tau_0 2^{-\beta j}$, we have
$\ell(1/\tau_j)\ge\beta j\log 2-\log\tau_0$.
For sufficiently large $j$, the right-hand side is at least $\tfrac12\beta j\log 2$.
Using $\ell(1/\tau_j)\ge1$ for the remaining indices, we obtain
$\ell(1/\tau_j)\ge c_{\beta,\tau_0}(j+1)$ for every $j$.
Thus convergence of $\sum_jv_j\ell(1/\tau_j)$ implies convergence of
$\sum_j(j+1)v_j$.

Conversely, suppose that $\sum_j(j+1)v_j<\infty$. Writing
$\tau_j=2^{-sj}\sqrt{v_j}$ gives
\[
 \ell(1/\tau_j)
 =sj\log 2+\tfrac12\log(1/v_j)+\log(1+e\tau_j).
\]
After multiplication by $v_j$, the first and last terms are summable under our
assumption. For the middle term, applying $\log z\le z-1$ with
$z=e^{-(j+1)}/v_j$ gives
\[
 v_j\log(1/v_j)
 =(j+1)v_j+v_j\log\!\left(\frac{e^{-(j+1)}}{v_j}\right)
 \le(j+1)v_j+e^{-(j+1)}-v_j.
\]
The resulting upper bound is summable, which proves convergence of
$\sum_jv_j\ell(1/\tau_j)$. Applying this equivalence to the series in
\eqref{eq:cutoff-log-integral-series} and \eqref{eq:universal:critical-level-summability}
completes the proof.
\end{proof}

\subsection{Optimized witness construction}
\label{osc:app-choices}

\begin{proof}[Proof of Corollary~\ref{cor:oscillatory:choices}]
Fix $J\ge0$ and write $\mathcal Q_J=\mathcal Q_{\mathbf c,\beta}(J)$,
with the cutoff cost defined in \eqref{eq:response-cost}. To construct
the witnesses in \eqref{eq:response-witnesses}, we choose amplitudes
whose test contribution is a fixed multiple of $2^{-\beta J}$ and
whose discrepancy is at most the balancing threshold
$\tau_J=2^{-\beta J}/\sqrt{\mathcal Q_J}$ from
\eqref{eq:cutoff-thresholds}. We first choose their proportions on
$u_1,\ldots,u_{J+1}$, then normalize them and add an oscillation
to keep the total variation bounded below. Throughout the proof,
the amplitude on $u_{j+1}$ is indexed by $j+1$, whereas $c_j$
bounds its squared feature coefficient.

\proofstep{Step 1: Amplitude optimization.}
For noninteger $\beta$, we use the amplitude proportions derived in
Section~\ref{sec:strategy-witnesses}. There we compared the test sum in
\eqref{eq:universal:optimized-witness-pairing} with the quadratic sum in
the discrepancy bound and showed that equality in the Cauchy--Schwarz
estimate is attained for
\[
 \theta_{j+1}=\kappa\frac{2^{-\beta j}}{c_j},
 \qquad 0\le j\le J,\qquad \kappa>0.
\]

For integer $\beta$, we now carry out the corresponding optimization with
the maximum in \eqref{eq:general-oscillatory-witnesses} in place of the
test sum. The discrepancy bound has the same form as before, since
\eqref{eq:general-oscillatory-discrepancy} and $e_{j+1}(\Phi)^2\le c_j$ give
\[
 \varepsilon_\Phi(\lambda_\sigma)
 \le 2\left(\sum_{j=0}^J\theta_{j+1}^2c_j\right)^{1/2}.
\]
Since each nonnegative term $\theta_{j+1}^2c_j$ is at most the full
sum, we have
\[
 \theta_{j+1}\sqrt{c_j}
 \le\left(\sum_{k=0}^J\theta_{k+1}^2c_k\right)^{1/2},
 \qquad 0\le j\le J.
\]
Multiplying by $2^{-\beta j}/\sqrt{c_j}$ and then taking the maximum
over $j$, we obtain
\[
 \max_{0\le j\le J}2^{-\beta j}\theta_{j+1}
 \le
 \left(\sum_{k=0}^J\theta_{k+1}^2c_k\right)^{1/2}
 \max_{0\le j\le J}\frac{2^{-\beta j}}{\sqrt{c_j}}
 =
 \left(\sum_{k=0}^J\theta_{k+1}^2c_k\right)^{1/2}
 \sqrt{\mathcal Q_J},
\]
where the last equality uses \eqref{eq:response-cost}.

To attain equality, we choose an index $i$ maximizing
$2^{-2\beta i}/c_i$ and retain only its amplitude, so that the
quadratic sum contains exactly the term used by the test maximum.
Taking $\theta_{i+1}=\kappa2^{-\beta i}/c_i$, with $\kappa>0$,
and setting all other amplitudes to zero, we obtain
\[
 \begin{aligned}
 \max_{0\le j\le J}2^{-\beta j}\theta_{j+1}
 &=2^{-\beta i}\theta_{i+1}
 =\kappa\frac{2^{-2\beta i}}{c_i}
 =\kappa\mathcal Q_J,\\
 \left(\sum_{j=0}^J\theta_{j+1}^2c_j\right)^{1/2}
 &=\theta_{i+1}\sqrt{c_i}
 =\kappa\frac{2^{-\beta i}}{\sqrt{c_i}}
 =\kappa\sqrt{\mathcal Q_J}.
 \end{aligned}
\]
Thus both sides of the preceding inequality equal $\kappa\mathcal Q_J$,
and we leave the common factor $\kappa$ to Step~2, where we match the
cutoff level and verify the probability constraint
$\sum_{j=0}^J\theta_{j+1}\le1$.

\proofstep{Step 2: Amplitude normalization.}
For the proportions chosen in Step~1, the sum or maximum in the
test bound equals $\kappa\mathcal Q_J$. To make this expression
match the cutoff level $2^{-\beta J}$, we therefore take
$\kappa=2^{-\beta J}/\mathcal Q_J$, and first check that this choice
also gives admissible probability amplitudes. For noninteger
$\beta$, since $2^{-\beta j}\le2^{\beta J}2^{-2\beta j}$ for
$j\le J$, we have
\[
 \sum_{j=0}^J\theta_{j+1}
 =\frac{2^{-\beta J}}{\mathcal Q_J}
       \sum_{j=0}^J\frac{2^{-\beta j}}{c_j}
 \le\frac1{\mathcal Q_J}\sum_{j=0}^J\frac{2^{-2\beta j}}{c_j}
 =1.
\]
For integer $\beta$, the retained amplitude satisfies
\[
 \theta_{i+1}
 =\frac{2^{-\beta J}2^{-\beta i}}{c_i\mathcal Q_J}
 =2^{-\beta(J-i)}\le1,
\]
so the total amplitude is again at most one. Substituting these
amplitudes and this normalization, we obtain
\[
 \sum_{j=0}^J\theta_{j+1}^2c_j
 =\kappa^2\mathcal Q_J
 =\frac{2^{-2\beta J}}{\mathcal Q_J}=\tau_J^2,
\]
and
\[
 \begin{cases}
 \displaystyle\sum_{j=0}^J2^{-\beta j}\theta_{j+1},
       &\beta\notin\mathbb N,\\[4pt]
 \displaystyle\max_{0\le j\le J}2^{-\beta j}\theta_{j+1},
       &\beta\in\mathbb N
 \end{cases}
 =\kappa\mathcal Q_J=2^{-\beta J}.
\]

\proofstep{Step 3: Total variation.}
The preceding normalization does not ensure a total-variation lower
bound independent of $J$. Indeed, for any sign pattern, the
probability difference formed with these amplitudes satisfies
\[
 \|\lambda_\sigma\|_{\TV}
 =2\int\rho(x)\left|
       \sum_{j=0}^J\theta_{j+1}\sigma_{j+1}u_{j+1}(x)\right|\dd x
 \le2\sum_{j=0}^J\theta_{j+1}.
\]
The total amplitude may tend to zero despite being normalized to at
most one, in which case the total variation tends to zero as well.
We therefore add an oscillation of fixed amplitude $1/2$ at a
sufficiently high frequency, using $c_j\to0$ to control its
discrepancy contribution.

Because \eqref{eq:general-oscillatory-discrepancy} contains a factor
$2$, it suffices to keep the new quadratic sum at most $\tau_J^2/4$.
We multiply the existing amplitudes by $1/4$, reducing their
contribution to $\tau_J^2/16$, and choose the added oscillation to
contribute at most the same amount. More precisely, choose
$J_{\mathrm{aux}}>J$ with $c_{J_{\mathrm{aux}}}\le\tau_J^2/4$,
and define
\[
 \widehat\theta_{j+1}=
 \begin{cases}
 \theta_{j+1}/4,&0\le j\le J,\\
 1/2,&j=J_{\mathrm{aux}},\\
 0,&\text{otherwise},
 \end{cases}
 \qquad j\ge0.
\]
Since each original amplitude is at most one, the modified amplitudes
satisfy
$\sum_{j\ge0}\widehat\theta_{j+1}
=\frac14\sum_{j=0}^J\theta_{j+1}+\frac12\le\frac34$
and $\max_{j\ge0}\widehat\theta_{j+1}=\frac12$. Moreover,
\[
 \sum_{j\ge0}\widehat\theta_{j+1}^2c_j
 =\frac1{16}\sum_{j=0}^J\theta_{j+1}^2c_j+\frac14c_{J_{\mathrm{aux}}}
 \le\frac{\tau_J^2}{16}+\frac{\tau_J^2}{16}
 =\frac{\tau_J^2}{8}.
\]
The added amplitude contributes nonnegatively to the test sum or
maximum, so
\[
 \begin{cases}
 \displaystyle\sum_{j\ge0}2^{-\beta j}\widehat\theta_{j+1},
       &\beta\notin\mathbb N,\\[4pt]
 \displaystyle\max_{j\ge0}2^{-\beta j}\widehat\theta_{j+1},
       &\beta\in\mathbb N
 \end{cases}
 \ge\frac14\,2^{-\beta J}.
\]

We can now apply Proposition~\ref{prop:general-oscillatory-witnesses}
to these finitely supported amplitudes. For its choice of signs,
the resulting probabilities $\mathsf{P}_J,\mathsf{Q}_J\in\mathcal P(K,B)$
satisfy
\[
 \varepsilon_\Phi(\mathsf{P}_J-\mathsf{Q}_J)
 \le2\left(\sum_{j\ge0}\widehat\theta_{j+1}^2e_{j+1}(\Phi)^2\right)^{1/2}
 \le2\left(\frac{\tau_J^2}{8}\right)^{1/2}
 =\frac{\tau_J}{\sqrt2}\le\tau_J
\]
and
\[
 D_\beta(\mathsf{P}_J-\mathsf{Q}_J)
 \ge\frac{b_\beta(2n_0)^{-\beta}}4\,2^{-\beta J}
 =d_\ast2^{-\beta J}.
\]
By \eqref{eq:general-oscillatory-witnesses}, their total variation
is at least $\max_j\widehat\theta_{j+1}=1/2$, and it is at most two
because both measures are probabilities. This proves
\eqref{eq:response-witnesses}.

\proofstep{Step 4: All small discrepancies.}
For $0<t\le\tau_0$, use the threshold intervals of
Lemma~\ref{lem:profile:cutoff-modulus} to choose $J$ with
$\tau_{J+1}<t\le\tau_J$, and take the pair from Step~3 at index
$J+1$. Its discrepancy is at most $\tau_{J+1}<t$, while
\eqref{eq:cutoff-crossing} gives
\[
 D_\beta(\mathsf{P}_{J+1}-\mathsf{Q}_{J+1})
 \ge d_\ast2^{-\beta(J+1)}
 \ge2^{-\beta-1}d_\ast\responsePsi_{\mathbf c,\beta}(t).
\]
Taking this pair as $\mathsf{P}_t,\mathsf{Q}_t$ proves
\eqref{eq:response-continuous-witnesses}, retaining its membership
in $\mathcal P(K,B)$ and the total-variation bounds from Step~3.
\end{proof}

\section{Inverse bounds and sharpness for spectral kernels}
\label{app:inverse-bounds}
In~\ref{app:frequency-truncation} we prove the frequency truncation bound of
Theorem~\ref{thm:general-spectral-inverse}. In~\ref{app:profile-cutoff-evaluation} we
determine the inverse moduli for profile and assembled weights (Theorem~\ref{thm:spectral-inverse}).
In~\ref{app:profile-sharpness} we use Lemma~\ref{lem:common-spectral-sharpness} to prove
Theorem~\ref{thm:spectral-sharpness}, which establishes sharpness for both families.

\subsection{An upper bound from frequency truncation}\label{app:frequency-truncation}
\begin{proof}[Proof of Theorem~\ref{thm:general-spectral-inverse}]
Write $E=E_w(\lambda)$ and fix $f$ in the unit ball of $\mathcal C^\beta(\B^d)$.
We estimate the two terms in \eqref{eq:inverse-fourier-mechanism} with constants
depending only on $d$ and $\beta$.

\proofstep{Step 1: Frequency truncation.}
Choose the extension $F$ from Lemma~\ref{lem:extension}. It is supported in a
fixed larger ball, with $F=f$ on $\B^d$ and
$\|F\|_{\mathcal C^\beta(\R^d)}\leq C$. For $\beta=r+\alpha$
with $0<\alpha\leq1$, the $\mathcal C^\beta$ norm controls the
supremum norm of every derivative through order $r$, so the fixed
support also bounds their $L^2$ norms.

Choose a real even smooth function $\chi:\R^d\to[0,1]$, equal to one
on $\{|\omega|\leq1\}$ and zero on $\{|\omega|\geq2\}$.
For integers $J\geq0$, set
\begin{equation}\label{eq:common-fourier-cutoff}
 \widehat F_J(\omega)=\chi(2^{-J}\omega)\widehat F(\omega).
\end{equation}
We introduce $F_J$ so that only the ball $\mathcal A_0$ and the
annuli $\mathcal A_1,\ldots,\mathcal A_J$ contribute to its Sobolev
norms: for every $t\geq0$,
\[
 \|F_J\|_{H^t}^2
 =\sum_{j=0}^J\int_{\mathcal A_j}(1+|\omega|^2)^t
       |\chi(2^{-J}\omega)|^2|\widehat F(\omega)|^2\dd\omega.
\]
Hence, the retained frequencies have size at most $2^{J+1}$,
corresponding to the spatial approximation scale $2^{-J}$.
Since $F$ is bounded and compactly supported, it belongs to
$L^1\cap L^2$, so Plancherel gives $\widehat F\in L^2$ and
Cauchy--Schwarz on the compact support of the cutoff gives
$\widehat F_J\in L^1\cap L^2$.
Because $F$ is real-valued and $\chi$ is real and even, conjugate
symmetry is preserved by this cutoff. Hence $F_J$ is real-valued by
\eqref{eq:fourier-real-criterion} in Appendix~\ref{app:fourier-basics}.
By Fourier inversion, $F_J=\mathcal F^{-1}\widehat F_J$ is bounded and continuous
(Appendix~\ref{app:fourier-basics}), so
$\int|F_J|\dd|\lambda|\leq M\|F_J\|_\infty<\infty$.
We want to express $F_J$ directly in terms of $F$ in the spatial
variables in order to control its error in approximating $f$.
Thus we seek a representation $F_J=\varphi_J*F$ using the convolution
identity in \eqref{eq:fourier-basic-identities}:
\[
 \widehat{\varphi_J*F}(\omega)
 =(2\pi)^{d/2}\widehat{\varphi_J}(\omega)\widehat F(\omega).
\]
To match \eqref{eq:common-fourier-cutoff}, we therefore set
$\widehat{\varphi_J}(\omega)=(2\pi)^{-d/2}\chi(2^{-J}\omega)$,
so we construct $\varphi_J$ by taking its inverse Fourier transform.
This gives
\[
 \begin{aligned}
 \varphi_J(y)
 &=(2\pi)^{-d/2}\bigl[\mathcal F^{-1}(\chi(2^{-J}\cdot))\bigr](y)\\
 &=(2\pi)^{-d}\int e^{iy\cdot\omega}\chi(2^{-J}\omega)\dd\omega\\
 &=2^{Jd}(2\pi)^{-d}\int e^{i(2^Jy)\cdot\xi}\chi(\xi)\dd\xi
 =2^{Jd}\varphi(2^Jy),
 \end{aligned}
\]
with $\varphi=(2\pi)^{-d/2}\mathcal F^{-1}\chi$, where the substitution
$\omega=2^J\xi$ in the last line gives
$\dd\omega=2^{Jd}\dd\xi$. Since $F$ and $\chi(2^{-J}\cdot)$ are
integrable, substituting the inverse-integral formula for $\varphi_J$
and applying Fubini identifies $\varphi_J*F$ with $F_J$ at every point.
Having obtained $F_J=\varphi_J*F$, we now
estimate $F-F_J$ in both $L^\infty$ and $L^2$, with the aim of proving
a bound of order $2^{-J\beta}$. Since $\chi\in C_c^\infty(\R^d)$,
the Fourier invariance of the Schwartz space
\cite[Theorem~9.2]{ryzhik205a} gives $\varphi\in\mathcal S(\R^d)$,
so $\int(1+|x|^\beta)|\varphi(x)|\dd x<\infty$ for every
$\beta>0$. Moreover, since $\chi=1$ near the origin,
\[
 \int x^\eta\varphi(x)\dd x
 =i^{|\eta|}\partial^\eta\chi(0)
 =\begin{cases}
 1,&\eta=0,\\
 0,&|\eta|\geq1.
 \end{cases}
\]
The substitution $z=2^Jy$
gives $\int\varphi_J=\int\varphi=1$, so the convolution representation
allows us to write
\[
 \begin{aligned}
 F_J(x)-F(x)
 &=\int\varphi_J(y)F(x-y)\dd y-F(x)\\
 &=\int\varphi_J(y)F(x-y)\dd y
       -\int\varphi_J(y)F(x)\dd y\\
 &=\int\varphi_J(y)\bigl[F(x-y)-F(x)\bigr]\dd y.
 \end{aligned}
\]
To estimate the increment inside this integral, we separate its Taylor
terms through order $r$ from the remainder
\[
 R_F(x,y):=F(x-y)-F(x)
       -\sum_{1\leq|\eta|\leq r}
          \frac{(-y)^\eta}{\eta!}\partial^\eta F(x).
\]
The $\alpha$-H\"older bound on the derivatives of order $r$ gives
the Taylor remainder estimate~\cite[Theorem~2.68,
formula~(2.70)]{folland}, valid also for $\alpha=1$,
\[
 |R_F(x,y)|
 \leq C|y|^{r+\alpha}
       \max_{|\eta|=r}[\partial^\eta F]_{\alpha,\R^d}
 \leq C|y|^\beta.
\]
For the last inequality, we used the bound on
$\|F\|_{\mathcal C^\beta(\R^d)}$, and to obtain the corresponding
$L^2$ estimate, we also use the fixed compact support of $F$.
Indeed, $R_F(\cdot,y)$ is supported in the union of that set and
its translate by $y$, whose volume is bounded independently of $y$,
so the pointwise estimate gives
$\|R_F(\cdot,y)\|_2\leq C|y|^\beta$.
Returning to the error integral, each Taylor coefficient
$\partial^\eta F(x)$ is independent of $y$, while the substitution
$z=2^Jy$ gives
\[
 \int y^\eta\varphi_J(y)\dd y
 =2^{-J|\eta|}\int z^\eta\varphi(z)\dd z=0,
 \qquad 1\leq|\eta|\leq r.
\]
These cancellations leave $F_J-F=\int\varphi_J(y)R_F(\cdot,y)\dd y$,
which lets us transfer the estimates for $R_F$ to the approximation
error $F-F_J$. Taking absolute values and the supremum over $x$
and then setting $z=2^Jy$, we obtain the uniform error bound
\begin{subequations}\label{eq:common-approximation-error}
\begin{equation}\label{eq:common-approximation-uniform}
 \begin{aligned}
 \|F-F_J\|_\infty
 &\leq\int |\varphi_J(y)|
       \|R_F(\cdot,y)\|_\infty\dd y\\
 &\leq C\int |\varphi_J(y)||y|^\beta\dd y
 =C2^{-J\beta}\int|\varphi(z)||z|^\beta\dd z
 \leq C2^{-J\beta}.
 \end{aligned}
\end{equation}
For the $L^2$ error, we instead apply Minkowski's integral inequality
and then use the same change of variables to obtain
\begin{equation}\label{eq:common-approximation-l2}
 \begin{aligned}
 \|F-F_J\|_2
 &\leq\int |\varphi_J(y)|\|R_F(\cdot,y)\|_2\dd y\\
 &\leq C\int |\varphi_J(y)||y|^\beta\dd y
 =C2^{-J\beta}\int|\varphi(z)||z|^\beta\dd z
 \leq C2^{-J\beta}.
 \end{aligned}
\end{equation}
\end{subequations}

In the last inequality of each estimate, we absorb $\int|\varphi(z)||z|^\beta\dd z$
into $C$ because this moment is finite by the weighted integrability of $\varphi$
established above and depends only on the fixed cutoff and $\beta$,
independently of $F$, $J$ and $w$.

\proofstep{Step 2: Weighted Fourier norm.}
We can now apply the pairing identity
\eqref{eq:fourier-measure-pairing} to $F_J$ and factor the Fourier
integrand as
\[
 \begin{aligned}
 \left|\int F_J\dd\lambda\right|
 &=\left|\int\widehat F_J(\omega)
       \overline{\widehat\lambda(\omega)}\dd\omega\right|\\
 &=\left|\int\frac{\widehat F_J(\omega)}{\sqrt{w(\omega)}}
       \overline{\sqrt{w(\omega)}\,\widehat\lambda(\omega)}\dd\omega\right|.
 \end{aligned}
\]
On the support of $\widehat F_J$, the bound
$1/w\leq\max_{0\leq j\leq J}b_j(w)$ holds almost everywhere, so
$\widehat F_J/\sqrt w\in L^2$, while integrability of $w$ and
boundedness of $\widehat\lambda$ give
$\sqrt w\,\widehat\lambda\in L^2$.
Since $E=\|\sqrt w\,\widehat\lambda\|_2$, Cauchy--Schwarz therefore
bounds the last expression by
\[
 E\left(\int\frac{|\widehat F_J(\omega)|^2}
                      {w(\omega)}\dd\omega\right)^{1/2}
 =E\mathcal N_w(F_J),
\]
where $\mathcal N_w(F_J)$ denotes the square-root factor.
Combining the pairing estimate with the total-variation bound on
$\int(f-F_J)\dd\lambda$ gives \eqref{eq:inverse-fourier-mechanism},
so it remains to control the factor $\mathcal N_w(F_J)$ in its
second term. To estimate this norm, we use the $L^2$ approximation
bound to control the Fourier tail. Because $\widehat F_{j-1}$ vanishes
for $|\omega|>2^j$, Plancherel and
\eqref{eq:common-approximation-l2} give
\begin{equation}\label{eq:common-fourier-tail}
 \int_{|\omega|>2^j}|\widehat F(\omega)|^2\dd\omega
 =\int_{|\omega|>2^j}|\widehat{F-F_{j-1}}(\omega)|^2\dd\omega
 \leq\|F-F_{j-1}\|_2^2\leq C2^{-2j\beta},\qquad j\geq1.
\end{equation}
To use this tail estimate in the weighted norm of $F_J$, fix $J$
and recall from \eqref{eq:common-fourier-cutoff} that
$\widehat F_J=\chi(2^{-J}\cdot)\widehat F$, with $0\leq\chi\leq1$,
so $|\widehat F_J|\leq|\widehat F|$.
Since $\widehat F_J$ vanishes outside
$\mathcal A_0\cup\cdots\cup\mathcal A_J$, we can split its weighted
integral over these disjoint frequency regions and use
$1/w\leq b_j(w)$ almost everywhere on $\mathcal A_j$, as in
\eqref{eq:general-frequency-cost}, to obtain
\[
 \mathcal N_w(F_J)^2
 =\sum_{j=0}^J\int_{\mathcal A_j}
       \frac{|\widehat F_J(\omega)|^2}{w(\omega)}\dd\omega
 \leq\sum_{j=0}^Jb_j(w)
       \int_{\mathcal A_j}|\widehat F(\omega)|^2\dd\omega.
\]
For $1\leq j\leq J$, we have
$\mathcal A_j\subset\{|\omega|>2^j\}$, so
\eqref{eq:common-fourier-tail} bounds the last integral by
$C2^{-2j\beta}$, while on $\mathcal A_0$ Plancherel gives
$\int_{\mathcal A_0}|\widehat F|^2\leq\|F\|_2^2\leq C$.
Separating this lowest frequency term in the preceding sum therefore yields
\begin{equation}\label{eq:general-weighted-sum}
 \mathcal N_w(F_J)^2
 \leq b_0(w)\|F\|_2^2+
       \sum_{j=1}^Jb_j(w)\int_{\mathcal A_j}|\widehat F(\omega)|^2\dd\omega
 \leq C\sum_{j=0}^Jb_j(w)2^{-2j\beta}.
\end{equation}

When $\beta=k\in\mathbb N$, we combine the bound
$\|F\|_{\mathcal C^\beta(\R^d)}\leq C$ with the inclusion
$\mathcal C^k\subset W^{k,\infty}$ recalled in
Section~\ref{sec:measures-tests} and the fixed compact support of $F$
to bound the $L^2$ norms of its weak derivatives through order $k$.
Applying \eqref{eq:sobolev-derivative-norm} therefore gives
$\int(1+|\omega|^2)^k|\widehat F(\omega)|^2\dd\omega
=\|F\|_{H^k(\R^d)}^2\leq C$.
To use this estimate, we return to the sum over $\mathcal A_j$ above:
since $(1+|\omega|^2)^k\geq2^{2jk}$ on $\mathcal A_j$, including
$j=0$, we have
\[
 b_j(w)\int_{\mathcal A_j}|\widehat F(\omega)|^2\dd\omega
 \leq b_j(w)2^{-2jk}
       \int_{\mathcal A_j}(1+|\omega|^2)^k|\widehat F(\omega)|^2\dd\omega.
\]
We can therefore replace all coefficients $b_j(w)2^{-2jk}$ by
their maximum and sum the remaining integrals over the disjoint
sets $\mathcal A_j$. Because their sum is bounded by the full
Sobolev integral just estimated, this yields
\begin{align}\label{eq:general-integer-coefficient-cost}
 \mathcal N_w(F_J)^2
 &\leq\sum_{j=0}^Jb_j(w)2^{-2jk}
       \int_{\mathcal A_j}(1+|\omega|^2)^k|\widehat F(\omega)|^2\dd\omega
       \notag\\
 &\leq\left(\max_{0\leq j\leq J}b_j(w)2^{-2jk}\right)
       \sum_{j=0}^J\int_{\mathcal A_j}
       (1+|\omega|^2)^k|\widehat F(\omega)|^2\dd\omega
       \notag\\
 &\leq\left(\max_{0\leq j\leq J}b_j(w)2^{-2jk}\right)
       \int(1+|\omega|^2)^k|\widehat F(\omega)|^2\dd\omega
 \leq C\max_{0\leq j\leq J}b_j(w)2^{-2jk}.
\end{align}

\proofstep{Step 3: Inverse bound.}
We insert \eqref{eq:common-approximation-uniform} into
\eqref{eq:inverse-fourier-mechanism}, using
\eqref{eq:general-weighted-sum} for noninteger $\beta$ and
\eqref{eq:general-integer-coefficient-cost} for integer $\beta$.
Since these estimates hold uniformly over the unit ball of tests,
we can take its supremum to obtain
\eqref{eq:general-inverse-truncation} for every $J$.
\end{proof}

The same argument applies on any fixed ball $\B_R^d$, using a
compactly supported extension from that ball and allowing the constant
to depend also on $R$.

\subsection{Inverse moduli for profile and assembled weights}
\label{app:profile-cutoff-evaluation}
\begin{proof}[Proof of Theorem~\ref{thm:spectral-inverse}]
We first evaluate the profile weights, for which
\eqref{eq:profile:annular-cost} gives
\[
 b_j(w_{s,A})2^{-2j\beta}\asymp2^{2(s-\beta)j}A(1+j),
\]
which we will use, in particular, to show that the cutoff $J=J(t)$
selected by the threshold intervals in \eqref{eq:cutoff-crossing} satisfies
$1+J(t)\asymp\log(1/t)$ as $t\downarrow0$.

\proofstep{Step 1: Inverse bound.}
By \eqref{eq:profile:annular-cost}, we have
$b_j(w_{s,A})<\infty$ for every $j\geq0$, so
Theorem~\ref{thm:general-spectral-inverse} applies and its optimized
bound following \eqref{eq:general-cutoff-modulus} gives
\eqref{eq:common-spectral-upper}.
As explained at the end of Appendix~\ref{app:frequency-truncation},
using a compactly supported extension from any fixed ball $\B_R^d$
gives \eqref{eq:general-inverse-truncation} with a constant also
depending on $R$, so the same optimization proves
\eqref{eq:common-spectral-upper} for measures supported in $\B_R^d$.
For the assembled weights, positivity, continuity and integrability
follow from Proposition~\ref{prop:universal:assembly}, so the same
argument gives \eqref{eq:common-spectral-upper} for them as well.
We evaluate their cutoff cost in Step~6.

\proofstep{Step 2: Cutoff cost.}
For the profile calculation in Steps~2--5, write
$Q_J:=Q_{w_{s,A},\beta}(J)$ for the sum
or maximum defined in Section~\ref{sec:general-inverse}.
By \eqref{eq:profile:annular-cost}, we have
$b_j(w_{s,A})2^{-2j\beta}\asymp2^{2(s-\beta)j}A(1+j)$
with constants independent of $j$, so summing or taking the maximum
over $0\leq j\leq J$ gives a quantity comparable to
$Q_J$, with constants independent of $J$.
When $\beta<s$, we apply \eqref{eq:profile:subcritical-sum} with
$\gamma=2(s-\beta)>0$: both the sum and the maximum are comparable
to the term at $j=J$, so
\[
 Q_J\asymp
 2^{2(s-\beta)J}A(1+J).
\]
At $\beta=s$, we apply \eqref{eq:profile:sum-asymptotic} with
$J+1$ to obtain $\sum_{j=0}^J A(1+j)\asymp(1+J)A(1+J)$,
while monotonicity of $A$ gives
$\max_{0\leq j\leq J}A(1+j)=A(1+J)$.
Combining these evaluations with \eqref{eq:profile:annular-cost} yields
\begin{equation}\label{eq:profile:critical-cost}
 Q_J\asymp
 \begin{cases}
 (1+J)A(1+J),&s\notin\mathbb N,\\
 A(1+J),&s\in\mathbb N.
 \end{cases}
\end{equation}
For $\beta>s$, we instead apply
\eqref{eq:profile:geometric-convergence} with $\gamma=2(\beta-s)>0$
to bound the entire series. Since its $j=0$ term is $A(1)>0$,
both the partial sum and the maximum are bounded above and below by
positive constants independent of $J$.

\proofstep{Step 3: Cutoff balance.}
To apply \eqref{eq:cutoff-local-balance}, we verify that the costs
from Step~2 satisfy $Q_{J+1}\le C Q_J$, with $C$ independent of $J$.
When $\beta\le s$, \eqref{eq:profile:unit-shift} gives
$A(J+2)\le D_AA(J+1)$, and the additional factors in the cost change
by at most $(J+2)/(J+1)\le2$ and the fixed multiplier
$2^{2(s-\beta)}$. When $\beta>s$, the same bound follows from
$Q_J\asymp1$. Since the costs are also nondecreasing, we can
use the thresholds \eqref{eq:cutoff-thresholds} and select $J=J(t)$
by $\tau_{J+1}<t\le\tau_J$. Applying
\eqref{eq:cutoff-local-balance} now gives
\[
 \Psi_{s,A,\beta}(t)\asymp2^{-\beta J}\asymp t\sqrt{Q_J},
 \qquad J=J(t).
\]
By Lemma~\ref{lem:profile:cutoff-modulus}, $\tau_J\downarrow0$,
so $J(t)\to\infty$ as $t\downarrow0$, as required in the next step.

\proofstep{Step 4: Cutoff scale.}
For $\beta\leq s$, we first show that the selected cutoff satisfies
$1+J(t)\asymp T(t)$ as $t\downarrow0$, so that we can replace $A(1+J(t))$ by
$A(T(t))$ in the estimates from Step~2.
We use the logarithmic growth estimate in
\eqref{eq:profile:polynomial-growth} of Appendix~\ref{app:profile-calculus},
which at $u=1+J$ gives
$\log A(1+J)=O(\log(1+J))$ as $J\to\infty$.
Taking logarithms of the comparisons from Step~2 introduces only
bounded additive terms from their fixed multiplicative constants, so
\[
 \log Q_J=
 \begin{cases}
 2(s-\beta)J\log2+\log A(1+J)+O(1),&\beta<s,\\
 \log(1+J)+\log A(1+J)+O(1),&\beta=s\notin\mathbb N,\\
 \log A(1+J)+O(1),&\beta=s\in\mathbb N.
 \end{cases}
\]
In the critical noninteger case, the additional $\log(1+J)$ is
already of the same order as the bound on $\log A(1+J)$, so in
all three cases we obtain
\[
 \log Q_J=2(s-\beta)J\log2+O(\log(1+J)),
 \qquad J\to\infty.
\]

At $J=J(t)$, Step~3 gives $t\asymp\tau_J$, so
$\log(t/\tau_J)=O(1)$ as $t\downarrow0$.
Using $\tau_J=2^{-\beta J}/\sqrt{Q_J}$ and the preceding estimate,
we therefore obtain
\[
 \begin{aligned}
 \log(1/t)
 &=\log(1/\tau_J)-\log(t/\tau_J)\\
 &=\beta J\log2+\tfrac12\log Q_J+O(1)\\
 &=\beta J\log2+(s-\beta)J\log2+O(\log(1+J))\\
 &=sJ\log2+O(\log(1+J)).
 \end{aligned}
\]
Since $J(t)\to\infty$ as $t\downarrow0$, we can divide by $J(t)$
for sufficiently small $t$ and use $\log(1+J)/J\to0$ to conclude that
\[
 \frac{\log(1/t)}{J(t)}
 =s\log2+O\!\left(\frac{\log(1+J(t))}{J(t)}\right)
 \longrightarrow s\log2>0.
\]
Thus $J(t)\asymp\log(1/t)$ and, since $1+J(t)\asymp J(t)$,
\[
 1+J(t)\asymp\log(1/t)\asymp T(t),\qquad t\downarrow0,
\]
where the last comparison uses $T(t)=\ell(1/t)$ and
\eqref{eq:logarithmic-scale}.
We can now apply the comparable-argument estimate
\eqref{eq:profile:comparable-arguments} from
Appendix~\ref{app:profile-calculus} to obtain
$A(1+J(t))\asymp A(T(t))$.

\proofstep{Step 5: Inverse orders.}
We can now use the precise estimates from Step~2 to determine
each rate. For $\beta<s$, substituting
$Q_J\asymp2^{2(s-\beta)J}A(1+J)$ into
$t\asymp2^{-\beta J}/\sqrt{Q_J}$ gives
$2^{-sJ}\asymp t\sqrt{A(1+J)}$.
Raising this comparison to the power $\beta/s$ and using
$\Psi_{s,A,\beta}(t)\asymp2^{-\beta J}$ from Step~3 therefore yields
\[
 \Psi_{s,A,\beta}(t)\asymp2^{-J\beta}
 \asymp t^{\beta/s}A(1+J)^{\beta/(2s)}
 \asymp t^{\beta/s}A(T(t))^{\beta/(2s)}.
\]
When $\beta=s$, we instead use
$\Psi_{s,A,s}(t)\asymp t\sqrt{Q_J}$ from Step~3 and substitute
the two estimates in \eqref{eq:profile:critical-cost}.
Using the two comparisons from Step~4 to replace $1+J$ by $T(t)$
and $A(1+J)$ by $A(T(t))$ then gives
\[
 \Psi_{s,A,s}(t)\asymp
 \begin{cases}
 t\sqrt{T(t)A(T(t))},&s\notin\mathbb N,\\
 t\sqrt{A(T(t))},&s\in\mathbb N.
 \end{cases}
\]
Finally, when $\beta>s$, Step~2 gives $Q_J\asymp1$, so the
relation $\Psi_{s,A,\beta}(t)\asymp t\sqrt{Q_J}$ directly yields
$\Psi_{s,A,\beta}(t)\asymp t$, completing
\eqref{eq:profile:orders}.

\proofstep{Step 6: Assembled weights.}
For the assembled weight, we first retain a single dilated copy of
the base density $q_\ast$ to obtain the lower bound used in
Section~\ref{sec:strategy-assembly} to control the Fourier cost.
For fixed $j\ge0$, we keep the $j$th summand in
\eqref{eq:universal:assembled-weight} and use $|2^{-j}\omega|\le2$
on $\mathcal A_j$, together with radial monotonicity of $q_\ast$,
to obtain
\[
 w_{\mathbf a}(\omega)
 \ge a_j2^{-2s_{\mathrm F}j}q_\ast(2^{-j}\omega)
 \ge C_\ast a_j2^{-2s_{\mathrm F}j},
 \qquad\omega\in\mathcal A_j,
\]
where $C_\ast=q_\ast(2e_1)>0$, and hence
$b_j(w_{\mathbf a})\le C_\ast^{-1}2^{2s_{\mathrm F}j}/a_j$
when $a_j>0$.

To obtain the two-sided annular comparison
\eqref{eq:universal:assembly-annular-comparison}, which determines
the sharp assembled cutoff cost \eqref{eq:universal:assembly-cutoff-cost},
we now include the contributions
$a_k2^{-(d+2)k}q_\ast(2^{-k}\omega)$ for all values of $k$, using the
fixed parameters $(s_\ast,A_\ast)$ of the base density
$q_\ast=Z_{s_\ast,A_\ast}^{-1}w_{s_\ast,A_\ast}$.
If $j\ge1$, $\omega\in\mathcal A_j$ and $k\le j$, then
$2^{-k}\omega\in\mathcal A_{j-k}$, so
\eqref{eq:profile:annular-cost} gives
\[
 q_\ast(2^{-k}\omega)
 \asymp\frac{2^{-2s_\ast(j-k)}}{A_\ast(1+j-k)}.
\]
Since $d+2=2s_{\mathrm F}$, multiplying by the coefficient of the
$k$th copy gives
\[
 \begin{aligned}
 a_k2^{-2s_{\mathrm F}k}q_\ast(2^{-k}\omega)
 &\asymp
 \frac{a_k2^{-2s_{\mathrm F}k}2^{-2s_\ast(j-k)}}
      {A_\ast(1+j-k)}\\
 &=2^{-2s_{\mathrm F}j}
   \frac{a_k2^{-2(s_\ast-s_{\mathrm F})(j-k)}}
        {A_\ast(1+j-k)}.
 \end{aligned}
\]
For $k>j$, instead, $|2^{-k}\omega|\le1$. The positive continuous
density $q_\ast$ is bounded above and below by positive constants
on this ball, and hence
\[
 a_k2^{-2s_{\mathrm F}k}q_\ast(2^{-k}\omega)
 \asymp a_k2^{-2s_{\mathrm F}k}
 =2^{-2s_{\mathrm F}j}a_k2^{-2s_{\mathrm F}(k-j)}.
\]
We can sum these comparisons over the two ranges because every term
is nonnegative and the constants are independent of the indices.
The two sums in \eqref{eq:universal:effective-coefficients} then give
$2^{-2s_{\mathrm F}j}\widetilde a_j$, which is
\eqref{eq:universal:assembly-annular-comparison} for $j\ge1$.

For $j=0$, every argument $2^{-k}\omega$ lies in the ball of
radius two, on which $q_\ast$ again has fixed positive upper and
lower bounds. Thus
\[
 \begin{aligned}
 w_{\mathbf a}(\omega)
 &\asymp a_0+\sum_{k>0}a_k2^{-2s_{\mathrm F}k}\\
 &\asymp\frac{a_0}{A_\ast(1)}
              +\sum_{k>0}a_k2^{-2s_{\mathrm F}k}
 =\widetilde a_0,
 \qquad \omega\in\mathcal A_0,
 \end{aligned}
\]
where the second comparison uses only the fixed positive number
$A_\ast(1)$. This proves
\eqref{eq:universal:assembly-annular-comparison} for every $j\ge0$.
The coefficients $\widetilde a_j$ are positive because at least one
$a_k$ is positive. They are also finite: in
\eqref{eq:universal:effective-coefficients}, $s_\ast\ge s_{\mathrm F}>0$
makes both powers of two at most one, while monotonicity of $A_\ast$
gives $A_\ast(1+j-k)\ge A_\ast(1)$ for $k\le j$, so
\[
 \begin{aligned}
 \widetilde a_j
 &=\sum_{k=0}^{j}
       \frac{a_k2^{-2(s_\ast-s_{\mathrm F})(j-k)}}{A_\ast(1+j-k)}
  +\sum_{k>j}a_k2^{-2s_{\mathrm F}(k-j)}\\
 &\le\frac1{A_\ast(1)}\sum_{k=0}^{j}a_k+\sum_{k>j}a_k
  \le\max\{A_\ast(1)^{-1},1\}\sum_{k\ge0}a_k<\infty.
 \end{aligned}
\]
Taking reciprocals in \eqref{eq:universal:assembly-annular-comparison}
and then the essential supremum on each band gives
\[
 b_j(w_{\mathbf a})\asymp
 \frac{2^{2s_{\mathrm F}j}}{\widetilde a_j},\qquad
 b_j(w_{\mathbf a})2^{-2\beta j}\asymp
 \frac{2^{2(s_{\mathrm F}-\beta)j}}{\widetilde a_j},
\]
with the constants of \eqref{eq:universal:assembly-annular-comparison},
hence independent of $j$ and $\mathbf a$. Summing or taking the
maximum over $0\le j\le J$ then gives the first comparison in
\eqref{eq:universal:assembly-cutoff-comparison}, with
$Q_{\mathbf a,\beta}$ as defined in
\eqref{eq:universal:assembly-cutoff-cost} and constants independent
of $J$.

Applying \eqref{eq:cutoff-cost-comparison} in both directions to the
cost comparison in \eqref{eq:universal:assembly-cutoff-comparison},
we obtain $\Psi_{w_{\mathbf a},\beta}(t)\asymp\Psi_{\mathbf a,\beta}(t)$
with constants depending only on the fixed base and $\beta$, and hence
independent of $\mathbf a$ and $t$. Substituting this comparison into
\eqref{eq:common-spectral-upper} completes the assembled-weight assertion.

\end{proof}

\subsection{Sharpness for spectral weights}
\label{app:profile-sharpness}
We use the density $\rho$ and probability class $\mathcal P(K,B)$
from Proposition~\ref{prop:general-oscillatory-witnesses}. Choosing
$\mathbf m^{(j)}=2^je_1\in\Gamma_j$ gives
\[
 u_j(x)=\cos(n_jx_1),\qquad n_j=n_02^j,\qquad h_j=n_j^{-1}.
\]
To obtain the witnesses in Theorem~\ref{thm:spectral-sharpness} from
Corollary~\ref{cor:oscillatory:choices}, we take $c_j=C_w/b_j(w)$, as outlined in
Section~\ref{sec:strategy-coefficients}, and require
\begin{equation}\label{eq:common-sharpness-energy-condition}
 E_w(\rho u_{j+1}\dd x)^2\le\frac{C_w}{b_j(w)},\qquad j\ge0,
\end{equation}
with a fixed $C_w>0$.

\begin{lemma}[Sharpness from individual oscillatory energies]
\label{lem:common-spectral-sharpness}
Let $w$ satisfy the hypotheses of
Theorem~\ref{thm:general-spectral-inverse} and the energy condition
\eqref{eq:common-sharpness-energy-condition}.
For every $\beta>0$, there are constants $C,t_0>0$ such that,
for each $0<t\le t_0$, we can find $\mathsf{P}_t,\mathsf{Q}_t\in\mathcal P(K,B)$
whose difference $\lambda_t=\mathsf{P}_t-\mathsf{Q}_t$ satisfies
\[
 0<E_w(\lambda_t)\le t,\qquad
 D_\beta(\lambda_t)\ge C\Psi_{w,\beta}(t),\qquad
 \tfrac12\le\|\lambda_t\|_{\TV}\le2.
\]
\end{lemma}

\begin{proof}
We apply Corollary~\ref{cor:oscillatory:choices} to the map
$\sqrt{Z_w/(2\pi)^d}\,\Phi_{q_w}$, whose discrepancy is $E_w$
by \eqref{eq:general-energy-discrepancy}. The squared coefficients
of this map are therefore $E_w(\rho u_{j+1}\dd x)^2$, so
\eqref{eq:common-sharpness-energy-condition} allows us to take
$c_j=C_w/b_j(w)$. These numbers are positive and tend to zero:
indeed, $b_j(w)^{-1}=\operatorname*{ess\,inf}_{\mathcal A_j}w$ and
\[
 \frac{|\mathcal A_j|}{b_j(w)}
 \le\int_{\mathcal A_j}w(\omega)\dd\omega
 \le Z_w,
\]
while $|\mathcal A_j|\asymp2^{dj}\to\infty$ for $j\ge1$.
Substituting $c_j=C_w/b_j(w)$ in
\eqref{eq:response-cost} and applying \eqref{eq:abstract-cutoff-modulus} gives
\[
 \mathcal Q_{\mathbf c,\beta}(J)
 =\frac{Q_{w,\beta}(J)}{C_w},
 \qquad
 \responsePsi_{\mathbf c,\beta}(t)
 =\Psi_{w,\beta}\!\left(\frac{t}{\sqrt{C_w}}\right).
\]
Consequently, \eqref{eq:response-continuous-witnesses} gives,
for every sufficiently small $t>0$, a pair satisfying
\[
 E_w(\lambda_t)\le t,
 \qquad
 D_\beta(\lambda_t)
 \ge2^{-\beta-1}d_\ast
       \Psi_{w,\beta}\!\left(\frac{t}{\sqrt{C_w}}\right).
\]
Applying \eqref{eq:cutoff-rescaling}, we bound the last modulus
below by $\min\{1,C_w^{-1/2}\}\Psi_{w,\beta}(t)$ and obtain the
required test bound, while retaining the variation bounds from
Corollary~\ref{cor:oscillatory:choices}. Since the latter bounds
imply $\lambda_t\ne0$, we can apply
Proposition~\ref{prop:general-spectral-kernel} to the positive density
$q_w$ to conclude that the discrepancy, and hence $E_w(\lambda_t)$,
is positive.
\end{proof}

Theorem~\ref{thm:spectral-sharpness} therefore reduces to verifying
\eqref{eq:common-sharpness-energy-condition} for $w_{s,A}$ and for
$w_{\mathbf a}$. We first relate this condition to a convolution
estimate for the weight, and then verify that estimate using how
each weight changes under translations.

\begin{proof}[Proof of Theorem~\ref{thm:spectral-sharpness}]
We use the density and frequencies fixed above. The constants below
may depend on the fixed weight parameters, but not on the frequency
indices.

\proofstep{Step 1: Oscillatory energies.}
Put $K_\rho=|\widehat\rho|^2$, which is a fixed, nonnegative
Schwartz function because $\rho$ is smooth and compactly supported.
For $n>0$, we use
$\cos(nx_1)=\tfrac12(e^{inx_1}+e^{-inx_1})$
to turn multiplication by the cosine into two translations of
$\widehat\rho$, as follows from the definition of the Fourier transform:
\[
 \begin{aligned}
 \widehat{\rho\cos(nx_1)}(\omega)
 &=\frac{(2\pi)^{-d/2}}2\int_{\R^d}
 \rho(x)\bigl(e^{inx_1}+e^{-inx_1}\bigr)e^{-ix\cdot\omega}\dd x\\
 &=\frac{(2\pi)^{-d/2}}2\sum_{\pm}\int_{\R^d}
 \rho(x)e^{-ix\cdot(\omega\pm ne_1)}\dd x\\
 &=\tfrac12\left(\widehat\rho(\omega-ne_1)
                    +\widehat\rho(\omega+ne_1)\right).
 \end{aligned}
\]
For an even weight $w$, we substitute this identity into the spectral
energy, apply $|z_1+z_2|^2\le2|z_1|^2+2|z_2|^2$ and then change
variables to transfer the translations from $\widehat\rho$ to the weight:
\begin{equation}\label{eq:translated-fourier}
 \begin{aligned}
 E_w(\rho\cos(nx_1)\dd x)^2
 &=\tfrac14\int_{\R^d}
 \bigl|\widehat\rho(\omega-ne_1)+\widehat\rho(\omega+ne_1)\bigr|^2
 w(\omega)\dd\omega\\
 &\le\tfrac12\sum_{\pm}\int_{\R^d}
 |\widehat\rho(\omega\mp ne_1)|^2w(\omega)\dd\omega\\
 &=\tfrac12\sum_{\pm}\int_{\R^d}
 |\widehat\rho(\xi)|^2w(\xi\pm ne_1)\dd\xi,
 \end{aligned}
\end{equation}
where the final equality uses $\xi=\omega\mp ne_1$, and hence
$\omega=\xi\pm ne_1$, in the two corresponding integrals.
Since $\rho$ is real, $K_\rho$ is even. Using also the evenness
of $w$, both integrals in the last line equal
$(K_\rho*w)(ne_1)$, so
\[
 E_w(\rho\cos(nx_1)\dd x)^2\le(K_\rho*w)(ne_1).
\]
We will bound this convolution by a constant times $w$ by proving,
for some fixed $C>0$ and $m\ge0$, that
\begin{equation}\label{eq:weight:translation-control}
 w(\mathbf u+\mathbf v)
 \le C(1+|\mathbf v|^2)^m w(\mathbf u),
 \qquad \mathbf u,\mathbf v\in\R^d.
\end{equation}
Indeed, $\rho\in C_c^\infty(\R^d)$ implies
$\rho\in H^m(\R^d)$, and applying this bound with
$\mathbf v=-\xi$ gives, by the Fourier definition of the Sobolev
norm in Appendix~\ref{app:fourier-basics},
\begin{equation}\label{eq:weight:convolution-control}
 \begin{aligned}
 (K_\rho*w)(\mathbf u)
 &=\int_{\R^d}|\widehat\rho(\xi)|^2w(\mathbf u-\xi)\dd\xi\\
 &\le Cw(\mathbf u)
       \int_{\R^d}(1+|\xi|^2)^m|\widehat\rho(\xi)|^2\dd\xi\\
 &=C\|\rho\|_{H^m(\R^d)}^2w(\mathbf u)
 =:C_\rho w(\mathbf u).
 \end{aligned}
\end{equation}
Combining the preceding cosine estimate with
\eqref{eq:weight:convolution-control}, and recalling that
$u_j(x)=\cos(n_jx_1)$, we obtain
\begin{equation}\label{eq:weight:oscillatory-energy}
 E_w(\rho u_j\dd x)^2
 \le (K_\rho*w)(n_je_1)
 \le C_\rho w(n_je_1),
 \qquad j\ge1.
\end{equation}

If $w$ is also radially nonincreasing, we can compare this bound
with the weight levels on the frequency bands. For every $j\ge0$,
the band $\mathcal A_j$ lies inside the ball of radius $2^{j+1}$,
including the case $\mathcal A_0=\{|\omega|\le2\}$. Since
$n_{j+1}=n_02^{j+1}>2^{j+1}$, radial monotonicity gives $w(n_{j+1}e_1)\le w(\omega)$ for every
$\omega\in\mathcal A_j$. Taking the essential infimum we obtain
\[
 w(n_{j+1}e_1)
 \le \operatorname*{ess\,inf}_{\omega\in\mathcal A_j}w(\omega)
 =\frac1{b_j(w)}.
\]
Applying \eqref{eq:weight:oscillatory-energy} at index $j+1$
therefore gives
\[
 E_w(\rho u_{j+1}\dd x)^2
 \le C_\rho w(n_{j+1}e_1)
 \le \frac{C_\rho}{b_j(w)},
 \qquad j\ge0.
\]
This proves \eqref{eq:common-sharpness-energy-condition} for a
radially nonincreasing weight satisfying \eqref{eq:weight:translation-control}.

\proofstep{Step 2: Profile weights.}
For $w_{s,A}$, we compare $w_{s,A}(\mathbf u+\mathbf v)$ with
$w_{s,A}(\mathbf u)$ for arbitrary auxiliary vectors
$\mathbf u,\mathbf v\in\R^d$, using the radial form of the weight in
\eqref{eq:common-spectral-energy} and the profile estimates of
Appendix~\ref{app:profile-calculus}.
Put $p_A=\log_2D_A$ and $L=2(1+|\mathbf v|^2)$. Since
$|\mathbf u|^2\leq2|\mathbf u+\mathbf v|^2+2|\mathbf v|^2$, we have
\[
 1+|\mathbf u|^2\leq L(1+|\mathbf u+\mathbf v|^2),
 \qquad e+|\mathbf u|^2\leq L(e+|\mathbf u+\mathbf v|^2).
\]
Taking logarithms in the second inequality and using
$\ell(|\mathbf u+\mathbf v|^2)\geq1$ and $1+\log L\leq L$, we get
\[
 \ell(|\mathbf u|^2)
 \leq\ell(|\mathbf u+\mathbf v|^2)+\log L
 \leq(1+\log L)\ell(|\mathbf u+\mathbf v|^2)
 \leq L\ell(|\mathbf u+\mathbf v|^2).
\]
By monotonicity of $A$ and \eqref{eq:profile:power-comparison},
applied to the arguments $\ell(|\mathbf u+\mathbf v|^2)$ and
$L\ell(|\mathbf u+\mathbf v|^2)$, it follows that
\[
 A(\ell(|\mathbf u|^2))
 \leq A(L\ell(|\mathbf u+\mathbf v|^2))
 \leq D_A L^{p_A} A(\ell(|\mathbf u+\mathbf v|^2)).
\]
Substituting these comparisons into the ratio of the weights gives
\begin{equation}\label{eq:profile:translation-comparison}
 \begin{aligned}
 \frac{w_{s,A}(\mathbf u+\mathbf v)}{w_{s,A}(\mathbf u)}
 &=\left(\frac{1+|\mathbf u|^2}{1+|\mathbf u+\mathbf v|^2}\right)^s
   \frac{A(\ell(|\mathbf u|^2))}{A(\ell(|\mathbf u+\mathbf v|^2))}\\
 &\leq D_A L^{s+p_A}
 =D_A2^{s+p_A}(1+|\mathbf v|^2)^{s+p_A}.
 \end{aligned}
\end{equation}
This is \eqref{eq:weight:translation-control} with $m=s+p_A$.
Since $w_{s,A}$ is radially nonincreasing (Section~\ref{sec:family-weights}), Step~1 gives
\eqref{eq:common-sharpness-energy-condition}.
We also record the explicit bound on a single oscillation, applying
\eqref{eq:weight:oscillatory-energy} to $w_{s,A}$ and using the
geometric-frequency comparison
\eqref{eq:profile:geometric-frequencies} with $n_j=n_02^j$:
\begin{equation}\label{eq:one-frequency-energy}
 \begin{aligned}
 E_{s,A}(\rho u_j\dd x)^2
 &=\int_{\R^d}|\widehat{\rho u_j}(\omega)|^2
       w_{s,A}(\omega)\dd\omega\\
 &\le Cw_{s,A}(n_je_1)
 \lesssim\frac{n_j^{-2s}}{A(j)},\qquad j\ge1.
 \end{aligned}
\end{equation}

\proofstep{Step 3: Assembled weights.}
For the fixed base parameters $(s_\ast,A_\ast)$, put
$p_\ast=\log_2D_{A_\ast}$. Applying
\eqref{eq:profile:translation-comparison} to $w_{s_\ast,A_\ast}$
and dividing by its normalization constant gives the same bound for
$q_\ast$. We use it at $2^{-k}\mathbf u$ and $2^{-k}\mathbf v$
to obtain
\[
 \begin{aligned}
 q_\ast(2^{-k}(\mathbf u+\mathbf v))
 &\le C(1+2^{-2k}|\mathbf v|^2)^{s_\ast+p_\ast}
                     q_\ast(2^{-k}\mathbf u)\\
 &\le C(1+|\mathbf v|^2)^{s_\ast+p_\ast}
                     q_\ast(2^{-k}\mathbf u),\qquad k\ge0.
 \end{aligned}
\]
The constant is independent of $k$, so multiplying by the nonnegative
coefficients $a_k2^{-2s_{\mathrm F}k}$ and summing gives
\begin{equation}\label{eq:assembled-translation}
 \begin{aligned}
 w_{\mathbf a}(\mathbf u+\mathbf v)
 &=\sum_{k\ge0}a_k2^{-2s_{\mathrm F}k}
                  q_\ast(2^{-k}(\mathbf u+\mathbf v))\\
 &\le C(1+|\mathbf v|^2)^{s_\ast+p_\ast}
       \sum_{k\ge0}a_k2^{-2s_{\mathrm F}k}q_\ast(2^{-k}\mathbf u)\\
 &=C(1+|\mathbf v|^2)^{s_\ast+p_\ast}w_{\mathbf a}(\mathbf u).
 \end{aligned}
\end{equation}
With \eqref{eq:assembled-translation}, we have verified
\eqref{eq:weight:translation-control} for $m=s_\ast+p_\ast$,
and since $w_{\mathbf a}$ is also radially nonincreasing by
Appendix~\ref{app:assembled-features}, we can apply Step~1 to obtain
\eqref{eq:common-sharpness-energy-condition} for the assembled weights.

Applying Lemma~\ref{lem:common-spectral-sharpness} now yields,
for every $\beta>0$, smooth probability witnesses satisfying
\eqref{eq:fixed-weight-lower}, and its variation bounds give the
total-variation assertion.
\end{proof}

\section{Universal realization and integral criteria}\label{sec:universal-proofs}
In~\ref{app:oscillatory-selection} we prove Lemma~\ref{lem:ulog-summability} on frequency selection and summability.
In~\ref{app:universal-moduli-costs} we prove Lemma~\ref{lem:universal:coefficient-criterion}, which we use to establish
both directions of the integral criterion in Theorem~\ref{thm:universal:integral-obstruction}(ii).
In~\ref{app:universal-realization-proof} we prove Theorem~\ref{thm:universal:integral-obstruction} on universal realization,
Corollary~\ref{cor:universal:power-log-rates} on power and logarithmic bounds, and
Corollary~\ref{cor:universal:signed} on signed measures.

\subsection{Frequency selection}
\label{app:oscillatory-selection}

\begin{proof}[Proof of Lemma~\ref{lem:ulog-summability}]
Let $L$ be a Lipschitz constant for $\Phi:\B^d\to H$, and use
the cube $\Omega=(-2a,2a)^d$ and $K=\supp\rho\Subset \Omega$
chosen in the proof of Proposition~\ref{prop:general-oscillatory-witnesses}.
Write $s=s_{\mathrm F}$ throughout this proof and, for
$\mathbf m\in\Gamma:=\bigcup_{j\ge1}\Gamma_j$, put
$z_{\mathbf m}=\int\rho(x)\cos(n_0\mathbf m\cdot x)\Phi(x)\dd x$.
For any choice of $\mathbf m^{(j)}\in\Gamma_j$,
\eqref{osc:individual-coefficients} gives $e_j(\Phi)^2=\|z_{\mathbf m^{(j)}}\|_H^2$.
We will control the sum of the coefficients using the first coordinate
of the vectors $\mathbf m$. In particular, we first establish
\begin{equation}\label{osc:weighted-bessel}
 \sum_{\mathbf m\in\Gamma}m_1^2\|z_{\mathbf m}\|_H^2\le CL^2.
\end{equation}
We will use Bessel's inequality to control the vectors $m_1z_{\mathbf m}$
as coefficients of a function with bounded $L^2(\Omega;H)$ norm.

\proofstep{Step 1: Orthogonality of the sine functions.}
For $\mathbf m,\mathbf m'\in\Gamma$, the product formula gives
\[
 \begin{aligned}
 \int_\Omega\sin(n_0\mathbf m\cdot x)\sin(n_0\mathbf m'\cdot x)\dd x
 &=\frac12\int_\Omega\cos\bigl(n_0(\mathbf m-\mathbf m')\cdot x\bigr)\dd x\\
 &\quad-\frac12\int_\Omega\cos\bigl(n_0(\mathbf m+\mathbf m')\cdot x\bigr)\dd x.
 \end{aligned}
\]
Suppose first that $\mathbf m\ne\mathbf m'$, and choose a coordinate $\ell$
in which they differ, so that $m_\ell-m'_\ell\ne0$.
To evaluate the first cosine integral, we hold the other coordinates fixed
and integrate in $x_\ell$ from $-2a$ to $2a$. This gives
\[
 \int_{-2a}^{2a}\cos\bigl(n_0(\mathbf m-\mathbf m')\cdot x\bigr)\dd x_\ell
 =\frac{\bigl[\sin\bigl(n_0(\mathbf m-\mathbf m')\cdot x\bigr)\bigr]_{x_\ell=-2a}^{x_\ell=2a}}
        {n_0(m_\ell-m'_\ell)}
 =0,
\]
because the two endpoint arguments differ by $4a n_0(m_\ell-m'_\ell)=4\pi(m_\ell-m'_\ell)$,
an integer multiple of $2\pi$. For the second cosine we can always integrate
in $x_1$, since $m_1+m'_1$ is a positive integer and the endpoint arguments
differ by $4\pi(m_1+m'_1)$. Both integrals over $\Omega$ therefore vanish
when $\mathbf m\ne\mathbf m'$. For $\mathbf m=\mathbf m'$, the first cosine
is identically one and the second still integrates to zero, so the integral
of the squared sine is $|\Omega|/2$.
Thus the functions $v_{\mathbf m}(x)=(2/|\Omega|)^{1/2}\sin(n_0\mathbf m\cdot x)$
form an orthonormal system in $L^2(\Omega)$.

To deduce \eqref{osc:weighted-bessel} from Bessel's inequality, it suffices to
find a single $G\in L^2(\Omega;H)$ with $\|G\|_{L^2(\Omega;H)}\le CL$ such
that, for some fixed $c\ne0$,
\[
 \int_\Omega G(x)v_{\mathbf m}(x)\dd x=c\,m_1z_{\mathbf m}
 \qquad\text{for every }\mathbf m\in\Gamma.
\]

\proofstep{Step 2: Integration by parts.}
To identify such a $G$, we differentiate $v_{\mathbf m}$ in the first coordinate,
obtaining $\partial_1v_{\mathbf m}(x)=(2/|\Omega|)^{1/2}n_0m_1\cos(n_0\mathbf m\cdot x)$,
and use the definition of $z_{\mathbf m}$ to write
\[
 \left(\frac{2}{|\Omega|}\right)^{1/2}n_0m_1z_{\mathbf m}
 =\int_\Omega \rho(x)\Phi(x)\,\partial_1v_{\mathbf m}(x)\dd x.
\]
To put the integral on the right in the form required in Step~1, we would like
to transfer the derivative from $v_{\mathbf m}$ to $\rho\Phi$.
We can do so by integrating by parts in $x_1$, since $\rho$ vanishes near both
faces and hence $\bigl[\rho(x)\Phi(x)v_{\mathbf m}(x)\bigr]_{x_1=-2a}^{x_1=2a}=0$
for each fixed choice of the other coordinates. We are therefore left with
$-\int_\Omega\partial_1(\rho\Phi)(x)\,v_{\mathbf m}(x)\dd x$, which suggests
taking $G=\partial_1(\rho\Phi)$.

By the product rule, however, differentiating $\rho$
introduces the term $(\partial_1\rho)\Phi$, whose $L^2$ norm cannot be bounded
in terms of $L$ alone, since we can add an arbitrary constant vector to $\Phi$
without changing its Lipschitz constant.
We therefore fix $x_0\in\Omega$ and center $\Phi$ before multiplying by $\rho$,
setting $F(x)=\rho(x)(\Phi(x)-\Phi(x_0))$, to exploit
$\|\Phi(y)-\Phi(x_0)\|_H\le L\operatorname{diam}(\Omega)$.
By Step~1 of the proof of Proposition~\ref{prop:general-oscillatory-witnesses},
$\int_\Omega\rho(x)\cos(n_0\mathbf m\cdot x)\dd x=0$ for every $\mathbf m\in\Gamma$,
so subtracting $\Phi(x_0)$ leaves
$\int_\Omega F(x)\cos(n_0\mathbf m\cdot x)\dd x=z_{\mathbf m}$.

We now show that the weak derivative $G=\partial_1F$ exists with the norm bound
required in Step~1.
For $x,y\in\Omega$ we consequently have
\[
 \begin{aligned}
 \|F(x)-F(y)\|_H
 &\le|\rho(x)|\,\|\Phi(x)-\Phi(y)\|_H
       +|\rho(x)-\rho(y)|\,\|\Phi(y)-\Phi(x_0)\|_H\\
 &\le\bigl(\|\rho\|_\infty+
                 \operatorname{diam}(\Omega)\|\nabla\rho\|_\infty\bigr)
               L|x-y|=:C_\rho L|x-y|.
 \end{aligned}
\]
Thus $F$ is bounded on $\Omega$, and taking $y=x+h e_i$ in the preceding
estimate gives $\bigl\|(F(x+h e_i)-F(x))/h\bigr\|_H\le C_\rho L$ whenever
$h\ne0$ and $x,x+h e_i\in\Omega$. Since $H$ has the
Radon--Nikod\'ym property, we can apply Arendt and Kreuter
\cite[Theorem~2.2]{arendtkreuter} with $p=\infty$ to conclude that
$F\in W^{1,\infty}(\Omega;H)$ and that its first weak partial derivative
$G=\partial_1F$ satisfies $\|G\|_{L^\infty(\Omega;H)}\le C_\rho L$.
Integrating the squared bound over $\Omega$ gives
$\|G\|_{L^2(\Omega;H)}^2\le |\Omega|\,\|G\|_{L^\infty(\Omega;H)}^2
\le C_\rho^2L^2|\Omega|$.

We can now apply the integration by parts above to $F$, with $G=\partial_1F$,
to obtain
\begin{equation}\label{osc:derivative-coefficient}
 \begin{aligned}
 g_{\mathbf m}:=\int_\Omega G(x)v_{\mathbf m}(x)\dd x
 &=-\int_\Omega F(x)\,\partial_1v_{\mathbf m}(x)\dd x\\
 &=-\left(\frac{2}{|\Omega|}\right)^{1/2}n_0m_1
       \int_\Omega F(x)\cos(n_0\mathbf m\cdot x)\dd x
 =-\left(\frac{2}{|\Omega|}\right)^{1/2}n_0m_1z_{\mathbf m}.
 \end{aligned}
\end{equation}
For $u\in H$, we have $\langle G,v_{\mathbf m}u\rangle_{L^2(\Omega;H)}
=\langle g_{\mathbf m},u\rangle_H$, so $v_{\mathbf m}g_{\mathbf m}$ is the
orthogonal projection of $G$ onto $v_{\mathbf m}H$.
By Step~1 these subspaces are mutually orthogonal, and Bessel's inequality gives
\[
 \frac{2n_0^2}{|\Omega|}\sum_{\mathbf m\in\Gamma}m_1^2\|z_{\mathbf m}\|_H^2
 =\sum_{\mathbf m\in\Gamma}\|g_{\mathbf m}\|_H^2
 \le\|G\|_{L^2(\Omega;H)}^2\le C_\rho^2L^2|\Omega|.
\]
This proves \eqref{osc:weighted-bessel}, since $\rho$, $\Omega$ and $n_0$
were fixed in terms of $d$.

\proofstep{Step 3: Frequency selection.}
For each $j$, there are $2^j$ choices for each coordinate in
\eqref{osc:frequency-sets}, so $|\Gamma_j|=2^{jd}$. The average of the
squared norms $\|z_{\mathbf m}\|_H^2$ over $\Gamma_j$ lies between their
minimum and maximum. Choosing $\mathbf m^{(j)}\in\Gamma_j$ at which the minimum
is attained, we therefore have
\[
 e_j(\Phi)^2=\|z_{\mathbf m^{(j)}}\|_H^2
 \le 2^{-jd}\sum_{\mathbf m\in\Gamma_j}\|z_{\mathbf m}\|_H^2.
\]
To compare this estimate with \eqref{osc:weighted-bessel}, multiply by
$h_j^{-2s}=n_0^{2s}2^{2sj}$. Since $2s=d+2$ and $m_1\ge 2^j$ on
$\Gamma_j$, we obtain at each scale
\[
 \begin{aligned}
 h_j^{-2s}e_j(\Phi)^2
 &\le n_0^{2s}2^{(2s-d)j}\sum_{\mathbf m\in\Gamma_j}\|z_{\mathbf m}\|_H^2\\
 &=n_0^{2s}2^{2j}\sum_{\mathbf m\in\Gamma_j}\|z_{\mathbf m}\|_H^2
 \le n_0^{2s}\sum_{\mathbf m\in\Gamma_j}m_1^2\|z_{\mathbf m}\|_H^2.
 \end{aligned}
\]
Summing over the disjoint sets $\Gamma_j$ and applying \eqref{osc:weighted-bessel}
gives
\[
 \sum_{j\ge1}h_j^{-2s}e_j(\Phi)^2
\le n_0^{2s}\sum_{\mathbf m\in\Gamma}m_1^2\|z_{\mathbf m}\|_H^2\le CL^2,
\]
which proves \eqref{eq:ulog-sum-bound}. Since we select each frequency using only
$\Phi$ and the fixed set $\Gamma_j$, the same choice works for every $\beta>0$.
\end{proof}

\subsection{Coefficients with a given cutoff cost bound}
\label{app:universal-moduli-costs}
Here we relate the cutoff cost to the level grid of $\psi$ by showing that we
can choose a single sequence of positive coefficients $\mathbf c$ with
$\sum_k 2^{2s_{\mathrm F}k}c_k<\infty$ and
$\mathcal Q_{\mathbf c,\beta}(J)\lesssim Q_\psi(J)$ for every $J\ge0$ if
and only if the grid ratios $(v_j)$ satisfy the summability condition
described in Section~\ref{sec:strategy-modulus} for the given $\beta$.

Since we use only that the level-grid cost $Q_\psi(J)$ is positive and
nondecreasing in $J$, we allow any sequence $(Q_J)$ with these properties
in its place and set $v_J=2^{2(s-\beta)J}/Q_J$, where $s=s_{\mathrm F}$.
Writing $a_k=2^{2sk}c_k$, we seek a positive sequence with $\sum_k a_k<\infty$
for which the cutoff cost in \eqref{eq:response-cost} satisfies
\[
 \mathcal Q_{\mathbf c,\beta}(J)
 =
 \begin{cases}
 \displaystyle\sum_{k=0}^{J}\frac{2^{2(s-\beta)k}}{a_k},
    & \beta\notin\mathbb N,\\[6pt]
 \displaystyle\max_{0\le k\le J}\frac{2^{2(s-\beta)k}}{a_k},
    & \beta\in\mathbb N
 \end{cases}
 \le C Q_J
 = C\,\frac{2^{2(s-\beta)J}}{v_J}\qquad\text{for every }J\ge0.
\]
When $Q_J=Q_\psi(J)$, we can use these $a_k$ as the assembly coefficients in
Section~\ref{sec:strategy-assembly} to obtain a Lipschitz map attaining the bound by $\psi$.

\begin{lemma}[Coefficients with a given cutoff cost]
\label{lem:universal:coefficient-criterion}
Put $s=s_{\mathrm F}$, fix $\beta>0$, and let $(Q_J)_{J\ge0}$
be a positive nondecreasing sequence of finite numbers. Set
\[
 v_j=\frac{2^{2(s-\beta)j}}{Q_j},\qquad j\ge0.
\]
There is a sequence of positive coefficients $\mathbf c=(c_j)_{j\ge0}$
satisfying
\begin{equation}\label{eq:universal:response-budget}
 \sum_{j\ge0}2^{2sj}c_j<\infty
\end{equation}
and, for some constant $C<\infty$,
\begin{equation}\label{eq:universal:realization-coefficient-bound}
 \mathcal Q_{\mathbf c,\beta}(J)\le C Q_J,
 \qquad J\ge0,
\end{equation}
if and only if $\sum_{j\ge0}(j+1)v_j<\infty$ when
$\beta=s\notin\mathbb N$, and $\sum_{j\ge0}v_j<\infty$ otherwise.
When $\beta>s$, the latter summability condition is automatic,
and the coefficients can be chosen so that both the sum and the maximum
in \eqref{eq:response-cost} remain bounded independently of $J$.
\end{lemma}

\begin{proof}
\proofstep{Step 1: Necessary summability.}
Suppose that $\mathbf c$ satisfies
\eqref{eq:universal:response-budget} and
\eqref{eq:universal:realization-coefficient-bound}, so that
$\sum_k a_k<\infty$. Both the sum and the maximum in the cutoff
cost are at least their term with index $J$, so
\[
 \frac{2^{2(s-\beta)J}}{a_J}
 \le \mathcal Q_{\mathbf c,\beta}(J)
 \le C Q_J=C\frac{2^{2(s-\beta)J}}{v_J},
 \qquad v_J\le Ca_J,\qquad J\ge0.
\]
Summing over $J$ proves $\sum_Jv_J<\infty$ in every case.

To prove the additional weighted summability required when
$\beta=s\notin\mathbb N$, we use $2^{2(s-\beta)k}=1$ and $Q_J=1/v_J$
to write the cost bound \eqref{eq:universal:realization-coefficient-bound}
as $\sum_{k=0}^J\frac1{a_k}\le\frac C{v_J}$.
For each $J\ge0$, we restrict the sums to the indices
$\lceil J/2\rceil\le k\le J$, so that, when we later sum over $J$,
each coefficient $a_k$ occurs only for $k\le J\le2k$.
The sum of $\sqrt{a_k}\,(1/\sqrt{a_k})$ over these indices equals
their number, which is at least $(J+1)/2$, so applying the
Cauchy--Schwarz inequality gives
\[
 \begin{aligned}
 \frac{(J+1)^2}{4}
 &\le\left(\sum_{k=\lceil J/2\rceil}^{J}
                         \sqrt{a_k}\,\frac1{\sqrt{a_k}}\right)^2\\
 &\le\left(\sum_{k=\lceil J/2\rceil}^{J}a_k\right)
       \left(\sum_{k=\lceil J/2\rceil}^{J}\frac1{a_k}\right)\\
 &\le\frac C{v_J}\sum_{k=\lceil J/2\rceil}^{J}a_k,
 \end{aligned}
\]
where the last inequality uses the bound for the full sum up to
$J$. Multiplying by $4v_J/(J+1)$, we therefore obtain
\[
 (J+1)v_J\le\frac{4C}{J+1}
                    \sum_{k=\lceil J/2\rceil}^{J}a_k.
\]
To sum these inequalities, we use Tonelli's theorem, since all
terms are nonnegative. For fixed $k$, the condition
$\lceil J/2\rceil\le k\le J$ is equivalent to
$k\le J\le2k$, and hence
\[
 \begin{aligned}
 \sum_{J\ge0}(J+1)v_J
 &\le4C\sum_{J\ge0}\frac1{J+1}
                   \sum_{k=\lceil J/2\rceil}^{J}a_k\\
 &=4C\sum_{k\ge0}a_k\sum_{J=k}^{2k}\frac1{J+1}
 \le4C\sum_{k\ge0}a_k<\infty.
 \end{aligned}
\]
Indeed, the inner sum contains $k+1$ terms, each at most
$1/(k+1)$, so its value is at most one. This proves the stronger
necessary condition at the noninteger critical index.

\proofstep{Step 2: Coefficient construction.}
We now assume the applicable summability condition in the
statement and construct one positive summable sequence $\mathbf a$.
We will then set $c_j=2^{-2sj}a_j$, so that
\eqref{eq:universal:response-budget} holds, and verify
\eqref{eq:universal:realization-coefficient-bound} for every $J$,
with a constant independent of $J$.

\emph{Integer $\beta$.} In this case the bound in
\eqref{eq:universal:realization-coefficient-bound} takes the form
\[
 \max_{0\le k\le J}\frac{2^{2(s-\beta)k}}{a_k}
 \le C Q_J.
\]
The case $k=J$ suggests taking $a_k=v_k$ for every $k\ge0$.
With this choice, the term indexed by $k$ is
$2^{2(s-\beta)k}/v_k=Q_k$, so its maximum is $Q_J$ by
monotonicity of the target cost. The displayed bound is therefore
satisfied with $C=1$. Since $\sum_k a_k=\sum_k v_k<\infty$ by hypothesis,
this choice completes the integer case.

\emph{Noninteger $\beta<s$.} We seek positive summable coefficients $a_k$ for which the bound in
\eqref{eq:universal:realization-coefficient-bound} holds, that is,
\[
 \sum_{k=0}^J\frac{2^{2(s-\beta)k}}{a_k}
 \le C Q_J=C\frac{2^{2(s-\beta)J}}{v_J},\qquad J\ge0.
\]
Since the sum at cutoff $J$ involves all of $a_0,\ldots,a_J$, we let
$v_J$ contribute to each of these coefficients. Put $\delta=s-\beta>0$
and, for every $N\ge0$, assign the contribution $2^{-\delta(N-k)}v_N$
to $a_k$ for each $0\le k\le N$. In this way, we have
\[
 \sum_{k=0}^N2^{-\delta(N-k)}v_N
 =v_N\sum_{j=0}^N2^{-\delta j}
 \le v_N\sum_{j\ge0}2^{-\delta j}
 =C_\delta v_N,
\]
where $C_\delta=(1-2^{-\delta})^{-1}$ is independent of $N$.
Repeating this assignment for every $N\ge0$, we add
contributions to each $a_k$ from all $v_N$ with $N\ge k$,
because $a_k$ is among $a_0,\ldots,a_N$ precisely for those
indices $N$. We can therefore describe the construction by an
upper triangular matrix, whose row $k$ records the contributions
to $a_k$ and whose column $N$ records the portions of $v_N$:
\[
 \begin{pmatrix}
 v_0 & 2^{-\delta}v_1 & 2^{-2\delta}v_2 & 2^{-3\delta}v_3 & \cdots\\
 0   & v_1           & 2^{-\delta}v_2  & 2^{-2\delta}v_3 & \cdots\\
 0   & 0             & v_2            & 2^{-\delta}v_3  & \cdots\\
 0   & 0             & 0              & v_3             & \cdots\\
 \vdots & \vdots & \vdots & \vdots & \ddots
 \end{pmatrix}.
\]
We define $a_k$ as the sum of the entire row $k$, namely
$a_k:=\sum_{N\ge k}2^{-\delta(N-k)}v_N,\quad k\ge0$.
To verify summability, we use the nonnegativity of all entries
to sum by columns instead of rows and then apply the preceding
bound for each column:
\[
 \begin{aligned}
 \sum_{k\ge0}a_k
 &=\sum_{k\ge0}\sum_{N\ge k}2^{-\delta(N-k)}v_N
 =\sum_{N\ge0}v_N\sum_{k=0}^N2^{-\delta(N-k)}\\
 &\le C_\delta\sum_{N\ge0}v_N<\infty,
 \end{aligned}
\]
where the last sum is finite by hypothesis. In particular, every
coefficient is finite, and $a_k\ge v_k>0$ because the diagonal
entry of row $k$ is $v_k$.

For any cutoff $J\ge0$, we now use only column $J$ to control
the partial sum in
\eqref{eq:universal:realization-coefficient-bound}. The sum of
each row $k\le J$ includes its entry in that column, so
\[
 a_k\ge2^{-\delta(J-k)}v_J,\qquad 0\le k\le J.
\]
Substituting these lower bounds in the denominators, we obtain
\[
 \begin{aligned}
 \sum_{k=0}^J\frac{2^{2(s-\beta)k}}{a_k}
 &\le\frac1{v_J}\sum_{k=0}^J2^{2(s-\beta)k+\delta(J-k)}\\
 &=\frac{2^{2(s-\beta)J}}{v_J}
       \sum_{k=0}^J2^{-[2(s-\beta)-\delta](J-k)}\\
 &=\frac{2^{2(s-\beta)J}}{v_J}
       \sum_{k=0}^J2^{-\delta(J-k)}
 \le C_\delta\frac{2^{2(s-\beta)J}}{v_J}.
 \end{aligned}
\]
In the last equality we used $\delta=s-\beta$, so
$2(s-\beta)-\delta=\delta>0$ and we can bound the geometric sum
by $C_\delta$ as in the column calculation above.
Since $2^{2(s-\beta)J}/v_J=Q_J$, this proves
\eqref{eq:universal:realization-coefficient-bound} for every
cutoff $J$. The single sequence $c_j=2^{-2sj}a_j$ also satisfies
\eqref{eq:universal:response-budget} by the summability just proved.

\emph{Noninteger $\beta=s$.} Since $2^{2(s-\beta)j}=1$ and
$Q_J=1/v_J$, the bound in
\eqref{eq:universal:realization-coefficient-bound} requires
$\sum_{k=0}^J\frac1{a_k}\le\frac{C}{v_J},\quad J\ge0$.
Since the sum has $J+1$ terms, it suffices to bound every $a_k$
with $k\le J$ from below by a fixed positive multiple of
$(J+1)v_J$. Since $v_j=1/Q_j$ in this case and the target cost
is nondecreasing, $v_j$ is nonincreasing.
We can therefore obtain such lower bounds by making each
$a_k$, for $k\le J$, contain $v_j$ for a block of indices not
exceeding $J$, with a number of terms comparable to $J+1$: every term
in that block will be at least $v_J$.

We must also keep the coefficients summable. By hypothesis,
$\sum_{j\ge0}(j+1)v_j<\infty$, so it suffices that each $v_j$
occur in at most a fixed multiple of $j+1$ coefficients $a_k$.
We arrange this by defining each $a_k$ as a tail of $\mathbf v$
whose starting index grows linearly with $k$, like $\lfloor k/2\rfloor$.
Any other fixed fraction of $k$ between zero and one would work,
but we choose the fraction $1/2$ for simplicity and set
$a_k:=\sum_{j\ge\lfloor k/2\rfloor}v_j,\quad k\ge0$.

To verify summability, observe that $v_j$ occurs in $a_k$ exactly
when $j\ge\lfloor k/2\rfloor$, or equivalently $k\le2j+1$.
Thus each $v_j$ appears in exactly $2j+2$ coefficients,
$a_0,\ldots,a_{2j+1}$. Interchanging the nonnegative sums and
using the assumed weighted summability, we obtain
\[
 \sum_{k\ge0}a_k
 =\sum_{j\ge0}\sum_{k=0}^{2j+1}v_j
 =\sum_{j\ge0}(2j+2)v_j
 =2\sum_{j\ge0}(j+1)v_j<\infty.
\]
In particular, every $a_k$ is finite, and $a_k\ge v_k>0$.

For the lower bounds, fix any cutoff $J\ge0$. If $k\le J$,
then $\lfloor k/2\rfloor\le\lfloor J/2\rfloor$, so the tail
defining $a_k$ contains the entire block
$v_{\lfloor J/2\rfloor},\ldots,v_J$. This block has
$J-\lfloor J/2\rfloor+1\ge(J+1)/2$ terms, each at least $v_J$
by monotonicity, and hence
\[
 a_k\ge\sum_{j=\lfloor J/2\rfloor}^Jv_j
 \ge\bigl(J-\lfloor J/2\rfloor+1\bigr)v_J
 \ge\frac{J+1}{2}v_J,\qquad k\le J.
\]
Substituting these bounds in the reciprocals, we conclude that
\[
 \sum_{k=0}^J\frac1{a_k}
 \le(J+1)\frac2{(J+1)v_J}
 =\frac2{v_J},
\]
which proves \eqref{eq:universal:realization-coefficient-bound}
in the critical noninteger case.

\emph{The case $\beta>s$.}
We finally give a choice that keeps both expressions bounded
independently of $J$, also covering the integer case already
treated above. Put $\delta=\beta-s>0$. Since $Q_j\ge Q_0$,
\[
 v_j=\frac{2^{-2\delta j}}{Q_j}
 \le\frac{2^{-2\delta j}}{Q_0}
 =v_0 2^{-2\delta j}.
\]
Consequently,
$\sum_{j\ge0}v_j\le\frac{v_0}{1-2^{-2\delta}}<\infty$,
so the summability condition in the statement is automatic in
this range. Choose $a_j=2^{-\delta j}$ and
$c_j=2^{-2sj}a_j=2^{-(s+\beta)j}$ for every $j\ge0$. These coefficients are positive,
and
$\sum_{j\ge0}2^{2sj}c_j =\sum_{j\ge0}a_j=\frac1{1-2^{-\delta}}<\infty$.
Moreover,
\begin{equation}\label{eq:universal:supercritical-response-cost}
 \begin{aligned}
 \max_{0\le k\le J}\frac{2^{-2\beta k}}{c_k}
 &\le\sum_{k=0}^J\frac{2^{-2\beta k}}{c_k}
 =\sum_{k=0}^J\frac{2^{-2\delta k}}{2^{-\delta k}}
 =\sum_{k=0}^J2^{-\delta k}\\
 &\le\frac1{1-2^{-\delta}}
 \le\frac{1}{Q_0(1-2^{-\delta})}Q_J.
 \end{aligned}
\end{equation}
The last inequality again uses $Q_J\ge Q_0$. Thus
\eqref{eq:universal:realization-coefficient-bound} holds, and we
have also proved the claimed bound independent of $J$ for both
expressions.
\end{proof}

\subsection{Proof of the universal realization theorem}
\label{app:universal-realization-proof}
In this subsection we prove Theorem~\ref{thm:universal:integral-obstruction} and
Corollaries~\ref{cor:universal:power-log-rates} and~\ref{cor:universal:signed}.

\begin{proof}[Proof of Theorem~\ref{thm:universal:integral-obstruction}]
Put $s=s_{\mathrm F}$.

\proofstep{Step 1: Assembly and improvement.}
Fix a Lipschitz map $\Phi:\B^d\to H$, use the frequencies
selected by Lemma~\ref{lem:ulog-summability}, and take the
positive majorants $c_j$ in \eqref{eq:universal:response-majorant}.
Their weighted summability is established in
\eqref{eq:universal:individual-weighted-sum}--\eqref{eq:universal:response-majorant}. We choose the assembly
coefficients larger than $2^{2sj}c_j$ by factors tending to infinity,
using the following construction, which keeps them summable and does
not depend on the test smoothness.

\emph{Assembly coefficients.}
Choose strictly increasing integers $N_m$ such that
$\sum_{j\ge N_m}2^{2sj}c_j\le2^{-m},\quad m\ge1$,
and put
\[
 \gamma_j=1+\sum_{m\ge1}\mathbf1_{\{j\ge N_m\}},
 \qquad a_j=\gamma_j2^{2sj}c_j.
\]
For each $j$ the defining sum is finite, and
$\gamma_j\uparrow\infty$. By Tonelli's theorem,
\[
 \sum_{j\ge0}a_j
 =\sum_{j\ge0}2^{2sj}c_j
  +\sum_{m\ge1}\sum_{j\ge N_m}2^{2sj}c_j
 \le\sum_{j\ge0}2^{2sj}c_j+\sum_{m\ge1}2^{-m}<\infty.
\]
Thus Proposition~\ref{prop:universal:assembly} gives a Lipschitz
map $\Phi_\ast[\mathbf a]$ for the fixed base. The coefficients are
positive and independent of $\beta$.

Since $a_j\ge2^{2sj}c_j$, Step~6 of Appendix~\ref{app:profile-cutoff-evaluation}
gives $b_j(w_{\mathbf a})\lesssim1/c_j$. Thus the sum or maximum in \eqref{eq:fourier-cutoff-cost} is bounded by a
constant times $\mathcal Q_{\mathbf c,\beta}(J)$ at every cutoff.
For $\lambda=\mathsf P-\mathsf Q$ with $\varepsilon_{\Phi_\ast[\mathbf a]}(\lambda)\le t$,
we have $D_\beta(\lambda)\le\|\lambda\|_{\TV}\le2$ and, by Proposition~\ref{prop:universal:assembly},
$E_{w_{\mathbf a}}(\lambda)=(2\pi)^{-d/2}\varepsilon_{\Phi_\ast[\mathbf a]}(\lambda)$.
Taking the infimum over cutoffs in \eqref{eq:general-inverse-truncation} as in
\eqref{eq:general-cutoff-modulus} and then the supremum over these pairs gives
the first comparison below. The second follows from the cost bound by
Lemma~\ref{lem:cutoff-discretization}\ref{item:discrete:forward}.
Both hold for all $t\ge0$, and the witness bound \eqref{eq:response-continuous-witnesses}
gives the last comparison near zero, so
\[
 R_{\Phi_\ast[\mathbf a],\beta}(t)\lesssim\Psi_{w_{\mathbf a},\beta}(t)
 \lesssim\responsePsi_{\mathbf c,\beta}(t)\lesssim R_{\Phi,\beta}(t)
 \qquad\text{near zero}.
\]
This proves \eqref{eq:universal:domination} for every $\beta>0$.
To obtain the strict comparison when $\beta\le s$, we now use
the fact that $\gamma_j\to\infty$.

\emph{Cutoff shift.}
Fix $0<\beta\le s$ and write $\mathcal Q(J)=\mathcal Q_{\mathbf c,\beta}(J)$.
To reduce the approximation term in \eqref{eq:general-inverse-truncation} by a
factor $2^{-\beta n}$, we use cutoff $J+n$ in place of $J$ and compare its
Fourier cost with $\mathcal Q(J)$ for a fixed integer $n\ge0$. If
$\omega\in\mathcal A_{j+n}$, then $|2^{-j}\omega|\le2^{n+1}$. Retaining the $j$th
component in \eqref{eq:universal:assembled-weight} and using radial monotonicity
of $q_\ast$ gives
\[
 \begin{aligned}
 w_{\mathbf a}(\omega)
 &\ge a_j2^{-2sj}q_\ast(2^{-j}\omega)\\
 &=\gamma_jc_jq_\ast(2^{-j}\omega)
 \ge q_{n}\gamma_jc_j,
 \qquad q_{n}:=q_\ast(2^{n+1}e_1)>0.
 \end{aligned}
\]
Consequently,
\[
 b_{j+n}(w_{\mathbf a})2^{-2\beta(j+n)}
 \le q_{n}^{-1}2^{-2\beta n}
       \frac{2^{-2\beta j}}{\gamma_jc_j}.
\]
For $J\ge K\ge1$, the bands with index below $K+n$ contribute at most
$Q_{w_{\mathbf a},\beta}(K+n-1)$, which is finite since the $k=0$ summand
in \eqref{eq:universal:assembled-weight} has a positive lower bound on every bounded ball. On the remaining bands $j+n$ we have $j\ge K$ and
$\gamma_j\ge\gamma_K$, so summing the preceding inequalities or taking
their maximum gives
\[
 Q_{w_{\mathbf a},\beta}(J+n)
 \le Q_{w_{\mathbf a},\beta}(K+n-1)
   +\frac{2^{-2\beta n}}{q_n\gamma_K}\mathcal Q(J).
\]
Since $2^{2sJ}c_J\to0$ by weighted summability and $\beta\le s$, we have
\[
 \mathcal Q(J)\ge\frac{2^{-2\beta J}}{c_J}
 =\frac{2^{2(s-\beta)J}}{2^{2sJ}c_J}\longrightarrow\infty.
\]
Dividing the cost bound by $\mathcal Q(J)$ and letting $J\to\infty$
with $K$ fixed gives a limit superior at most $2^{-2\beta n}/(q_n\gamma_K)$.
Letting $K\to\infty$ therefore gives, for each fixed $n$,
\begin{equation}\label{eq:universal:improved-response-cost}
 \frac{Q_{w_{\mathbf a},\beta}(J+n)}{\mathcal Q(J)}
 \longrightarrow0\qquad(J\to\infty).
\end{equation}

\emph{Modulus comparison.}
Fix $0<\beta\le s$, and select $J=J(t)$ by $\tau_{J+1}<t\le\tau_J$ on the grid
\eqref{eq:cutoff-thresholds} of $\mathcal Q(J)=\mathcal Q_{\mathbf c,\beta}(J)$.
Since $J(t)\to\infty$ as $t\downarrow0$, for each fixed integer $n\ge0$,
\eqref{eq:universal:improved-response-cost} gives
\[
 Q_{w_{\mathbf a},\beta}(J+n)\le 2^{-2\beta n}\mathcal Q(J)
\]
for all sufficiently small $t$. Evaluating \eqref{eq:general-cutoff-modulus}
at $J+n$ and applying Lemma~\ref{lem:cutoff-discretization}\ref{item:discrete:forward}
at $J$, we therefore obtain
\[
 \begin{aligned}
 \Psi_{w_{\mathbf a},\beta}(t)
 &\le 2^{-\beta(J+n)}+t\sqrt{Q_{w_{\mathbf a},\beta}(J+n)}\\
 &\le 2^{-\beta n}\bigl(2^{-\beta J}+t\sqrt{\mathcal Q(J)}\bigr)
 \lesssim 2^{-\beta n}\responsePsi_{\mathbf c,\beta}(t).
 \end{aligned}
\]
Combining this with the Fourier upper bound for the assembly and the
witness lower bound \eqref{eq:response-continuous-witnesses} for $\Phi$,
we obtain $R_{\Phi_\ast[\mathbf a],\beta}(t)\lesssim 2^{-\beta n}R_{\Phi,\beta}(t)$.
The comparison constant is independent of $n$, although the interval of $t$
may depend on $n$. Letting $n$ increase proves
\eqref{eq:universal:continuous-improvement} for the same assembly at every
$0<\beta\le s$.

\proofstep{Step 2: Modulus reduction.}
For part~\textup{(ii)}, put $\eta=\widehat\psi$.
Lemma~\ref{lem:inverse-modulus-reduction} allows us to replace $\psi$
by $\eta$ for the same map and inverse constant. If $\eta$ vanishes at
one positive argument, it vanishes identically. In this case
\eqref{eq:universal:modulus-linear-lower} rules out an inverse bound,
and the integral in \eqref{eq:universal:attainable-moduli} is infinite.
We may therefore assume that $\eta$ is positive on $(0,t_0]$.

\proofstep{Step 3: Necessary integral condition.}
Suppose that a Lipschitz map $\Phi$ satisfies the asserted inverse
bound. By Step~2, $R_{\Phi,\beta}(t)\le C_{\mathrm{inv}}\eta(t)$
for $0\le t\le t_0$.

We use the positive coefficients $c_j$ from
\eqref{eq:universal:response-majorant}, which satisfy
$e_{j+1}(\Phi)^2\le c_j$ and, by
\eqref{eq:universal:individual-weighted-sum}--\eqref{eq:universal:response-majorant},
$\sum_j2^{2sj}c_j<\infty$, so in particular $c_j\to0$.
Write $\Psi=\responsePsi_{\mathbf c,\beta}$. The witness bound
\eqref{eq:optimized-witness-lower-bound}, in the form
\eqref{eq:response-continuous-witnesses} valid for every $\beta>0$, gives
\[
 \Psi(t)\le C_1R_{\Phi,\beta}(t)\le C\eta(t)
\]
for all sufficiently small positive $t$. It therefore suffices to prove
the applicable integral condition in
\eqref{eq:universal:attainable-moduli} for $\Psi$: the comparison will
then bound the integrand for $\eta$ by a fixed multiple of the one for
$\Psi$.

To establish the integral condition for $\Psi$, apply the necessary
direction of Lemma~\ref{lem:universal:coefficient-criterion} directly
with $Q_J=\mathcal Q_{\mathbf c,\beta}(J)$. The coefficients $\mathbf c$ satisfy the weighted summability requirement,
and their cost inequality holds with constant one. With $\tau_j$ and $v_j$
as in Lemma~\ref{lem:cutoff-integrals}\ref{item:grid:general-cost} for this $Q$, we therefore obtain
$\sum_jv_j<\infty$, and also $\sum_j(j+1)v_j<\infty$ when
$\beta=s\notin\mathbb N$.
By Lemma~\ref{lem:cutoff-integrals}\ref{item:grid:general-cost}, these are exactly the conditions
for finiteness of the ordinary integral for $\Psi$ on $(0,\tau_0]$
and, in the critical noninteger case, of its logarithmically weighted
counterpart. We can therefore choose
$t_\ast\in(0,\min\{t_0,\tau_0\}]$ so that $\Psi\le C\eta$ throughout
$(0,t_\ast]$ and both the required finiteness and the comparison
hold on this interval.

To transfer this finiteness to $\eta$, put $p=2s/\beta$. Outside the
critical noninteger case, $\Psi\le C\eta$ gives
\[
 \int_0^{t_\ast}\frac{t}{\eta(t)^p}\,dt
 \le C^p\int_0^{t_\ast}\frac{t}{\Psi(t)^p}\,dt<\infty.
\]
At $\beta=s\notin\mathbb N$, the same comparison gives
\[
 \int_0^{t_\ast}\frac{t\ell(1/t)}{\eta(t)^2}\,dt
 \le C^2\int_0^{t_\ast}\frac{t\ell(1/t)}{\Psi(t)^2}\,dt<\infty.
\]
The remaining interval $(t_\ast,t_0]$, if nonempty, contributes a finite
integral because $\eta(t)\ge\eta(t_\ast)>0$ there and both $t$ and
$t\ell(1/t)$ are integrable. This proves
\eqref{eq:universal:attainable-moduli} on the original interval.
The witnesses in \eqref{eq:response-continuous-witnesses} all belong to
the fixed smooth probability class.

\proofstep{Step 4: Modulus realization.}
Conversely, suppose that \eqref{eq:universal:attainable-moduli}
holds on the original interval $[0,t_0]$. By Step~2 and
Lemma~\ref{lem:inverse-modulus-reduction}, $\eta$ satisfies the
hypotheses of Lemma~\ref{lem:universal:modulus-grid}\ref{item:grid:target-cost}. Take the
nondecreasing target $Q_\eta$ in \eqref{eq:universal:target-cost}.
The summability required by Lemma~\ref{lem:universal:coefficient-criterion} follows from \eqref{eq:universal:ordinary-level-summability} in the ordinary case and from the finiteness equivalence following \eqref{eq:universal:critical-level-summability} when
$\beta=s\notin\mathbb N$.
We can consequently choose one positive sequence $\mathbf c$ for this fixed $\beta$,
independently of the discrepancy and the cutoff, such that
\begin{equation}\label{eq:universal:realizing-responses}
 \sum_{j\ge0}2^{2sj}c_j<\infty,
 \qquad
 \mathcal Q_{\mathbf c,\beta}(J)\le C Q_\eta(J)
 \quad(J\ge0).
\end{equation}

With $\eta$ in place of $\psi$, we apply the construction of
Section~\ref{sec:strategy-assembly} to the coefficients in
\eqref{eq:universal:realizing-responses} and obtain a Lipschitz assembly satisfying
$R_{\Phi_\ast[\mathbf a],\beta}(t)\lesssim\eta(t)\le\psi(t)$ on $[0,t_0]$, which proves sufficiency.
For $0<\beta\le s$, applying part~\textup{(i)} to this assembly gives
another assembly $\Phi_\ast[\mathbf b]$ on the same base with
$R_{\Phi_\ast[\mathbf b],\beta}(t)=o(R_{\Phi_\ast[\mathbf a],\beta}(t))=o(\psi(t))$
as $t\downarrow0$. The bound by a constant multiple of $\psi$ extends
to $[0,t_0]$ by monotonicity at zero and by boundedness of
$R_{\Phi_\ast[\mathbf b],\beta}$ and positivity of $\psi$ away from zero.

\emph{Linear bound for $\beta>s$.} In this case, we use the explicit coefficients
$c_j=2^{-(s+\beta)j}$ from the proof of
Lemma~\ref{lem:universal:coefficient-criterion}, giving the summable
assembly coefficients $a_j=2^{-(\beta-s)j}$ and, by
\eqref{eq:universal:supercritical-response-cost}, a coefficient cost
$\mathcal Q_{\mathbf c,\beta}(J)$ bounded independently of $J$,
for both integer and noninteger $\beta$. Moreover, retaining the
$j$th summand in \eqref{eq:universal:assembled-weight} and using
$q_\ast(2^{-j}\omega)\ge C_\ast=q_\ast(2e_1)$ on $\mathcal A_j$, we have
\[
 w_{\mathbf a}(\omega)\ge C_\ast2^{-(s+\beta)j},
 \qquad \omega\in\mathcal A_j,
\]
so we obtain a lower bound with the polynomial decay exponent
$(s_{\mathrm F}+\beta)/2<\beta$, without requiring the exponent
$s_\ast$ of the fixed base to satisfy $s_\ast<\beta$.

The first comparison below follows from the band bound just proved, as in Step~1,
and the second follows by letting $J\to\infty$ in \eqref{eq:abstract-cutoff-modulus}
using \eqref{eq:universal:supercritical-response-cost}.
\[
 R_{\Phi_\ast[\mathbf a],\beta}(t)
 \lesssim\responsePsi_{\mathbf c,\beta}(t)
 \lesssim t,\qquad t\ge0.
\]
Since $\eta(t)/t\ge\eta(t_0)/t_0>0$ on $(0,t_0]$, we also obtain
the required inverse bound with $\eta$.

\end{proof}

\begin{proof}[Proof of Corollary~\ref{cor:universal:power-log-rates}]
Write $\eta=\widehat\psi$. By Lemma~\ref{lem:inverse-modulus-reduction},
$\eta\le\psi$ and $\eta$ is nondecreasing. Thus an upper bound on $\psi$
gives a lower bound for the corresponding integral in
\eqref{eq:universal:attainable-moduli}. To prove convergence it suffices
to work on $(0,\varepsilon]$ for some $0<\varepsilon<t_0$ on which $\eta$
is positive, since on $[\varepsilon,t_0]$ the denominator is then bounded
away from zero by the corresponding power of $\eta(\varepsilon)$, and the
numerator is bounded there. We take $\varepsilon$ small enough that the
assumed bound on $\psi$ holds and that $U=T(\varepsilon)>e$.

\smallskip
\noindent\textbf{(i) Power bounds.}
It suffices to determine when $t^a$ is attainable, since under
$\psi(t)\lesssim t^a$ near zero any map attaining $\psi$ also attains $t^a$,
and under $\psi(t)\asymp t^a$ the two inverse bounds are equivalent. For
$\psi(t)=t^a$, the reduced modulus is $\eta(t)=t\inf_{0<u\le t}u^{a-1}$,
which vanishes for $a>1$ and equals $t^a$ for $0<a\le1$. Thus
\eqref{eq:universal:attainable-moduli} excludes $a>1$.

For $0<a\le1$, put $r=2-ap$. In the second line of
\eqref{eq:universal:attainable-moduli} the integrand is $t^{1-ap}=t^{r-1}$,
and for $0<\delta<\varepsilon$ we have
\[
\int_\delta^\varepsilon t^{r-1}\dd t
 =\begin{cases}
 (\varepsilon^r-\delta^r)/r,& r\ne0,\\[2pt]
 \log(\varepsilon/\delta),& r=0.
 \end{cases}
\]
As $\delta\downarrow0$, the integral therefore converges precisely when
$r>0$. In the first line of \eqref{eq:universal:attainable-moduli}, where
$\beta=s\notin\mathbb N$ and $p=2$, the integrand has the additional factor
$T(t)\ge1$, so the same calculation already gives divergence for $r\le0$.
To check convergence for $r>0$, we differentiate $u=T(t)=\log(e+1/t)$,
obtaining
\begin{equation*}
\frac{\mathrm du}{\mathrm dt}=-\frac{1}{t(1+et)},\qquad
 |\mathrm du|=\frac{1}{1+et}\frac{\mathrm dt}{t}
 \asymp\frac{\mathrm dt}{t}.
 \tag{\ref*{eq:universal:attainable-moduli}a}\label{eq:universal:log-change}
\end{equation*}
Integrating by parts on $[\delta,\varepsilon]$ now gives
\[
\begin{aligned}
 \int_\delta^\varepsilon t^{r-1}T(t)\dd t
 &=\frac{\varepsilon^rT(\varepsilon)-\delta^rT(\delta)}{r}
   +\frac1r\int_\delta^\varepsilon\frac{t^{r-1}}{1+et}\dd t\\
 &\le\frac{\varepsilon^rT(\varepsilon)}r+\frac{\varepsilon^r}{r^2}.
\end{aligned}
\]
Since this bound is independent of $\delta$, the integral converges also
in this case. We conclude that $t^a$ is attainable precisely when $a\le1$
and $a<2/p=\beta/s$. When $\beta>s$, this includes $a=1$, and the linear
order is optimal even among continuous feature maps, since
\eqref{eq:universal:modulus-linear-lower} gives
$R_{\Phi,\beta}(t)\ge tR_{\Phi,\beta}(1)$ for $0<t\le1$, with
$R_{\Phi,\beta}(1)>0$.

\smallskip
\noindent\textbf{(ii) Logarithmic corrections.}
Given $0<\beta\le s$ and $b,c\in\mathbb R$, set
$g(t)=t^{\beta/s}T(t)^b(\log T(t))^c$ for $t>0$.
To obtain the necessary restrictions on $b$ and $c$, suppose that
$\psi(t)\lesssim g(t)$ on $(0,\varepsilon]$, so that $\eta(t)\lesssim g(t)$
there as well. As $t$ increases from zero to $\varepsilon$, $u=T(t)$
decreases from infinity to $U$. Using $p\beta/s=2$ and
\eqref{eq:universal:log-change} in the second line of
\eqref{eq:universal:attainable-moduli}, we obtain
\begin{equation*}
 \begin{aligned}
 \int_0^\varepsilon\frac{t}{\eta(t)^p}\,\dd t
 &\gtrsim\int_0^\varepsilon\frac{t}{g(t)^p}\,\dd t
 =\int_0^\varepsilon\frac{\dd t}{tT(t)^{bp}(\log T(t))^{pc}}\\
 &\asymp\int_U^\infty\frac{\dd u}{u^{bp}(\log u)^{pc}}.
 \end{aligned}
 \tag{\ref*{eq:universal:attainable-moduli}b}\label{eq:universal:ordinary-log-test}
\end{equation*}
When $\beta=s\notin\mathbb N$, we have $p=2$ and the integrand
in the first line of \eqref{eq:universal:attainable-moduli} has the additional
factor $T(t)$. The same substitution now gives
\begin{equation*}
 \begin{aligned}
 \int_0^\varepsilon\frac{tT(t)}{\eta(t)^2}\,\dd t
 &\gtrsim\int_0^\varepsilon\frac{tT(t)}{g(t)^2}\,\dd t
 =\int_0^\varepsilon\frac{\dd t}{tT(t)^{2b-1}(\log T(t))^{2c}}\\
 &\asymp\int_U^\infty\frac{\dd u}{u^{2b-1}(\log u)^{2c}}.
 \end{aligned}
 \tag{\ref*{eq:universal:attainable-moduli}c}\label{eq:universal:critical-log-test}
\end{equation*}
In \eqref{eq:universal:ordinary-log-test} the power of $u$ in the denominator
is $bp=1+p(b-b_\ast)$, since $b_\ast=1/p$. In
\eqref{eq:universal:critical-log-test} it is $2b-1=1+p(b-b_\ast)$,
since $p=2$ and $b_\ast=1$. Thus in both cases we can write the integral
in the same form and set $v=\log u$, with $\dd v=\dd u/u$, to obtain
\[
\int_U^\infty u^{-p(b-b_\ast)}(\log u)^{-pc}\frac{\mathrm du}{u}
 =\int_{\log U}^\infty e^{-p(b-b_\ast)v}v^{-pc}\dd v.
\]
Since $-pc\log v=o(v)$ as $v\to\infty$, for $b>b_\ast$ the exponential
decay gives convergence for every $c$, whereas for $b<b_\ast$ the
exponential growth gives divergence for every $c$. At $b=b_\ast$ the
exponential is identically one, and the substitutions $u=T(t)$ and
$v=\log u$ give
\begin{equation*}
 \int_0^\varepsilon\frac{\dd t}{tT(t)(\log T(t))^{pc}}
 \asymp\int_U^\infty\frac{\dd u}{u(\log u)^{pc}}
 =\int_{\log U}^\infty\frac{\dd v}{v^{pc}}.
 \tag{\ref*{eq:universal:attainable-moduli}d}\label{eq:universal:iterated-log-test}
\end{equation*}
The last integral converges precisely when $c>1/p$, so the first
logarithmic correction alone ($c=0$) does not suffice at $b=b_\ast$.
At $c=1/p$ the integrand is $\dd v/v$ and the integral diverges
logarithmically. If we include a further factor $(\log\log T(t))^h$
in $g$, the integrand becomes $\dd v/[v(\log v)^{ph}]$, and setting
$z=\log v$ gives $\int_{\log\log U}^\infty z^{-ph}\,\dd z$, which
converges precisely when $h>1/p$.

The lower bounds in \eqref{eq:universal:ordinary-log-test} and
\eqref{eq:universal:critical-log-test} therefore rule out attainability
under $\psi\lesssim g$ unless $b>b_\ast$, or $b=b_\ast$ and $c>1/p$.

To prove sufficiency, suppose that $\psi\asymp g$ near zero and that
the exponents satisfy these conditions. We then have $b\ge b_\ast>0$, so
$u^b(\log u)^c$ is increasing for sufficiently large $u$, since its
derivative has the sign of $b\log u+c$. As $t$ decreases to zero, $T(t)$
increases, and hence so does the logarithmic factor
$T(t)^b(\log T(t))^c$. Since $\beta/s\le1$, the remaining factor
$t^{\beta/s-1}$ in $g(t)/t$ is also nondecreasing as $t$ decreases.
Thus $g(r)/r\ge g(t)/t$ for $0<r\le t$ sufficiently small, and the
definition of the reduced modulus gives
\[
 \eta(t)=t\inf_{0<r\le t}\frac{\psi(r)}r
 \asymp t\inf_{0<r\le t}\frac{g(r)}r=g(t).
\]
The comparison in \eqref{eq:universal:ordinary-log-test} or
\eqref{eq:universal:critical-log-test} is therefore two-sided near zero,
so convergence of the corresponding integral gives attainability on
$[0,t_0]$ by \eqref{eq:universal:attainable-moduli}.
\end{proof}

\begin{proof}[Proof of Corollary~\ref{cor:universal:signed}]
By the monotonicity of $M\Psi_{w,\beta}(E/M)$ in $M$ and the rescaling
estimate \eqref{eq:cutoff-rescaling}, the Fourier upper bounds used
in Steps~1 and~4 of the \hyperref[app:universal-realization-proof]{proof of Theorem~\ref*{thm:universal:integral-obstruction}} hold uniformly for signed measures with
$\|\lambda\|_{\TV}\le2$. Since the probability witnesses remain
admissible in the enlarged supremum, these upper bounds and the same
cost comparisons give both the universal comparison and the strict
improvement. For the integral characterization, necessity follows by
restricting to probability differences, while the Fourier bound for
signed measures gives sufficiency.
Applying the signed form of part~\textup{(i)} to this realizing
assembly gives the same $o(\psi(t))$ improvement for
$0<\beta\le s_{\mathrm F}$. Finally, for
$M=\|\lambda\|_{\TV}>0$, we apply the estimates to $2\lambda/M$
whenever $2\varepsilon_\Phi(\lambda)/M$ belongs to the relevant
small-discrepancy interval, obtaining the homogeneous statements.
\end{proof}

\section{Classical kernels: identifications and estimates}\label{app:classical-comparison}\label{sec:classical-kernels}
Table~\ref{tab:classical-kernels} lists the profile parameters and the
Lipschitz regularity of the features for each kernel. For the stationary
entries we write $r=|x-y|$ and keep all scale parameters positive and fixed.
In~\ref{app:profile-comparisons} we justify the comparisons in Table~\ref{tab:classical-kernels}
using Section~\ref{sec:comparable}. In~\ref{app:gaussian-kernels} we prove that the Gaussian kernel
admits no H\"older inverse bound.

\begin{table}[htbp]
\centering
\small
\renewcommand{\arraystretch}{1.25}
\begin{tabularx}{\textwidth}{@{}>{\raggedright\arraybackslash}p{.23\textwidth}>{\raggedright\arraybackslash}X>{\raggedright\arraybackslash}p{.23\textwidth}@{}}
\toprule
Kernel & Profile member or comparison & Lipschitz features\\
\midrule
Mat\'ern / Bessel-potential, $\nu>0$
& $q(\omega)\propto(\kappa^2+|\omega|^2)^{-\nu-d/2}$;
  $(s,A)=(\nu+d/2,1)$ up to comparison; exact at $\kappa=1$
& Exactly when $\nu>1$\\
Exponential $e^{-\kappa r}$
& Mat\'ern $\nu=1/2$; $s=(d+1)/2$, $A=1$
& No\\
Mat\'ern $3/2$: $(1+\kappa r)e^{-\kappa r}$
& $s=(d+3)/2$, $A=1$
& Yes\\
Mat\'ern $5/2$: $(1+\kappa r+(\kappa r)^2/3)e^{-\kappa r}$
& $s=(d+5)/2$, $A=1$
& Yes\\
Wendland, integer smoothness parameter $m\ge1$
& Comparable to $(s,A)=(d/2+m+1/2,1)$ on fixed balls
& Yes\\
Affine arc-cosine (ReLU)
& Comparable to $(s,A)=((d+3)/2,1)$ on fixed balls
& Yes\\
Gaussian $e^{-r^2/(2\sigma^2)}$
& $q(\omega)\propto e^{-\sigma^2|\omega|^2/2}$;
  general Fourier framework, outside the doubling profile family
& Yes\\
\bottomrule
\end{tabularx}
\caption{Classical kernels and their relation to the Fourier construction.
The sharp profile formulas apply to the first six rows.}
\label{tab:classical-kernels}
\end{table}

\subsection{Kernels comparable to profile kernels}\label{app:profile-comparisons}
For Mat\'ern smoothness $\nu>0$, the spectral density in the first row of
Table~\ref{tab:classical-kernels} follows from
\cite[equations~(4.14)--(4.17)]{rasmussenwilliams}.
For each fixed $\kappa>0$, the factors $\kappa^2+|\omega|^2$ and
$1+|\omega|^2$ are comparable, and at $\kappa=1$ the normalized
densities agree. Specializing to $\nu=1/2,3/2,5/2$ gives the next
three rows. The Lipschitz threshold $\nu>1$ corresponds to
$s>s_{\mathrm F}$ for $A\equiv1$. At the boundary $\nu=1$, that is
$s=s_{\mathrm F}$, the Mat\'ern features are not Lipschitz
(Proposition~\ref{prop:spectral-kernel}).

For the remaining comparisons, we use the restriction norm on
$H^s(\B_R^d)$ recalled in Appendix~\ref{app:fourier-basics}.
If a continuous kernel has this RKHS with equivalent norms and $s>d/2$,
the RKHS duality in Appendix~\ref{app:rkhs-duality} and
Proposition~\ref{prop:sobolev-measure-duality} give
\begin{equation}\label{eq:classical:sobolev-transfer}
 \varepsilon_k(\lambda)\asymp
 \|\lambda\|_{H^{-s}(\R^d)}=E_{s,1}(\lambda)
\end{equation}
for every finite signed measure supported in the closed ball: restricting
whole-space tests and taking infima over their extensions identifies
the dual norm on the ball with the whole-space norm.

The original Wendland functions $\varphi_{d,m}$, $m\ge1$, specified
in~\cite[equations~(11)--(12)]{schabackmissing}, have native spaces
$H^{d/2+m+1/2}(\R^d)$ with equivalent norms
\cite[Section~1]{schabackmissing}. Restriction preserves this
equivalence, so \eqref{eq:classical:sobolev-transfer} gives their table
entry, with any fixed rescaling of the support affecting only constants.

For the affine ReLU kernel, let $\tau$ be uniform probability measure
on $\Sph^d$ and set
$\phi_u(x)=(u\cdot(x,1))_+$ and
$k_{\mathrm R}(x,y)=\int\phi_u(x)\phi_u(y)\,d\tau(u)$.
These features include a bias coordinate and satisfy
$\|\phi_{\cdot}(x)-\phi_{\cdot}(y)\|_{L^2(\tau)}\le|x-y|$.
The identification in~\cite[Theorem~2.5]{liumaoxu} gives
$H^{(d+3)/2}$ as the RKHS on the interior of the ball, with equivalent
norms, since their surface-measure normalization changes only constants.
Sobolev extension on the smooth ball and interpolation
\cite[Chapter~VI]{stein} identify this norm with our restriction norm,
while continuity extends the identification to the closed ball.
Consequently, \eqref{eq:classical:sobolev-transfer} yields
\begin{equation}\label{eq:negative-sobolev}
 \varepsilon_{k_{\mathrm R}}(\lambda)
 \asymp_{d,R}\|\lambda\|_{H^{-(d+3)/2}(\R^d)}
 \qquad\bigl(\operatorname{supp}\lambda\subset\B_R^d\bigr)
\end{equation}
for every finite signed measure $\lambda$.

\FloatBarrier
\subsection{No H\"older inverse for the Gaussian}
\label{app:gaussian-kernels}
For fixed $\sigma>0$, the Gaussian kernel
$k_\sigma(x,y)=e^{-|x-y|^2/(2\sigma^2)}$ has an injective Lipschitz feature
map, but its discrepancy satisfies no H\"older inverse bound.
For Wasserstein distance, this failure uniformly over all probability
measures supported in a fixed ball already follows from Vayer and
Gribonval~\cite[Theorem~11 and Corollary~12]{vayer}, while the argument
below establishes it for every test smoothness $\beta>0$, even within
a fixed class of smooth probability densities sharing a compact
support and a uniform supremum bound.
More precisely, writing $\varepsilon_\sigma=\varepsilon_{k_\sigma}$,
for every $\beta,a>0$ and the fixed $K,B$ of
Proposition~\ref{prop:general-oscillatory-witnesses},
\begin{equation}\label{eq:gaussian:no-power}
 \sup_{\substack{\mathsf{P},\mathsf{Q}\in\mathcal P(K,B)\\\mathsf{P}\ne \mathsf{Q}}}
 \frac{D_\beta(\mathsf{P}-\mathsf{Q})}{\varepsilon_\sigma(\mathsf{P}-\mathsf{Q})^a}=\infty.
\end{equation}
To verify this, apply
Proposition~\ref{prop:general-oscillatory-witnesses} to a single
frequency $\mathbf m^{(j)}=2^je_1$ with amplitude $1/4$, and write
$\lambda_j=\mathsf{P}_j-\mathsf{Q}_j$ for the resulting difference. All pairs belong
to the same class $\mathcal P(K,B)$, and
$D_\beta(\lambda_j)\gtrsim n_j^{-\beta}$.
The Gaussian density $q_\sigma(\omega)\propto
e^{-\sigma^2|\omega|^2/2}$ satisfies $q_\sigma\lesssim_s w_{s,1}$
for every $s>d/2$, so the spectral discrepancy identity and
\eqref{eq:one-frequency-energy} give
$\varepsilon_\sigma(\lambda_j)\lesssim_s n_j^{-s}$.
Its strict positivity and finite second moment also justify the
injectivity and Lipschitz assertions above through
Proposition~\ref{prop:general-spectral-kernel}, so in particular these
nonzero witnesses have positive discrepancies. Choosing
$s>\max\{d/2,\beta/a\}$ therefore makes the ratio in
\eqref{eq:gaussian:no-power} grow at least as $n_j^{sa-\beta}$.

\section*{Declarations}

\paragraph{Funding.}
The author acknowledges support from the Fondo Istituzionale per la
Ricerca (FIR) of Universit\`a della Svizzera italiana through the
project \textit{Using Topological Data Analysis to Understand Microglia
Shape Variability in Space and Time}.

\paragraph{Competing interests.}
The author reports there are no competing interests to declare.

\paragraph{Data availability.}
No datasets were generated or analysed during this study, which is
theoretical and mathematical.

\paragraph{Author contributions.}
Matteo Pegoraro is the sole author and is responsible for the conception,
mathematical analysis and preparation of the manuscript.

\paragraph{AI assistance.}
AI tools, including ChatGPT and Codex by OpenAI, were
used to assist with language editing, organization of the exposition,
literature searches and the examination of mathematical arguments,
while responsibility for the mathematical results, references and
final text rests with the author.

\end{document}